\documentclass[12pt, letterpaper, oneside, hidelinks]{amsart}
\usepackage{fullpage} 
\usepackage{indentfirst}
\usepackage[margin=1in]{geometry}
\usepackage{amssymb}
\usepackage{amsmath}
\usepackage{amsthm}
\usepackage{mathtools}
\usepackage{stmaryrd}
\usepackage{tikz-cd}
\usepackage{enumitem}
\usepackage{float}
\usepackage{xcolor}
\usepackage{array}
\usepackage{hyperref}
\hypersetup{
	colorlinks   = true,    
	urlcolor     = blue,    
	linkcolor    = {blue!50!black},    
	citecolor    = {red!50!black}      
}

\usepackage{svg}
\usepackage{adjustbox}
\numberwithin{equation}{section}
\usepackage{etoolbox}
\patchcmd{\thebibliography}{\chapter*}{\section*}{}{}
\usepackage[utf8]{inputenc}
\newtheorem{lemma}{Lemma}
\numberwithin{lemma}{section}
\newtheorem{proposition}[lemma]{Proposition}
\newtheorem{theorem}[lemma]{Theorem}
\newtheorem{corollary}[lemma]{Corollary}
\theoremstyle{definition}
\newtheorem{definition}[lemma]{Definition}
\newtheorem{example}[lemma]{Example}
\newtheorem*{remark}{Remark}

\let\mod=\undefined
\DeclareMathOperator{\cone}{cone}

\DeclareMathOperator{\ind}{ind}
\DeclareMathOperator{\per}{per}
\DeclareMathOperator{\proj}{proj}
\DeclareMathOperator{\id}{id}

\DeclareMathOperator{\Hom}{Hom}

\DeclareMathOperator{\mod}{mod}

\DeclareMathOperator{\daut}{DAut}

\DeclareMathOperator{\Ext}{Ext}
\DeclareMathOperator{\sgn}{sgn}
\DeclareMathOperator{\ev}{ev}

\DeclareMathOperator{\Red}{red}
\DeclareMathOperator{\CRed}{cred}
\DeclareMathOperator{\Set}{Set}
\DeclareMathOperator{\mult}{mult}
\DeclareMathOperator{\derived}{\mathbf{D}^\mathrm{b}(\mod\Lambda)}

\DeclarePairedDelimiter\ceil{\lceil}{\rceil}
\let\OLDthebibliography\thebibliography
\renewcommand\thebibliography[1]{
	\OLDthebibliography{#1}
	\setlength{\parskip}{0pt}
	\setlength{\itemsep}{0pt plus 0.3ex}
}

\title{Entropy and polynomial entropy of twist functors over gentle algebras of finite global dimension}
\author{Tomasz Ciborski}
\address{Tomasz Ciborski\newline
	Faculty of Mathematics and Computer Science\newline
	Nicolaus Copernicus University\newline
	ul. Chopina 12/18\newline
	87-100 Toru\'n\newline
	Poland}
\email{tomaszcib@mat.umk.pl}



\begin{document}
	\maketitle
	\begin{abstract}
		The aim of this paper is to calculate entropy in the sense of Dimitrov--Haiden--Katzarkov--Kontsevich and polynomial entropy as defined by Fan--Fu--Ouchi of compositions of twist functors induced by exceptional cycles consisting of string complexes in the bounded derived categories of gentle algebras of finite global dimension over algebraically closed fields.
	\end{abstract}
	\tableofcontents
\section{Introduction}

Throughout this paper we work over an algebraically closed field $\mathbb{K}$ and we assume that all functors and categories are $\mathbb{K}$-linear. We also assume all functors between triangulated categories are exact.

The notion of the entropy of exact endofunctors of triangulated and $A_\infty$-categories originates from the study of the entropy of dynamical systems also known as the topological entropy, where it is used to measure (with some precision) the exponential growth rate of a certain number associated with a given continuous map on a compact metric space (see, for example \cite{katok}).

The idea to look at the entropy in the context of triangulated categories has been introduced by Dimitrov, Haiden, Katzarkov and Kontsevich in \cite{haiden}. Having a generator and an endofunctor of a triangulated category, we define the entropy of the endofunctor as a measure of the exponential growth of a `distance in exact triangles' between the generator and its images under consecutive powers of the endofunctor. It is also shown in \cite{haiden} that in the case of the saturated $A_\infty$-categories, the entropy of an endofunctor can be expressed as a limit of Poincar\'e polynomials of $\Ext$-groups. Additionally, Fan, Fu and Ouchi introduced in \cite{fan-fu-ouchi} a notion of the polynomial entropy, which is meant to measure the polynomial growth of the ``distance in exact triangles" under a given endofunctor of a triangulated category. Both papers come with some examples of calculations of the entropy and the polynomial entropy of various functors in a number of cases.

The twist functors, which we work on in this paper, are a special class of triangle autoequivalences of $\Hom$-finite, algebraic triangulated categories with Serre functors and can be seen as a generalization of spherical twists, first introduced in \cite{seidel-thomas}. The twist functors arise from finite sequences of objects in a triangulated category, which are referred to as exceptional cycles and they have been defined and used in \cite{broomhead} to describe the group of derived autoequivalences of the one-cycle gentle algebras of finite global dimension, which do not satisfy the clock condition. In \cite{guo-zhang} all possible exceptional cycles consisting of string complexes in the categories of perfect complexes over gentle algebras of arbitrary global dimension have been classified (up to a certain equivalence relation). This allows us to describe the twist functors induced by them as well. The aim of this paper is to calculate the entropy $h_F$ and the polynomial entropy $\hat{h}_F$ of $F$, a composition of such twist functors on the bounded derived category of $\Lambda$, where $\Lambda$ is a finite-dimensional gentle $\mathbb{K}$-algebra of finite global dimension.

We distinguish several cases in calculating both the entropy and the polynomial entropy. In Subsection \ref{subsection-twist-functors} we recall a correspondence between the series of characteristic components of the Auslander--Reiten quiver of $\derived$ and the entries in the Avella-Alaminos--Geiss invariant of $\Lambda$, while in Corollary \ref{except-cycles-as-arcs}, to each entry we assign an exceptional cycle $\mathbf{E}$ consisting of the string complexes, which gives rise to a twist functor $T_{\mathbf{E}}$. Moreover, in the case of algebras piecewise hereditary of type $\mathbb{A}_3$, in addition to the `standard' twist functor $T_{\mathbf{E}_1}$, we have one additional twist functor $T_{\mathbf{E}'_1}$. In Proposition \ref{twists-are-abelian} we show that any two twist functors induced by the exceptional sequences consisting of the string complexes in $\derived$ commute with each other, up to an isomorphism.

\begin{theorem}\label{cycle-0-theorem}
	Let $\Lambda$ be piecewise hereditary of type $\mathbb{A}_n$.
	\begin{enumerate}[noitemsep, label=(\arabic*)]
		\item If $n\neq 3$, then there exists a unique twist functor $T_{\mathbf{E}_1}$ on $\derived$ and for all $s_1\in\mathbb{Z}$, $t\in\mathbb{R}$ we have
		\[
		h_{T_{\mathbf{E}_1}^{s_1}}(t)=\frac{2s_1}{n+1}t,  \hspace{0.5cm}\hat{h}_{T_{\mathbf{E}}^{s_1}}(t)=0.
		\]
		\item If $n=3$, then there are two pairwise non-isomorphic twist functors $T_{\mathbf{E}_1}, T_{\mathbf{E}_1'}$ on $\derived$ and for $G=T_{\mathbf{E}_1}^{s_1}\circ T_{\mathbf{E}_1'}^{s_1'}$ with $s_1, s_1'\in\mathbb{Z}$ and $t\in\mathbb{R}$ we have
		\[
		h_{G}(t)=\frac{s_1+s_1'}{2}t,\hspace{0.5cm}\hat{h}_{G}(t)=0.
		\]
	\end{enumerate}
\end{theorem}
\begin{remark}
	If $n>1$, then the Avella-Alaminos--Geiss invariant of $\Lambda$ is given by $[(b_1,c_1)]\coloneqq [(n+1,n-1)]$, so we have
	\[
	h_{T_{\mathbf{E}_1}^s}(t)=\frac{\omega_1s}{b_1}t,
	\]
	where $\omega_1\coloneqq b_1-c_1$.
\end{remark}

\begin{theorem}\label{cycle-1-theorem}
Let $\Lambda$ be a gentle one-cycle algebra of finite global dimension. Then its Avella-Alaminos--Geiss invariant is given by $[(b_1,c_1), (b_2,c_2)]$. Let $G\coloneqq T_{\mathbf{E}_1}^{s_1}\circ T_{\mathbf{E}_2}^{s_2}$, for $s_1,s_2\in\mathbb{Z}$, be a composition of twist functors on $\derived$, where $\mathbf{E}_i$ is an exceptional cycle which corresponds to the pair $(b_i,c_i)$. Then:

\begin{enumerate}[noitemsep, label=(\arabic*)]
	\item For all $t\in\mathbb{R}$ we have
	\[
	h_G(t)=\max\left(\frac{\omega_1s_1}{b_1}t,\frac{\omega_2s_2}{b_2}t\right).
	\]
	\item If $\Lambda$ does not satisfy the clock condition, then
	\[
	\hat{h}_{G}(t)=\begin{cases*}
		1 & if $t=0$ and $s_1b_2\neq-s_2b_1$,\\
		0 & otherwise.
	\end{cases*}
	\]
	\item If $\Lambda$ satisfies the clock condition, then 
	\[
	\hat{h}_G(t)=\begin{cases*}
		1 & if $s_1b_2\neq-s_2b_1$,\\
		0 & otherwise.
	\end{cases*}
	\]
\end{enumerate}
	Here $\omega_i\coloneqq b_i-c_i$.
\end{theorem}

\begin{theorem}\label{cycle-2-and-more-theorem}
	Let $\Lambda$ be a gentle algebra of finite global dimension with more than one cycle, whose Avella-Alaminos--Geiss invariant is given by $[(b_1,c_1),\ldots, (b_p,c_p)]$. Let $G\coloneqq T_{\mathbf{E}_1}^{s_1}\circ\ldots\circ T_{\mathbf{E}_p}^{s_p}$, for $s_1,\ldots, s_p\in\mathbb{Z}$, be a composition of  twist functors on $\derived$, where $\mathbf{E}_i$ is an exceptional cycle which corresponds to the pair $(b_i,c_i)$. Then:
	\begin{enumerate}[noitemsep, label=(\arabic*)]
		\item For all $t\in\mathbb{R}$ we have
		\[
		h_G(t)=\max\left(\frac{\omega_1s_1}{b_1}t,\ldots, \frac{\omega_ps_p}{b_p}t, 0\right).
		\]
		\item If $s_1=\ldots=s_p=0$, then for all $t\in\mathbb{R}$ we have $\hat{h}_G(t)=0$.
	\end{enumerate}
	Suppose now not all $s_i$ are zero.
	\begin{enumerate}[noitemsep, label=(\arabic*), start=3]
		\item If $s_i\neq0$ implies $\omega_i=0$ for all $i=1,\ldots, p$, then for all $t\in\mathbb{R}$ we have $\hat{h}_G(t)=1$.
		\item If either $s_i\neq0$ implies $\omega_i\neq 0$ for all $i=1,\ldots, p$, or there exist $i,j,k\in\{1,\ldots,p\}$ such that $s_i\neq 0$, $\omega_i=0$, $s_j\omega_j<0$, $s_k\omega_k>0$, then
		\[
		\hat{h}_G(t)=\begin{cases*}
			1 & if $t=0$,\\
			0 & if $t\neq 0$.
		\end{cases*}
		\]
		\item If there exist $i,j\in\{1,\ldots, p\}$ such that $s_i\neq 0, \omega_i=0$, $s_j\omega_j>0$, and for all $k=1,\ldots,p$ we have $s_k\omega_k\geq 0$, then
		\[
		\hat{h}_G(t)=\begin{cases*}
			1 & if $t\leq 0$,\\
			0 & if $t>0$.
		\end{cases*}
		\]
		\item If there exist $i,j\in\{1,\ldots, p\}$ such that $s_i\neq 0, \omega_i=0$, $s_j\omega_j<0$, and for all $k=1,\ldots,p$ we have $s_k\omega_k\leq 0$, then
		\[
		\hat{h}_G(t)=\begin{cases*}
			0 & if $t<0$,\\
			1 & if $t\geq0$.
		\end{cases*}
		\]
	\end{enumerate}
	Here $\omega_i\coloneqq b_i-c_i$.
\end{theorem}

The paper is structured as follows. In Section \ref{section-2} we introduce the theory necessary for our work -- we recall the notions of the entropy, the polynomial entropy, the exceptional cycles and the associated twist functors and we also state their classification based on \cite{guo-zhang}. An important tool we use is the geometric model of the derived categories of the gentle algebras, which has been introduced first in \cite{opper} and can be seen as one way of looking at the structure of these categories, along with the combinatorial model, studied in several papers, most notably \cite{bekkert-merklen}, \cite{bobinski-2011}, \cite{arnesen-laking-pauksztello} and \cite{canakci-pauksztello-schroll}. The fundamental facts regarding the geometric model have been recalled in Subsection \ref{section-geometric-model}. The main results of this work are proven in Section \ref{section-3}.

The entropy and the polynomial entropy of the twist functors for the gentle one-cycle algebras not satisfying the clock condition have been calculated in the author's previous paper \cite{ciborski}. It is also worth mentioning that in \cite{chang-schroll} the entropy of the Serre functor $\mathbf{S}$ of $\derived$ has been calculated for any graded gentle algebra $\Lambda$ of finite global dimension. It will become evident by the Remark after \ref{twist-functor-action} that if $\Lambda$ is an (ungraded) gentle algebra, then $\mathbf{S}(X)\cong (\Sigma\circ T_{\mathbf{E}_1}^{-1}\circ \ldots\circ T_{\mathbf{E}_p}^{-1})(X)$ for all $X\in\derived$, where the twist functors are as in Theorems \ref{cycle-0-theorem}, \ref{cycle-1-theorem} and \ref{cycle-2-and-more-theorem}  and in this case the formulas in \cite[Theorem 1']{chang-schroll} can be seen as a special case of the ones in Theorems \ref{cycle-0-theorem}(1), \ref{cycle-1-theorem}(1) and \ref{cycle-2-and-more-theorem}(1).

\section{Preliminaries}\label{section-2}
\subsection{Categorical complexity and entropy}
Throughout this subsection $\mathcal{T}$ is a fixed triangulated category. A triangulated subcategory of $\mathcal{T}$ is called \emph{thick} if it contains all direct summands of its objects. For an object $M\in\mathcal{T}$ we denote by $\langle M\rangle$ the smallest thick subcategory containing $M$. An object $G\in\mathcal{T}$ is called a \emph{split-generator}  of $\mathcal{T}$ if $\langle G\rangle = \mathcal{T}$. A triangulated category $\mathcal{T}$ is said to be of \emph{finite type} if for all $X,Y\in\mathcal{T}$ we have $\sum_{n\in\mathbb{Z}}\dim_{\mathbb{K}}\Hom_\mathcal{T}(X,\Sigma^n Y)<\infty$. We will say that $\mathcal{T}$ is \emph{saturated} if it is equivalent to the homotopy category of a triangulated saturated $A_\infty$-category.

If $F_1$ and $F_2$ are endofunctors of $\mathcal{T}$, then we will write $F_1\equiv F_2$ whenever $F_1(X)\cong F_2(X)$ for all objects $X\in\mathcal{T}$.

A sequence of morphisms $A_0\xrightarrow{f_1} A_1\xrightarrow{f_2}\ldots\xrightarrow{f_{n}} A_n$ in $\mathcal{T}$ gives rise to a sequence of exact triangles $(A_{i-1}\rightarrow A_{i}\rightarrow C_{i}\rightarrow \Sigma A_{i-1})_{i=1,\ldots, n}$, where $C_i\cong\cone(f_i)$. We will call such a sequence of triangles a \emph{tower} (if $A_0=0$, then the sequence is usually called a \emph{filtration} of $A_n$) and we will present it in the following way:
\begin{center}
	\begin{tikzcd}[row sep=small, column sep=small]
		A_0\arrow[rr]&&A_1\arrow[ld]\arrow[r]&\cdots\arrow[r]&A_{n-1}\arrow[ld]\arrow[rr]&&A_n\arrow[ld]\\
		&C_1\arrow[ul,dashed]&&\arrow[ul,dashed]\cdots&&C_{n}\arrow[ul,dashed]
	\end{tikzcd}
\end{center}
We introduce the following function:
\begin{definition}[{{\cite[Definition 2.1]{haiden}}}]
	For $X,Y\in\mathcal{T}$, we define a function $\delta_{X,Y}\colon \mathbb{R}\rightarrow \mathbb{R}_{\geq 0}\cup\{\infty\}$ by
	\[
	\delta_{X,Y}(t)\coloneqq\inf\left\{ \sum_{i=1}^{k}\exp(n_it)\;|\; \begin{tikzcd}[row sep=tiny, column sep=tiny]
		0\arrow[rr]&&A_1\arrow[ld]\arrow[r]&\cdots\arrow[r]&A_{k-1}\arrow[ld]\arrow[rr]&&Y\oplus B\arrow[ld]\\
		&\Sigma^{n_1}X\arrow[ul,dashed]&&\arrow[ul,dashed]\cdots&&\Sigma^{n_k}X\arrow[ul,dashed]
	\end{tikzcd}\right\}.
	\]
\end{definition}
Note that $\delta_{X,Y}(t)=\infty$ if and only if $Y\notin\langle X\rangle$. The function $\delta_{X,Y}$ is called the \emph{complexity} of $Y$ with respect to $X$.

We may now introduce the following function:
\begin{definition}[{{\cite[Definition 2.5]{haiden}}}]
	Let $G$ be a split-generator of $\mathcal{T}$ and $F$ an endofunctor of $\mathcal{T}$. The \emph{entropy} of $F$ is defined to be the function $h_F\colon \mathbb{R}\rightarrow \mathbb{R}\cup\{-\infty\}$ given by the formula
	\[
	h_F(t)\coloneqq\lim_{n\to\infty}\frac{1}{n}\log(\delta_{G,F^n(G)}(t)).
	\]
\end{definition}
By \cite[Lemma 2.6]{haiden} the entropy of $F$ is well-defined and does not depend on the choice of a split-generator of $\mathcal{T}$. We now list some properties of the entropy function (see remarks after \cite[Lemma 2.6]{haiden}):
\begin{lemma}\label{entropy-properties}
	Let $F_1, F_2$ be endofunctors of $\mathcal{T}$. Then for all $t\in\mathbb{R}$ we have:
	\begin{enumerate}[noitemsep, label=(\arabic*)]
		\item If $F_1\equiv F_2$, then $h_{F_1}(t)=h_{F_2}(t)$.
		\item $h_{F_1^m}(t) = mh_{F_1}(t)$ for any $m\geq 1$.\qed
	\end{enumerate}
\end{lemma}

Let $X,Y\in\mathcal{T}$. We define the \emph{Ext-distance} function $\epsilon_{X, Y}\colon\mathbb{R}\rightarrow \mathbb{R}\cup\{\infty\}$ by the formula
\[
\epsilon_{X,Y}(t)\coloneqq \sum_{a\in\mathbb{Z}}\dim_\mathbb{K}\Hom_\mathcal{T}(X, \Sigma^aY)\cdot \exp(-at).
\]
Observe that if $\mathcal{T}$ is of finite type, then $\epsilon_{X, Y}(t)<\infty$ for any $t\in\mathbb{R}$. The Ext-distance can be used to calculate the entropy of an endofunctor of $\mathcal{T}$ in the case $\mathcal{T}$ is saturated. Examples of such categories are the categories of perfect complexes over $\Lambda$, where $\Lambda$ is a smooth proper dg-algebra over $\mathbb{K}$. In particular, we can use the below Lemma, when $\mathcal{T}=\derived$, where $\Lambda$ is a finite-dimensional $\mathbb{K}$-algebra of finite global dimension. 
\begin{lemma}[{\cite[Theorem 2.7]{haiden}}]\label{entropy-formula}
	Let $\mathcal{T}$ be saturated, $G$ a split-generator of $\mathcal{T}$ and $F$ an endofunctor of $\mathcal{T}$. Then
	\[
	h_F(t)=\lim_{n\to\infty}\frac{1}{n}\log(\epsilon_{G,F^n(G)}(t))
	\]
	for all $t\in\mathbb{R}$.\qed
\end{lemma}

We also have the following result regarding the entropy of the quasi-inverses of autoequivalences of $\mathcal{T}$, assuming that $\mathcal{T}$ has a \emph{Serre functor}, that is, an autoequivalence $\mathbf{S}$, such that for all $X,Y\in\mathcal{T}$ we have
\[
\Hom_{\mathcal{T}}(X,Y)\cong D(\Hom_{\mathcal{T}}(Y,\mathbf{S}(X))),
\]
where $D(-)$ denotes the standard duality.
\begin{lemma}[{\cite[Lemma 2.11]{fan-fu-ouchi}}]\label{all-funcs-are-inverse-regular}
	Let $\mathcal{T}$ be saturated, $F$ an autoequivalence of $\mathcal{T}$ and assume that $\mathcal{T}$ has a Serre functor. Then $h_{F^{-1}}(t)=h_F(-t)$ for all $t\in\mathbb{R}$.\qed
\end{lemma}

\subsection{Polynomial entropy}
Similarly to the previous subsection, $\mathcal{T}$ is a fixed triangulated category.
\begin{definition}[{\cite[Definition 2.4]{fan-fu-ouchi}}]
	Let $G$ be a split-generator of $\mathcal{T}$ and $F$ an endofunctor of $\mathcal{T}$. The \emph{polynomial entropy} of $F$ is defined to be the function $\hat{h}_F\colon \{t\in\mathbb{R}\;|\; h_F(t)\neq-\infty\}\rightarrow\mathbb{R}\cup\{\pm\infty\}$ given by the formula
	\[
	\hat{h}_F(t)\coloneqq \limsup_{n\to\infty}\frac{\log(\delta_{G, F^n(G)}(t))-nh_F(t)}{\log(n)}.
	\]
\end{definition}
The polynomial entropy $\hat{h}_F(t)$ is well-defined for any $t\in\mathbb{R}$ such that $h_F(t)\neq-\infty$ and does not depend on the choice of a split-generator \cite[Definition 2.4 and Lemma 2.6]{fan-fu-ouchi}. We have an obvious fact:
\begin{lemma}\label{equiv-functors-poly-entropy}
	Let $F_1,F_2$ be endofunctors of $\mathcal{T}$. If $F_1\equiv F_2$, then $\hat{h}_{F_1}(t)=\hat{h}_{F_2}(t)$ for all $t\in\mathbb{R}$ such that $h_{F_1}(t)=h_{F_2}(t)\neq-\infty$.\qed
\end{lemma}

Analogously to the entropy, in the case $\mathcal{T}$ is saturated, we can calculate the polynomial entropy using the Ext-distance function:
\begin{lemma}[{\cite[Lemma 2.7]{fan-fu-ouchi}, \cite[Lemma 2.12]{ciborski}}]\label{poly-entropy-formula}
	Assume that $\mathcal{T}$ is saturated. Let $G$ be a split-generator of $\mathcal{T}$ and $F$ an endofunctor of $\mathcal{T}$. Then
	\begin{enumerate}[noitemsep, label=(\arabic*)]
		\item $\hat{h}_F(t) = \limsup_{n\to\infty}\frac{\log(\epsilon_{G, F^n(G)}(t))-nh_F(t)}{\log(n)}$,
		\item $\hat{h}_{F}(t)=\lim_{n\to\infty}\frac{\log(\delta_{G, F^n(G)}(t))-nh_{F}(t)}{\log(n)}$ if and only if $\hat{h}_{F}(t)=\lim_{n\to\infty}\frac{\log(\epsilon_{G, F^n(G)}(t))-nh_{F}(t)}{\log(n)}$,
	\end{enumerate}
	for all $t\in\mathbb{R}$ such that $h_F(t)\neq-\infty$.\qed
\end{lemma}
We can also describe relationships between the polynomial entropy of an autoequivalence and the polynomial entropy of a power of thereof, as well as the polynomial entropy of its inverse.
\begin{lemma}[{\cite[Lemma 2.17]{ciborski}}]\label{cat-poly-powers-inverse}
	Let $F$ be an autoequivalence of $\mathcal{T}$ and $G$ a split-generator of $\mathcal{T}$. Fix $t\in\mathbb{R}$ such that $h_F(t)\neq-\infty$, $m>0$ and assume that \[\hat{h}_{F^{m}}(t) = \lim_{n\to\infty}\frac{\log(\delta_{G, F^{nm}(G)}(t))-nh_{F^m}(t)}{\log(n)}\]
	and $\delta_{G,F^{k}(G)}(t)>0$ for all $k\in\{-m+1,\ldots, 0,\ldots, m-1\}$. Then $\hat{h}_{F}(t)=\hat{h}_{F^m}(t)$.\qed
\end{lemma}
\begin{lemma}[{\cite[Lemma 2.11]{fan-fu-ouchi}, \cite[Lemma 2.18]{ciborski}}]\label{poly-ent-properties}
	Let $G$ be a split-generator of $\mathcal{T}$ and $F$ an autoequivalence on $\mathcal{T}$. Assume that $\mathcal{T}$ is saturated and has a Serre functor. Then $\hat{h}_{F^{-1}}(t)=\hat{h}_F(-t)$ for all $t\in\mathbb{R}$ such that $h_F(t)\neq-\infty$. Moreover, if for all $t\in\mathbb{R}$ such that $h_F(t)\neq-\infty$ we have
		\[
		\hat{h}_{F}(t)=\lim_{n\to\infty}\frac{\log(\epsilon_{G, F^n(G)}(t))-nh_F(t)}{\log(n)}
		\]
		then for all $t\in\mathbb{R}$ such that $h_F(t)\neq-\infty$ we also have
		\[
		\hat{h}_{F^{-1}}(t)=\lim_{n\to\infty}\frac{\log(\epsilon_{G,F^{-n}(G)}(t))-nh_{F^{-1}}(t)}{\log(n)}.\eqno\qed
		\]
\end{lemma}

We end this subsection with the following fact:
\begin{lemma}[{\cite[Proposition 2.21, Corollary 2.24]{ciborski}, \cite[Lemma 3.7(v)]{kikuta}, \cite[Lemma 6.1]{fan-fu-ouchi}}]\label{shift-properties}
	Let $\Lambda$ be a finite-dimensional $\mathbb{K}$-algebra, $G\in\mod\Lambda$ a split-generator of $\mathbf{D}^\mathrm{b}(\mod\Lambda)$ and $k\in\mathbb{Z}$. Then:
	\begin{enumerate}[noitemsep, label=(\arabic*)]
		\item $h_{\Sigma^k}(t)=kt$ and $\hat{h}_{\Sigma^k}(t)=\lim_{n\to\infty}\frac{\log(\delta_{G, \Sigma^{kn}(G)})-nh_{\Sigma^k}(t)}{\log(n)}=0$ for all $t\in\mathbb{R}$. Moreover, if $F$ is an endofunctor of $\mathbf{D}^\mathrm{b}(\mod\Lambda)$, then $h_{\Sigma^kF}(t)=kt+h_F(t)$ and $\hat{h}_{\Sigma^kF}(t)=\hat{h}_F(t)$ for all $t\in\mathbb{R}$.
		\item $\delta_{G,X}(t)>0$ for all $X\in\mathbf{D}^\mathrm{b}(\mod\Lambda)$ and $t\in\mathbb{R}$. \qed
	\end{enumerate}
\end{lemma}

\subsection{Twist functors}

We say that a triangulated category $\mathcal{T}$ is \emph{algebraic} if it is triangle equivalent to the stable category of some Frobenius category. Throughout this section we fix an algebraic Hom-finite, indecomposable triangulated category $\mathcal{T}$ of finite type, which has a Serre functor.
\begin{definition}[{\cite[Definition 4.2]{broomhead}}]\label{definition-exceptional-cycle}
	Assume that $n\geq 2$. A sequence $\mathbf{E}=(E_1,\ldots, E_n)$ of objects of $\mathcal{T}$ is called an \emph{exceptional $n$-cycle} if:
	\begin{enumerate}[noitemsep, label=(\arabic*)]
		\item $\Hom^\bullet_\mathcal{T}(E_i, E_i)\cong\mathbb{K}$ for all $i=1,\ldots, n$,
		\item there are integers $k_i$ such that $\mathbf{S}(E_i)\cong \Sigma^{k_i}E_{i+1}$ for all $i$, where $E_{n+1}\coloneqq E_1$,
		\item $\Hom^\bullet_\mathcal{T}(E_i, E_j)=0$ unless $j=i$, or $j=i+1$ and $i<n$, or $j=1$ and $i=n$,
	\end{enumerate}
	where $\Hom^\bullet_\mathcal{T}(A,B)\coloneqq \bigoplus_{k\in\mathbb{Z}}\Sigma^{-k}\Hom_\mathcal{T}(A, \Sigma^kB)$ is the \emph{graded homomorphism space} between $A,B\in\mathcal{T}$. We will use the notation $k_\mathbf{E}\coloneqq (k_1,\ldots, k_n)$ to denote the sequence of integers mentioned in (2). If $n=1$, then a sequence $\mathbf{E}=(E_1)$ with $E_1\in\mathcal{T}$ is an \emph{exceptional $1$-cycle} if there exists $k_1\in\mathbb{Z}$ such that $\mathbf{S}(E_1)\cong \Sigma^{k_1}E_1$ and $\Hom_{\mathcal{T}}^\bullet(E_1,E_1)\cong\mathbb{K}\oplus \Sigma^{-k_1}\mathbb{K}$. In this case we put $k_\mathbf{E}\coloneqq (k_1)$.
\end{definition}
We will refer to elements $\phi\in\Hom_{\mathcal{T}}(A,\Sigma^kB)$ as \emph{elements of degree $k$} for $k\in\mathbb{Z}$.
\begin{definition}\label{twist-functor-definition}
	Assume that $\mathbf{E}=(E_1,\ldots, E_n)$ is an exceptional $n$-cycle in $\mathcal{T}$. We define an endofunctor $F_\mathbf{E}\colon\mathcal{T}\rightarrow\mathcal{T}$ by the formula
	\[
	F_\mathbf{E}(-)\coloneqq\bigoplus_{i=1}^n\Hom^\bullet_\mathcal{T}(E_i, -)\otimes E_i.
	\]
	Then there exists a canonical evaluation morphism $F_\mathbf{E}\rightarrow \id_\mathcal{T}$ of functors. The cone of this natural transformation, denoted by $T_\mathbf{E}$, is called the \emph{twist functor} associated with $\mathbf{E}$. Our assumption that $\mathcal{T}$ is algebraic guarantees that $T_\mathbf{E}$ is a well-defined endofunctor of $\mathcal{T}$; see \cite[Subsection 3.1]{hochenegger-kalck-ploog} for details.
\end{definition}
\begin{remark}
	We will use the following isomorphism for calculating $F_\mathbf{E}$ for a given object $X\in\mathcal{T}$:
	\[
	F_\mathbf{E}(X)\cong \bigoplus_{i=1}^n\bigoplus_{k\in\mathbb{Z}} \Sigma^{k}E_i^{\oplus \dim_\mathbb{K}\Hom_{\mathcal{T}}(\Sigma^kE_i,X)}.
	\]
	Note that our assumption that $\mathcal{T}$ is of finite type guarantees that there are only finitely many non-zero direct summands in the above direct sum.
\end{remark}
We can easily calculate the action of a twist functor on the objects of its underlying exceptional cycle:
\begin{lemma}\label{te-on-exceptional-cycles}
	Assume that $\mathbf{E}=(E_1,\ldots, E_n)$ is an exceptional $n$-cycle in $\mathcal{T}$ with $k_\mathbf{E}=(k_1,\ldots, k_n)$. Then for $i=1,\ldots, n$ we have
	\[
	T_{\mathbf{E}}(\Sigma^lE_i)\cong\tau^{-1}(\Sigma^lE_i),
	\]
	for any $l\in\mathbb{Z}$.
\end{lemma}
\begin{proof}
	It follows from \cite[Lemma 2.30]{ciborski} that $T_{\mathbf{E}}(E_i)\cong\Sigma^{-k_{i-1}+1}E_{i-1}$ where $E_0\coloneqq E_n$. By the definition of an exceptional $n$-cycle we also have
	$$
	\Sigma\tau(E_{i-1})\cong \mathbf{S}(E_{i-1})\cong \Sigma^{k_{i-1}}E_{i},
	$$
	hence
	$$
	T_{\mathbf{E}}(E_i)\cong \Sigma^{-k_{i-1}+1}E_{i-1}\cong \tau^{-1}(E_i),
	$$
	which implies $T_\mathbf{E}(\Sigma^{l}E_i)\cong \tau^{-1}(\Sigma^lE_i)$ for any $l\in\mathbb{Z}$ and $i=1,\ldots, n$.
\end{proof}
By \cite[Theorem 4.5]{broomhead} every twist functor is necessarily an autoequivalence of $\mathcal{T}$. We also know that the twist functors behave well under equivalences:
\begin{lemma}[{\cite[Lemma 4.1]{broomhead}}]\label{twist-functor-conjugation}
	Let $\mathbf{E}$ be an exceptional $n$-cycle in $\mathcal{T}$ and let $\phi$ be an autoequivalence of $\mathcal{T}$. Then there exist a functorial isomorphism $T_{\phi(\mathbf{E})}\cong \phi\circ T_\mathbf{E}\circ \phi^{-1}$.\qed
\end{lemma}
Following \cite{guo-zhang}, we now introduce an equivalence relation between the exceptional cycles in $\mathcal{T}$. Let $\mathbf{E}=(E_1,\ldots, E_n)$ and $\mathbf{E}'=(E_1',\ldots, E_n')$ be two exceptional $n$-cycles in $\mathcal{T}$. Put $\sigma\coloneqq (1\; 2\;\cdots\; n)$, the cyclic permutation of length $n$. We write $\mathbf{E}\approx\mathbf{E}'$ if and only if there exist integers $t_1,\ldots, t_n, s$ such that $E_i'\cong\Sigma^{t_i}E_{\sigma^s(i)}$. The following is an easy observation:
\begin{lemma}\label{equivalent-cycles-give-same-twist}
	Let $\mathbf{E}$ and $\mathbf{E}'$ be two exceptional $n$-cycles in $\mathcal{T}$ such that $\mathbf{E}\approx\mathbf{E}'$. Then $T_\mathbf{E}\cong T_{\mathbf{E}'}$.\qed
\end{lemma}

\subsection{Gentle algebras}
A bound quiver $(Q,I)$ with $Q=(Q_0, Q_1, s, t)$, where $Q_0$ and $Q_1$ are finite sets, whose elements are called \emph{vertices} and \emph{arrows}, respectively, $s,t\colon Q_1\rightarrow Q_0$ are the functions which assign \emph{source} and \emph{target} vertex to a given arrow, is called \emph{gentle} if the following conditions are met:
\begin{enumerate}[noitemsep, label=(\arabic*)]
	\item for each $x\in Q_0$ there are at most two $\alpha\in Q_1$ such that $s(\alpha)=x$ and at most two $\alpha\in Q_1$ such that $t(\alpha)=x$,
	\item for each $\alpha\in Q_1$ there is at most one $\alpha'\in Q_1$ such that $s(\alpha')=t(\alpha)$ and $\alpha'\alpha\notin I$ and at most one $\alpha'\in Q_1$ such that $t(\alpha')=s(\alpha)$ and $\alpha\alpha'\notin I$,
	\item for each $\alpha\in Q_1$ there is at most one $\alpha'\in Q_1$ such that $s(\alpha')=t(\alpha)$ and $\alpha'\alpha\in I$ and at most one $\alpha'\in Q_1$ such that $t(\alpha')=s(\alpha)$ and $\alpha\alpha'\in I$,
	\item the quiver $Q$ is finite and connected, and the ideal $I$ is generated by paths of length 2.
\end{enumerate}
A finite-dimensional $\mathbb{K}$-algebra is called \emph{gentle} if it is isomorphic to the bound quiver algebra of a gentle quiver. Throughout this section, we will denote by $\Lambda=\mathbb{K}Q/I$ a gentle algebra of finite global dimension with $(Q,I)$ a gentle bound quiver.
\begin{remark}
	Any finite-dimensional $\mathbb{K}$-algebra $\Lambda$ of finite global dimension is a Gorenstein algebra, thus the category $\mathbf{D}^\mathrm{b}(\mod\Lambda)=\per(\Lambda)$ has the Serre functor $\mathbf{S}$ \cite[Theorem 6.4.6]{krause}. Moreover, we have $\mathbf{S}\cong \Sigma\circ\tau$, where $\tau$ is the Auslander--Reiten translation on $\derived$.
\end{remark}
We say that $\Lambda$ has \emph{$c$ cycles} (or is \emph{$c$-cycle}) if $c=|Q_1|-|Q_0|+1$. This number is invariant under derived equivalence \cite[Proposition B]{avella-alaminos-geiss}.

\subsubsection{Exceptional cycles and twist functors}\label{subsection-twist-functors}

Let $\Gamma\coloneqq\Gamma(\derived)$ be the Auslander--Reiten quiver of the category $\derived$. An indecomposable object $X\in\derived$, whose isomorphism class belongs to a component $C$ of $\Gamma$, is said to be \emph{at the mouth} of $C$ if in $\Gamma$ there exists exactly one direct predecessor of an isomorphism class of $X$. A combinatorial description of the isomorphism classes of the indecomposable objects in $\derived$ has been given in \cite{bekkert-merklen} by Bekkert and Merklen. In particular, an indecomposable object is either a string complex or a band complex (for the precise definitions, we refer to \cite{bekkert-merklen}). It follows from \cite[Main Theorem]{bobinski-2011} that every connected component of $\Gamma$ consists either of string complexes or of band complexes. Therefore, a component $C$ with non-empty mouth consists of string complexes if and only if it contains a string complex at its mouth. Such a component will be called \emph{characteristic}. By \cite[Proposition 4.3]{guo-zhang} any characteristic component $C$ is one of the shapes:
\[
\mathbb{Z}\vec{\mathbb{A}}_\infty, \hspace{0.5cm} \mathbb{Z}\vec{\mathbb{A}}_n\hspace{0.1cm}(n\geq 2), \hspace{0.5cm} \mathbb{Z}\vec{\mathbb{A}}_\infty/\langle\tau^n\rangle\hspace{0.1cm}\hspace{0.1cm}(n\geq 1). 
\] 
A $\Sigma$-orbit of a characteristic component $C$ is called a \emph{series of characteristic components} and we denote it by $[C]$.

Let $\Lambda\neq\mathbb{K}$. For every characteristic component $C$ there exists a minimal non-zero pair $\iota_{[C]}=(n,m)$ of non-negative integers such that $\Sigma^{m-n}X\cong\tau^n(X)$ for any indecomposable $X\in[C]$. We define a function $N_\Lambda\colon(\mathbb{Z}_{\geq 0})^2\rightarrow \mathbb{Z}_{\geq 0}$  by $$N_\Lambda(n,m)\coloneqq\#\{[C]\text{ -- a series of characteristic components of }\Gamma \text{ with } \iota_{[C]}=(n,m)\}.$$ We call $N_\Lambda$ the \emph{Avella-Alaminos--Geiss invariant} of $\Lambda$ (or \emph{AG-invariant} for short). By \cite[Theorem A, Theorem 16]{avella-alaminos-geiss}, $N_\Lambda$ is invariant under derived equivalence. Moreover, the support of $N_\Lambda$ is always finite. We will present the AG-invariant of $\Lambda$ as the list $[(n_1,m_1),\ldots, (n_p, m_p)]$ of pairs of integers such that the number of occurrences of a given pair $(n,m)$ in the list equals $N_\Lambda(n,m)$.

\begin{example}[{\cite[\S 7]{avella-alaminos-geiss}}]\label{ag-invariant-examples}
	Here, we present the values of the AG-invariants for some gentle algebras.
	\begin{enumerate}[noitemsep, label=(\arabic*)]
	\item \textbf{Dynkin type}. Let $\Lambda$ be a piecewise hereditary of Dynkin type $\mathbb{A}_n$ with $n>1$. Then its AG-invariant equals $[(n+1,n-1)]$. The unique series of characteristic components of $\Gamma(\derived)$ consists of just one characteristic component of the shape $\mathbb{Z}\vec{\mathbb{A}}_n$ \cite[Proposition I.5.6]{happel}.
	\item \textbf{One-cycle algebras}. The classification of gentle one-cycle algebras up to their derived equivalence has been given in \cite{assem-skowronski} and \cite{bobinski-geiss-skowronski}. If $\Lambda$ is one-cycle and satisfies the clock condition, then its AG-invariant equals $[(q,q),(p,p)]$ with $q,p\geq 1$. If it does not satisfy the clock condition, then the AG-invariant equals $[(q+r,q),(p-r,p)]$ with $1\leq r<p$ and $q\geq 0$.
\end{enumerate}
\end{example}

	The AG-invariant gives us also important information about the exceptional cycles in $\derived$:
\begin{proposition}[{\cite[Theorem 1.4]{guo-zhang}}]\label{except-cycles-classification}
	Let $\Lambda=\mathbb{K}Q/I$ be a gentle algebra with $\Lambda\neq\mathbb{K}$, where $Q$ is not of type $\mathbb{A}_3$.
	\begin{enumerate}[noitemsep, label=(\arabic*)]
		\item Let $C$ be a characteristic component of $\derived$ with $\iota_{[C]}=(n,m)$, and $X$ an indecomposable object at the mouth of $C$. Then
		\[
		(X,\tau(X),\ldots, \tau^{n-1}(X))
		\]
		\noindent is a unique exceptional cycle in $[C]$, up to the equivalence relation $\approx$.
		\item Any exceptional $n$-cycle in $\derived$ with $n\geq 2$ is given as in (1), up to $\approx$.
		\item A string complex $E$ form an exceptional 1-cycle if and only if $E$ is at the mouth of a characteristic component $C$ with $\iota_{[C]}=(1,d)$. \qed
	\end{enumerate}
\end{proposition}
\begin{remark}
	\begin{enumerate}[noitemsep, label=(\arabic*)]
		\item If $Q$ is of type $\mathbb{A}_3$, then $\Lambda$ is derived equivalent to the path algebra of the quiver $\vec{\mathbb{A}}_3\coloneqq 1\rightarrow 2\rightarrow 3$. In this case there are two exceptional cycles in $\mathbf{D}^\mathrm{b}(\mod\mathbb{K}\vec{\mathbb{A}}_3)$, up to the relation $\approx$, namely $\mathbf{E}_{1,\mathbb{A}_3}=(P_3, P_1, I_1, S_2)$ and $
		\mathbf{E}'_{1,\mathbb{A}_3}=(P_2, I_2)$, where $P_i$ (resp. $I_i, S_i$) denotes the indecomposable projective (resp. injective, simple) module associated with the vertex $i\in\{1,2,3\}$. Here, $\mathbf{E}_{1,\mathbb{A}_3}$ consists of objects at the mouth of the characteristic component, while $\mathbf{E}'_{1,\mathbb{A}_3}$ does not. It follows that if $H\colon\mathbf{D}^\mathrm{b}(\mod\mathbb{K}\vec{\mathbb{A}}_3)\rightarrow\derived$ is a derived equivalence, then $\mathbf{E}_1\coloneqq H(\mathbf{E}_{1,\mathbb{A}_3})$ and $\mathbf{E}_1'\coloneqq H(\mathbf{E}'_{1,,\mathbb{A}_3})$ are the unique exceptional cycles in $\derived$, up to $\approx$. Again, $\mathbf{E}_1$ consists of objects at the mouth of the characteristic component of $\Gamma(\derived)$, while $\mathbf{E}_1'$ does not.
		\item If $\Lambda=\mathbb{K}$, then $\ind\derived=\{\Sigma^k\Lambda\}_{k\in\mathbb{Z}}$ and its Auslander--Reiten quiver has no characteristic components. In this case, there exists a unique exceptional cycle $\mathbf{E}_1=(\Lambda,\Lambda)$, up to the relation $\approx$.
		\item It might be possible that in $\derived$ there also exist exceptional cycles which consist of band complexes (see, for example \cite[Example 7.2]{guo-zhang}). However, they are beyond the scope of this paper.
	\end{enumerate}
\end{remark}
We are able to deduce relationship between the Auslander--Reiten translation $\tau$ on $\derived$ and the twist functors associated with the exceptional cycles located at the mouths of the characteristic components:
\begin{lemma}\label{twist-functors-are-tau}
	Let $\Lambda$ be as above and $\mathbf{E}$ an exceptional cycle at the mouth of a characteristic component $C$ of $\Gamma(\derived)$. Then $T_\mathbf{E}(X)\cong\tau^{-1}(X)$ for all $X\in [C]$.
\end{lemma}
\begin{proof}
	Due to the characterization given in Proposition \ref{except-cycles-classification} and the remarks below it, the mouths of the components in $[C]$ consist precisely of the objects in the $\Sigma$-orbit of the objects in $\mathbf{E}$. Therefore, the description of the action of $T_{\mathbf{E}}$ on $\Sigma^k\mathbf{E}$ given in Lemma \ref{te-on-exceptional-cycles} extends to the entire $[C]$. 
\end{proof}
We immediately deduce the following result:
\begin{corollary}\label{twist-functors-on-dynkin-type}
	Let $\Lambda$ be piecewise hereditary of type $\mathbb{A}_n$. If $n\neq 3$ and $\mathbf{E}_1$ is the unique exceptional cycle in $\derived$ up to $\approx$, then $T_{\mathbf{E}_1}\cong\tau^{-1}$ and if $n=1$, we also have $T_{\mathbf{E}_1}\cong\Sigma$. If $n=3$, then $T_{\mathbf{E}_1}\cong \tau^{-1}$ and $T_{\mathbf{E}_1'}\cong\Sigma\circ\tau$, where $\mathbf{E}_1$ and $\mathbf{E}_1'$ are as in Remark after Proposition \ref{except-cycles-classification}.
\end{corollary}
\begin{proof}
	Assume that $n>1$. By \cite[Theorem 0.1, Corollary 0.3]{miyachi-yekutieli}, the group of derived autoequivalences of $\Lambda$ is abelian and generated by $\Sigma$ and $\tau$ up to the relation $\tau^{n+1}\cong\Sigma^{-2}$. This implies in particular, that derived autoequivalences of $\Lambda$ are uniquely determined by their action on objects. Since by Lemma \ref{twist-functors-are-tau} we have $T_{\mathbf{E}_1}\equiv \tau^{-1}$, we must also have $T_{\mathbf{E}_1}\cong\tau^{-1}$.
	
	Assume now $n=3$ and consider the twist functor $T_{\mathbf{E}_{1,\mathbb{A}_3}'}$ on $\mathbf{D}^\mathrm{b}(\mod\mathbb{K}\vec{\mathbb{A}}_3)$. Observe first that by Lemma \ref{te-on-exceptional-cycles} and the structure of $\Gamma(\mathbf{D}^\mathrm{b}(\mod\mathbb{K}\vec{\mathbb{A}}_3))$ we have $T_{\mathbf{E}_{1,\mathbb{A}_3}'}(X)\cong\tau^{-1}(X)\cong\Sigma\tau(X)$ with $X\in\{P_2, I_2\}$. For the remaining modules, consider the following exact triangle:
	\begin{equation*}
		\begin{tikzcd}[row sep=small]
			F_{\mathbf{E}_{1,\mathbb{A}_3}'}(P_1)\arrow[r]&P_1\arrow[r]&T_{\mathbf{E}_{1,\mathbb{A}_3}'}(P_1)\arrow[r]&\Sigma F_{\mathbf{E}_{1,\mathbb{A}_3}'}(P_1).
		\end{tikzcd}
	\end{equation*}
	We can calculate that $F_{\mathbf{E}_{1,\mathbb{A}_3}'}(P_1)=P_2$ and therefore $T_{\mathbf{E}_{1,\mathbb{A}_3}'}(P_1)\cong I_1\cong\Sigma\tau(P_1)$. Let $X\in\{I_1, S_2, P_3\}$. There exist $k_X,l_X\in\mathbb{Z}$ such that $\Sigma^{k_X}\tau^{l_X}(P_1)\cong X$. We have
	\begin{equation*}
		\begin{split}
			T_{\mathbf{E}_{1,\mathbb{A}_3}'}(X)\cong T_{\mathbf{E}_{1,\mathbb{A}_3}'}(\Sigma^{k_X}\tau^{l_X}(P_1))\cong \Sigma^{k_X}\tau^{l_X}(T_{\mathbf{E}_{1,\mathbb{A}_3}'}(P_1))\cong\Sigma^{k_X}\tau^{l_X}(\Sigma\tau(P_1))\cong\Sigma\tau(X).
		\end{split}
	\end{equation*}
	We deduce that $T_{\mathbf{E}_{1,\mathbb{A}_3}'}\cong\Sigma\circ\tau$ (which is the Serre functor on $\mathbf{D}^\mathrm{b}(\mod\mathbb{K}\vec{\mathbb{A}}_3))$. The claim for arbitrary $\Lambda$ piecewise hereditary of type $\mathbb{A}_3$ follows from Lemma \ref{twist-functor-conjugation} and the fact that any derived equivalence of $\Lambda$ and $\mathbb{K}\vec{\mathbb{A}}_3$ preserves the Serre functors \cite[Lemma 1.30]{huybrechts}.
	
	Finally assume $n=1$, i.e.\ $\Lambda=\mathbb{K}$. By \cite[Proposition 3.4]{yekutieli} the group of derived autoequivalences of $\Lambda$ is generated by $\Sigma$. It can also be shown that $\Sigma^{-1}\mathbb{K}\xrightarrow{0}0\xrightarrow{0}\mathbb{K}\xrightarrow{\id_{\mathbb{K}}}\mathbb{K}$ is an Auslander--Reiten triangle in $\derived$, hence $\tau\cong\Sigma^{-1}$. We can easily calculate that $F_{\mathbf{E}_1}(\Lambda)=\Lambda\oplus\Lambda$ and $T_{\mathbf{E}_1}(\Lambda)=\Sigma\Lambda$. Thus $T_{\mathbf{E}_1}\cong\Sigma\cong\tau^{-1}$.
\end{proof}

\begin{proposition}\label{twists-are-abelian}
	Let $\mathbf{E}_i$ and $\mathbf{E}_j$ be two exceptional cycles in $\derived$, which consist of the string complexes. Then  $T_{\mathbf{E}_i}\circ T_{\mathbf{E}_j}\cong T_{\mathbf{E}_j}\circ T_{\mathbf{E}_i}$.
\end{proposition}
\begin{proof}
	If $\Lambda$ is piecewise hereditary of Dynkin type, then the claim follows from Corollary \ref{twist-functors-on-dynkin-type}. Thus, assume that $\Lambda$ is not piecewise hereditary of Dynkin type.
	
	If $\mathbf{E}_i$ and $\mathbf{E}_j$ are in the same series of  characteristic components, then by Proposition \ref{except-cycles-classification}(1) we have $\mathbf{E}_i\approx\mathbf{E}_j$ and the claim follows from Lemma \ref{equivalent-cycles-give-same-twist}.
	
	Assume that $\mathbf{E}_i$ and $\mathbf{E}_j$ are in different series of characteristic components. It follows from \cite[Corollary 1.3]{guo-zhang} that $F_{\mathbf{E}_i}(\mathbf{E}_j)=0$, which implies $T_{\mathbf{E}_i}(\mathbf{E}_j)=\mathbf{E}_j$. Therefore by Lemma \ref{twist-functor-conjugation} we have $T_{\mathbf{E}_i}\circ T_{\mathbf{E}_j}\circ T_{\mathbf{E}_i}^{-1}\cong T_{T_{\mathbf{E}_i(\mathbf{E}_j)}}=T_{\mathbf{E}_j}$.
\end{proof}

\subsubsection{Geometric model}\label{section-geometric-model}
In this section we will present a way of viewing the bounded derived category of $\Lambda$ via the geometric model introduced in \cite{opper}. We assume that $\Lambda\neq\mathbb{K}$ throughout the rest of Section \ref{section-2}.
\begin{definition}\label{definition-marked-surface}
	A pair $(S, \mathcal{M})$ is called a \emph{marked surface} if:
	\begin{enumerate}[noitemsep, label=(\arabic*)]
		\item $S$ is a smooth compact oriented surface with non-empty boundary $B(S)$,
		\item $\mathcal{M}$ is a set of \emph{marked points} which lie on the boundary $B(S)$.
	\end{enumerate} 
\end{definition}
\begin{remark}
	\phantom{p}
	\begin{enumerate}[noitemsep, label=(\arabic*)]
		\item Throughout the rest of this paper we fix the clockwise orientation on $S$, that is, moving along the boundary, we have the interior of $S$ on our left side. 
		\item By \cite[Theorem 1.1]{farb-margalit}, $S$ is uniquely determined, up to homeomorphism by its genus $g$ and the number $p$ of boundary components. 
	\end{enumerate}
\end{remark}
For a given curve $\sigma$, we denote by $s(\sigma)$ and $t(\sigma)$ its starting and ending point, respectively. By $\sigma^{-1}$ we understand the inverse curve, i.e.\ $\sigma^{-1}(t)\coloneqq\sigma(1-t)$ for $t\in[0,1]$. If $\sigma_1,\sigma_2$ are two curves in $S$ such that $t(\sigma_1)=s(\sigma_2)$, then by $\sigma_2\cdot\sigma_1$ we denote the composition of these curves. We say that a curve $\sigma$ is \emph{proper} if $\sigma^{-1}(B(S))=\{0,1\}$.

A \emph{lamination} on $S$ is a finite set of pairwise non-intersecting proper curves on $S$ with no self-intersections and with endpoints on $B(S)\setminus\mathcal{M}$, considered up to homotopy relative to $\mathcal{M}$ within the class of proper curves. The homotopy classes of the elements of the laminations are called \emph{laminates}.

An \emph{arc} in $S$ is the homotopy class of a proper curve with endpoints in $\mathcal{M}$, relative to these endpoints, within the class of proper curves. For a given arc $\gamma$, we can define its starting and ending point $s(\gamma)$ and $t(\gamma)$, respectively, and the composition $\xi\cdot\gamma$ if $t(\gamma)=s(\xi)$. A \emph{closed curve} in $S$ is the free homotopy class of the non-contractible curves whose starting and ending point coincide. If $\gamma$ is an arc or a closed curve and $\sigma$ its representative, then by $\gamma^{-1}$ we denote the respective homotopy class of the curve $\sigma^{-1}$. 

Whenever we consider a finite set of curves in $S$, we assume that they are in \emph{minimal position}, that is, the number of intersections of each pair (of not necessarily distinct) curves in this set is minimal in their respective homotopy class. We say that an arc or a closed curve is \emph{simple} if it does not intersect itself in the interior of $S$. If $\sigma,\sigma'$ are homotopy representatives of the same arc or closed curve, we write $\sigma\simeq\sigma'$.

We call a curve $\sigma\colon [0,1]\rightarrow B(S)$ a \emph{proper boundary segment} of $S$, if $\sigma|_{(0,1)}$ is an injection. The curve $\sigma$ is a \emph{boundary segment} of $S$, if $\sigma$ is a non-constant subcurve of $\sigma_0^k=\sigma_0\cdot\ldots\cdot\sigma_0$, where $k>0$ and $\sigma_0$ is a proper boundary segment, such that $\sigma_0(0)=\sigma_0(1)$. We say that an arc $\gamma$ is \emph{homotopic to a (proper) boundary segment} $\sigma$ if $\sigma$ is a homotopy representative of $\gamma$, relative to its endpoints, not considered in the class of proper curves.

By \cite[Definition 1.8]{opper}, if $\Lambda=\mathbb{K}Q/I$ is a gentle algebra, there exists a marked surface $S_\Lambda=(S_\Lambda,\mathcal{M}_\Lambda)$ and a collection of simple arcs $\Delta$ in $S_\Lambda$ such that:
\begin{itemize}[noitemsep]
	\item there exists a bijection between the marked points in $\mathcal{M}_\Lambda$ and the set $\mathcal{M}\cup\mathcal{M}_0$, where $\mathcal{M}$ is the set of paths $\omega$ in $Q$ such that $\omega\notin I$ and for any arrow $\alpha\in Q_1$ we have $\alpha\omega\in I$ and $\omega\alpha\in I$, and $\mathcal{M}_0$ is the set of trivial paths $\varepsilon_v$ such that either $v$ is adjacent to precisely one arrow, or $v$ is the target of exactly one arrow $\alpha$ and the source of exactly one arrow $\beta$ such that $\alpha\beta\notin I$;
	\item the arcs of $\Delta$ do not intersect each other in the interior of $S_\Lambda$ and are in bijection with the vertices of $Q$.
\end{itemize}
By \cite[Proposition 1.16]{opper} the set $\Delta$ induces a unique lamination $\Delta^*$, up to taking the inverses $(-)^{-1}$ of laminates from any subset of $\Delta^*$, such that:
\begin{itemize}[noitemsep]
	\item for each arc $\gamma\in\Delta$ there exists exactly one $\ell\in\Delta^*$ such that $\ell$ intersects $\gamma$ and no other arc in $\Delta$,
	\item there are no curves in $\Delta^*$ other than the ones which satisfy the above condition,
	\item if $\ell_i,\ell_j\in\Delta^*$ are the laminates which cross the arcs of $\Delta$ corresponding to the vertices $i,j\in Q_0$, respectively, and $\ell_i,\ell_j$ are joined by a boundary segment $s$ in $B(S_\Lambda)\setminus\mathcal{M}_\Lambda$, along the orientation of the boundary, such that no other laminate has an endpoint on $s$, then there exists a corresponding arrow $\alpha\colon i\rightarrow j$ in $Q_1$.
\end{itemize}
If $(S,\mathcal{M})$ is a marked surface and $\Delta^*$ a lamination on it, we will refer to the triple $(S,\mathcal{M},\Delta^*)$ as a \emph{marked surface with lamination}. We assume that all the considered marked surfaces with laminations arise from gentle algebras, i.e.\ for given $(S,\mathcal{M},\Delta^*)$ there exists a gentle algebra $\Lambda$ such that $(S,\mathcal{M},\Delta^*)=(S_\Lambda,\mathcal{M}_\Lambda,\Delta^*)$, where $(S_\Lambda,\mathcal{M}_\Lambda,\Delta^*)$ is constructed in the way described above. The orientation of the laminates is arbitrary, although fixed for a given marked surface with lamination.

In some situations we know the shape of the surface $S_\Lambda$, knowing the number of cycles in $\Lambda$:
\begin{lemma}[{\cite[Corollary 1.23, 1.24]{opper}}]\label{shape-of-surface-vs-cycles}
	\phantom{p}
	\begin{enumerate}[noitemsep, label=(\arabic*)]
		\item $S_\Lambda$ is a disk if and only if $\Lambda$ is piecewise hereditary of Dynkin type.
		\item $S_\Lambda$ is an annulus if and only if $\Lambda$ is one-cycle.\qed
	\end{enumerate}
\end{lemma}

We have the following:
\begin{lemma}[{\cite[Lemma 2.7]{opper}}]\label{dissection-lemma}
	Let $(S,\mathcal{M}, \Delta^*)$ be a marked surface with lamination. Then: 	\begin{enumerate}[noitemsep, label=(\arabic*)]
		\item The lamination $\Delta^*$ dissects $S$ into polygons whose edges are either laminates or boundary segments.
		\item Each polygon contains exactly one marked point.
		\item Every boundary component of $S$ contains the endpoint of at least one laminate.\qed
	\end{enumerate}
\end{lemma}
The correspondence between the gentle algebras and their marked surfaces with lamination allows to express the AG-invariant in terms of the geometric model:
\begin{proposition}[{\cite[Theorem 6.1]{opper}}]\label{ag-invariant}
	Let $(S_\Lambda, \mathcal{M}_\Lambda, \Delta^*)$ be the marked surface with lamination associated with the gentle algebra $\Lambda$ and let $B_1,\ldots, B_p$ be the components of $B(S_\Lambda)$. Then the AG-invariant of $\Lambda$ is given by the multiset of pairs $(b_i, c_i)$ for $i=1,\ldots, p$, where:
	\begin{itemize}[noitemsep]
		\item $b_i$ is the number of marked points on $B_i$,
		\item $c_i=l_i-b_i$, where $l_i$ denotes the number of laminates starting or ending on $B_i$. If a laminate $\ell\in\Delta^*$ has both of its endpoints on $B_i$, then it is counted twice.\qed
	\end{itemize}
\end{proposition}
\begin{remark}
	The assumption that $\Lambda$ has finite global dimension implies that $b_i>0$ for all $i=1,\ldots, p$. In other words, there are no boundary components without marked points.
\end{remark}
From now on, we assume that $N_\Lambda=[(b_1,c_1),\ldots, (b_p,c_p)]$ and we denote by $B_i$ the component of $B(S_\Lambda)$, which corresponds to the pair $(b_i,c_i)$ of $N_\Lambda$ for $i=1,\ldots,p$.

\subsubsection{Objects and morphisms in the bounded derived category}\label{subsection-objects-and-morphisms-geometric}
Let $(S,\mathcal{M},\Delta^*)$ be a marked surface with lamination. We assume that whenever an arc or a closed curve $\gamma$ in $S$ crosses a laminate $\ell\in\Delta^*$, then it crosses it transversally. Our first goal is to describe arcs or closed curves in terms of intersections with $\Delta^*$. Although this has been stated in \cite[Section 2.2]{opper}, we will slightly modify the notion for the sake of our calculations.

\begin{figure}[h]
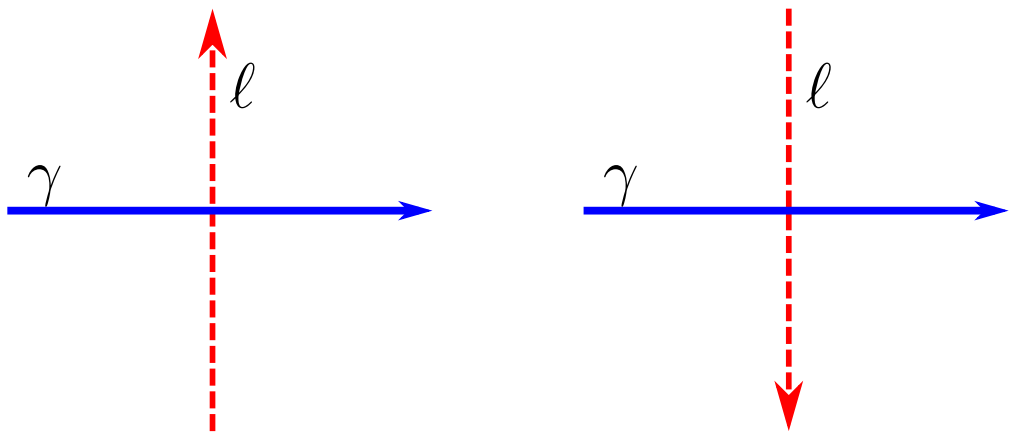

	\begin{center}
		\includesvg[width=80pt]{crossing-positive}\hspace{1cm}\includesvg[width=80pt]{crossing-negative}
	\end{center}
	\caption{Intersection with positive and negative orientation.}\label{orientation-figure}
\end{figure}

Let $p\in\gamma\cap\ell$ be an intersection. We say that $p$ has \emph{positive orientation} (resp. \emph{negative orientation}) if locally the intersection looks as on the left (resp. right) figure on Figure \ref{orientation-figure}.

If $\sigma$ is a homotopy representative of an arc or a closed curve $\gamma$, then we define by $L_\sigma$ the sequence of oriented intersections with laminates of $\Delta^*$. Moreover, if $\gamma$ is a closed curve, then $L_\sigma$ is defined up to a cyclic permutation of the elements. We denote the elements of $L_\sigma$ by $\ell^\varepsilon$, where $\ell\in\Delta^*$ is a laminate $\sigma$ intersects and $\varepsilon\in\{\pm 1\}$ describes the orientation of this intersection. If $\sigma$ does not cross any laminate, then we write $L_\sigma\coloneqq \varnothing$. If $\gamma$ is an arc, we denote by $\Red(L_\sigma)$ the \emph{reduced} sequence of laminates in $L_\sigma$, that is, the sequence obtained from $L_\sigma$ by cancelling out contiguous elements of the form $\ell^\varepsilon, \ell^{-\varepsilon}$. If $\gamma$ is a closed curve, we write instead $\CRed(L_\sigma)$ to denote the \emph{cyclically reduced} sequence of laminates, i.e reduced up to a cyclic permutation of $L_\sigma$. If $L, L'$ are two sequences of intersections with laminates, we denote by $L\cdot L'$ the concatenation of $L$ and $L'$. If $L\coloneqq(\ell_1^{\varepsilon_1},\ldots, \ell_n^{\varepsilon_n})$ is a sequence of oriented intersections with laminates of $\Delta^*$, we denote by $\langle \ell_1^{\varepsilon_1},\ldots, \ell_n^{\varepsilon_n}\rangle$ the equivalence class of $L$ under cyclic permutations of its elements. We first present a few technical observations.
\begin{lemma}
	Let $(S,\mathcal{M},\Delta^*)$ be a marked surface with lamination and  $\sigma$ be a curve in $(S,\mathcal{M},\Delta^*)$. Then $\sigma$ is in minimal position with respect to $\Delta^*$ if and only if $L_\sigma$ does not contain any contiguous sequence of the form $(\ell^\varepsilon, \ell^{-\varepsilon})$ for some $\ell\in\Delta^*$ and $\varepsilon\in\{\pm 1\}$ and if $\sigma$ is closed, $L_\sigma$ has this property with respect to a cyclic permutation of its elements.
\end{lemma}
\begin{proof}[Proof (sketch)]
	Recall that by \cite[Proposition 1.7 and Section 1.2.7]{farb-margalit}, $\sigma$ is in minimal position with respect to $\Delta^*$ if and only if $\sigma$ does not form any bigons with the laminates. Two consecutive intersections between $\sigma$ and $\ell$ form a bigon if and only if their orientations are different, thus $\sigma$ forms a bigon with $\ell$ if and only if $(\ell^\varepsilon, \ell^{-\varepsilon})\subseteq L_\sigma$ (possibly up to cyclic permutation) for some $\varepsilon\in\{\pm 1\}$.
\end{proof}
Note that a (cyclic) reduction corresponds to a process of finding a homotopy representative of a given curve by ``pulling" the curve back from a polygon of $S$ so that it does not form a bigon with a laminate being its edge.
\begin{lemma}\label{curves-combinatorial-description}
	Let $\sigma_1, \sigma_2$ be curves in $S$.
	\begin{enumerate}[noitemsep, label=(\arabic*)]
		\item Let $\sigma_1, \sigma_2$ be homotopy representatives of arcs. Then $\sigma_1\simeq\sigma_2$ if and only if $\Red(L_{\sigma_1})=\Red(L_{\sigma_2})$.
		\item Let $\sigma_1, \sigma_2$ be such that $s(\sigma_i)=t(\sigma_i)$ for $i=1,2$. Then $\sigma_1$ and $\sigma_2$ are freely homotopic if and only if $\CRed(L_{\sigma_1})=\CRed(L_{\sigma_2})$ up to cyclic permutation.\qed
	\end{enumerate}
\end{lemma}

Based on the above, if $\gamma$ is an arc, we define $L_\gamma\coloneqq\Red(L_\sigma)$, where $\sigma$ is any homotopy representative of $\gamma$. If $\gamma$ is a closed curve, we put $L_\gamma\coloneqq \CRed(L_\sigma)$, where $\sigma$ is homotopy representative of $\gamma$, up to a cyclic permutation of $L_\sigma$. Let $\mathfrak{l},\mathfrak{l}',\mathfrak{l}''$ be reduced sequences of oriented intersections with laminates. We define a sequence $\mathfrak{l}\star\mathfrak{l}'\coloneqq \Red(\mathfrak{l}\cdot\mathfrak{l}')$, which is the \emph{reduced concatenation} of the sequences $\mathfrak{l}$ and $\mathfrak{l}'$. We have $\mathfrak{l}\star(\mathfrak{l}'\star\mathfrak{l}'')=(\mathfrak{l}\star\mathfrak{l}')\star \mathfrak{l}''$. This can shown using the same arguments as in the case of the associativity property for the free groups. Moreover, if $\gamma$ is an arc with $L_\gamma=(\ell_1^{\varepsilon_1}, \ldots, \ell_n^{\varepsilon_n})$, then $L_{\gamma^{-1}}=(\ell_n^{-\varepsilon_n},\ldots, \ell_1^{-\varepsilon_1})$, and if $\gamma$ is a closed curve with $L_\gamma=\langle\ell_1^{\varepsilon_1}, \ldots, \ell_n^{\varepsilon_n}\rangle$, then $L_{\gamma^{-1}}=\langle\ell_n^{-\varepsilon_n},\ldots, \ell_1^{-\varepsilon_1}\rangle$.

The next fact follows from the definition of the sequences $L_\gamma$:
\begin{lemma}\label{star-action-on-two-sequences}
	Let $\gamma_1,\gamma_2$ be arcs such that $t(\gamma_1)=s(\gamma_2)$. Then $L_{\gamma_2\cdot\gamma_1}=L_{\gamma_1}\star L_{\gamma_2}$.\qed
\end{lemma}
A \emph{grading} on an arc $\gamma$ is a function $f\colon L_\gamma\rightarrow\mathbb{Z}$, which has the following property. Let $(\ell^\varepsilon,\ell'^{\varepsilon'})\subseteq L_\gamma$ be a contiguous subsequence of $L_{\gamma}$. The laminates $\ell$ and $\ell'$ are edges of a polygon $\mathbb{P}$ in $S_\Lambda$ which by Lemma \ref{dissection-lemma}(2) contains exactly one marked point $x$. Then
\begin{equation}\label{grading-formula}
f(\ell'^{\varepsilon'})=\begin{cases*}
	f(\ell^\varepsilon)+1 & if $x$ is to the left of $\gamma$ in $\mathbb{P}$,\\
	f(\ell^\varepsilon)-1 & if $x$ is to the right of $\gamma$ in $\mathbb{P}$.
\end{cases*}
\end{equation}
 An arc $\gamma$ together with a grading $f$ is called a \emph{graded arc}. If $L_{\gamma}=(\ell_1^{\varepsilon_1},\ldots,\ell_n^{\varepsilon_n})$, then we will sometimes write $f$ as a sequence $(f(\ell_1^{\varepsilon_1}),\ldots,f(\ell_n^{\varepsilon_n}))$. For a given graded arc $(\gamma,f)$ we can define its inverse $(\gamma,f)^{-1}\coloneqq(\gamma^{-1}, f^{-1})$, where $f^{-1}\coloneqq(f(\ell_n^{-\varepsilon_n}),\ldots,f(\ell_1^{-\varepsilon_1}))$. It is easy to verify that $f^{-1}$ is a correctly defined grading on $L_{\gamma^{-1}}$.
 
 By \cite[Lemma 2.16]{opper} and \cite[Definition 2]{bekkert-merklen} there exists a function $\Theta$ that maps a graded arc $(\gamma,f)$, that intersects at least one laminate to a string complex $P_{\gamma,f}\coloneqq\Theta((\gamma,f))\in\ind\derived$. It follows from the construction of $\Theta$ that $P_{\gamma^{-1},f^{-1}}\cong P_{\gamma,f}$. We have the following correspondence: 
\begin{proposition}[{\cite[Theorem 2.13]{opper}}]\label{curves-to-strings-bijection}
	Let $(S_\Lambda, \mathcal{M}_\Lambda, \Delta^*)$ be a marked surface with lamination corresponding to a gentle algebra $\Lambda$. The map $\Theta$ yields a bijection between the set of graded arcs which intersect at least one laminate, up to $(-)^{-1}$, and the isomorphism classes of the string complexes in $\ind\derived$. Moreover, under this bijection, $\{P_{\gamma,0}\;|\;\gamma\in\Delta\}$ forms the complete set of representatives of indecomposable projective modules in $\mod\Lambda$. \qed
\end{proposition}
For any $k\in\mathbb{Z}$ we have $\Sigma^k P_{\gamma,f}=P_{\gamma,\Sigma^k(f)}$, where $\Sigma^k(f)(\ell^{\varepsilon})=f(\ell^\varepsilon)-k$. If $\gamma$ does not cross any laminate, or equivalently, $\gamma$ is retractible to a point, then $P_{\gamma,f}\coloneqq 0$. 

We can state the following result here:
\begin{lemma}\label{non-homotopic-laminates-and-curves}
	Suppose that $(S,\mathcal{M}, \Delta^*)$ is a marked surface with lamination and that $S$ is not a disk. Then:
	\begin{enumerate}[noitemsep, label=(\arabic*)]
		\item for every boundary component $B$ there exists an arc $\gamma\in\Delta$ which is not homotopic to a boundary segment of $B$ and has at least one endpoint on $B$,
		\item for every boundary component $B$ there exists a laminate $\ell\in\Delta^*$, which is not homotopic to a boundary segment of $B$ and has at least one endpoint on $B$.
	\end{enumerate}
\end{lemma}
\begin{proof}
	(1) is stated in \cite[Lemma 2.1]{chang-schroll}. For (2), suppose that all laminates with endpoints on $B$ are homotopic to boundary segments of $B$. Fix a marked point $x\in B$ and let $\gamma_1,\gamma_2$ be arcs that both start and end at $x$, such that $\gamma_1,\gamma_2$ are homotopic to $\beta_i^{k_1}$ and $\beta_i^{k_2}$ with $k_1,k_2>0$, $k_1\neq k_2$, respectively, where $\beta_i\colon [0,1]\rightarrow B$ is a proper boundary segment of $B$ such that $\beta_i(0)=\beta_i(1)=x$. Then $L_{\gamma_1}=L_{\gamma_2}$ and, if we consider graded arcs $(\gamma_1,f), (\gamma_2,f)$ for some grading $f$, then they represent the same string complex, a contradiction with Propositon \ref{curves-to-strings-bijection}, since $\gamma_1\neq\gamma_2$.
\end{proof}

Let $(\gamma,f)$ and $(\xi,g)$ be two graded arcs in $S$ and assume that representatives $\gamma'$ and $\xi'$ of $\gamma$ and $\xi$, respectively, intersect in a point $q$ lying in a polygon $\mathbb{P}$. Choose $\ell_1^{\varepsilon_1}\in L_\gamma$ and $\ell_2^{\varepsilon_2}\in L_\xi$ such that $\ell_1$ comes before $\ell_2$ in the counter-clockwise orientation of $\mathbb{P}$, starting from the unique marked point in $\mathbb{P}$. Then we say that we have a \emph{graded intersection} $\mathbf{a}$ from $(\gamma,f)$ to $(\xi,g)$ of degree $|\mathbf{a}|\coloneqq g(\ell_2^{\varepsilon_2})-f(\ell_1^{\varepsilon_1})$. The choice of $\ell_1, \ell_2$ may not be unique, but the degree does not depend on this choice. We have:
\begin{proposition}[{\cite[Theorem 3.3]{opper}, \cite[Proposition 1.16]{chang-schroll}}]
Let $(\gamma, f)$ and $(\xi, g)$ be graded arcs. There exists a bijection between the set of the graded intersections from $(\gamma, f)$ to $(\xi,g)$ and elements of a basis of the graded $\Hom$-space $\Hom^\bullet_{\derived}(P_{\gamma,f}, P_{\xi,g})$, such that a graded intersection $\mathbf{a}$ corresponds to a morphism $P_{\gamma,f}\rightarrow \Sigma^{|\mathbf{a}|}P_{\xi,g}$.\qed
\end{proposition}
From now on, we will denote the graded basis of $\Hom^\bullet_{\derived}(P_{\gamma,f}, P_{\xi,g})$ obtained using the above proposition by $\mathfrak{B}(P_{\gamma, f}, P_{\xi,g})$ and we will refer to it as the \emph{standard basis}. If $\phi\in\mathfrak{B}(P_{\gamma,f}, P_{\xi_g})$, then we call $\phi$ a \emph{standard basis element}. If $\phi$ is induced by an oriented intersection located at the boundary, we call $\phi$ a \emph{boundary standard basis element}.

Some standard basis elements behave well under composition:
\begin{lemma}[{\cite[Corollary I.7.2]{opper-thesis}}]\label{composition-of-morphisms}
	Let $\phi\colon P_{\gamma, f}\rightarrow P_{\xi,g}$ be a standard basis element and $\psi\colon P_{\xi,g}\rightarrow P_{\eta,h}$ a boundary standard basis element. Then $\psi\circ\phi$ is a scalar multiple of a standard basis element.\qed
\end{lemma}
The geometric description of cones of the standard basis elements have been given in \cite[Theorem 4.1]{opper}. We will recall the result in the case the considered standard basis element is induced by a boundary intersection:
\begin{proposition}[{\cite[Theorem 4.1]{opper}}]\label{cone-of-boundary-intersection}
	Let $P_{\gamma,f}, P_{\xi,g}\in\ind\derived$ and $\phi\in\mathfrak{B}(P_{\gamma,f},P_{\xi,g})$.
	\begin{enumerate}[noitemsep, label=(\arabic*)]
		\item The mapping cone of $\phi$ is indecomposable if and only if $\phi$ is a boundary standard basis element.
		\item Let $\phi$ be a boundary standard basis element induced by the common endpoint $s(\gamma)=t(\xi)\in\mathcal{M}$ (we can assume this, up to $(-)^{-1}$), such that the respective graded intersection is locally of the form:
		\begin{center}
			\includesvg[width=100pt]{boundary-intersection}
		\end{center}
		Suppose $L_{\gamma}=(\ell_1^{\varepsilon_1},\ldots,\ell_n^{\varepsilon_n})$ and $L_{\xi}=(\ell'^{\varepsilon'_1}_1,\ldots,\ell'^{\varepsilon'_m}_m)$. Then $\cone(\phi)\cong P_{\gamma\cdot\xi, g\star\Sigma f}$, where \[g\star\Sigma f=(g(\ell'^{\varepsilon'_1}_1),\ldots, g(\ell'^{\varepsilon'_m}_m))\star(f(\ell_1^{\varepsilon_1})-1,\ldots, f(\ell_n^{\varepsilon_n})-1).\]
		Here, the operation $g\star\Sigma f$ denotes the concatenation of $\Sigma f$ and $g$ understood as sequences, but with canceled entries that correspond to the laminates canceled out while calculating the sequence $L_{\xi}\star L_{\gamma}$.\qed
	\end{enumerate}
\end{proposition}
\begin{remark}
	Equivalently to (2), we can assume that we have $t(\gamma)=s(\xi)$. In this case $\cone(\phi)=P_{\xi\cdot\gamma, \Sigma f\star g}$.
\end{remark}
A description of the Auslander--Reiten triangles in $\derived$ in terms of   graded arcs is known:
\begin{proposition}[{\cite[Theorem 5.1]{opper}}]\label{Auslander--Reiten-triangles}
	Let $P_{\gamma,f}\in\ind\derived$. Then the Auslander--Reiten triangle starting at $P_{\gamma,f}$ is of the form:
	\begin{center}
		\begin{tikzcd}
			P_{\gamma, f}\arrow[r]&P_{_s\gamma, _sf}\oplus P_{\gamma_e, f_e}\arrow[r]&P_{_s\gamma_e, _sf_e}\arrow[r]&\Sigma P_{\gamma, f},
		\end{tikzcd}
	\end{center}
	where $_s\gamma$ (respectively, $\gamma_e$) denotes the arc obtained from $\gamma$ by rotating the start (resp., end) of $\gamma$ clockwise to the next marked point on the boundary, $_s\gamma_e=\,_s(\gamma_e)=(_s\gamma)_e$, and $_sf, f_e, _sf_e$ are the induced gradings.\qed
\end{proposition}

We have an easy observation following from the above proposition and the shape of the characteristic components of $\Gamma(\derived)$:
\begin{corollary}\label{mouth-of-characteristic-component}
	Let $P_{\gamma,f}\in\ind\derived$.
	\begin{enumerate}[noitemsep, label=(\arabic*)]
		\item Let $P_{\xi,g}\in\ind\derived$ be an object with $\xi\in\{\gamma_e,\,_s\gamma\}$. Then $P_{\xi,g}$ and $P_{\gamma,f}$ are in components of the Auslander--Reiten quiver of $\derived$, which belong to the same $\Sigma$-orbit.
		\item $P_{\gamma,f}$ is at the mouth of a characteristic component of $\Gamma(\derived)$ if and only if either $_s\gamma$ or $\gamma_e$ is contractible to a point.\qed
	\end{enumerate} 
\end{corollary}

The following result is a direct conclusion from Corollary \ref{mouth-of-characteristic-component}(2):
\begin{lemma}\label{except-cycles-as-arcs-first-lemma}
	An object $X\in\ind\derived$ is at the mouth of a characteristic component of $\Gamma(\derived)$ if and only if $X=P_{\gamma,f}$, where $\gamma$ is an arc between consecutive marked points on a boundary of $S_\Lambda$, homotopic to a proper boundary segment between these points.\qed 
\end{lemma}
We say that an object $P_{\gamma,f}$ is \emph{$\tau$-periodic}, if there exist $k>0, r\in\mathbb{Z}$ such that $\tau^k(P_{\gamma,f})\cong \Sigma^rP_{\gamma,f}$. We have the following fact:
\begin{lemma}[{\cite[Lemma II.1.10]{opper-thesis}}]\label{tau-periodic-objects}
	An object $P_{\gamma,f}\in\ind\derived$ is $\tau$-periodic if and only if $\gamma$ is homotopic to a boundary segment of $S_\Lambda$. If this is the case and $s(\gamma),t(\gamma)\in B_i$ for $i\in\{1,\ldots,p\}$, then $\tau^{b_i}(P_{\gamma,f})\cong\Sigma^{-b_i+c_i}P_{\gamma,f}$.\qed
\end{lemma}
~\\
\begin{corollary}\label{except-cycles-as-arcs}
	\phantom{a}
	\begin{enumerate}[noitemsep, label=(\arabic*)]
		\item Fix $x_{i,1}\in B_i\cap\mathcal{M}_\Lambda$ for each $i=1,\ldots, p$ and let $x_{i,1},\ldots, x_{i,b_i}$ be the sequence of all marked points on the boundary component $B_i$, along its orientation. Denote by $\gamma_{i,j}$ the arc homotopic to a proper boundary segment between $x_{i,j}$ and $x_{i,j+1}$ (with $x_{i,b_i+1}\coloneqq x_{i,1}$). Put
		\[
		\mathbf{E}_i\coloneqq (P_{\gamma_{i,1},f_{i,1}}, \ldots, P_{\gamma_{i,b_i}, f_{i,b_i}})
		\] 
		for $i=1,\ldots, p$ and some gradings $f_{i,1},\ldots, f_{i,b_i}$. Then the sequence $\mathbf{E}_i$ is an exceptional $b_i$-cycle in $\derived$ that lies in a series of characteristic components $[C]$ of $\Gamma(\derived)$ with $\iota_{[C]}=(b_i,c_i)$. 
		\item All the exceptional cycles in $\derived$, which consist of the string complexes in $\derived$ at the mouths of the characteristic components are given in (1), up to $\approx$. If $\Lambda$ is not piecewise hereditary of type $\mathbb{A}_3$, then all the exceptional cycles in $\derived$, which consist of the string complexes in $\derived$ are given as in (1).
	\end{enumerate}
\end{corollary}
\begin{proof}
	(1) Fix $i\in\{1,\ldots, p\}$. We need to check that the objects in $\mathbf{E}_i$ satisfy conditions given in Definition \ref{definition-exceptional-cycle} and the series of characteristic components is as required. Assume $b_i>1$. First, it is easy to see that \[|\mathfrak{B}(P_{\gamma_{i,j},f_{i,j}},P_{\gamma_{i,k},f_{i,k}})|=\begin{cases*}
		1 & if $1\leq j<b_i$ and $k\in\{j,j+1\}$, or $j=b_i$ and $k\in\{1, b_i\}$,\\
		0 & otherwise.
	\end{cases*} \]
	For $k=j$ note, that we take two different representatives of the same arc $\gamma_{i,j}$, homotopic relative to $\{x_{i,j},x_{i,j+1}\}$, which give us precisely one graded intersection between the same graded arc. For the remaining condition, for $j\in\{1,\ldots, b_i\}$ we have
	\begin{equation}
		\begin{split}
			\mathbf{S}^{-1}(P_{\gamma_{i,j}, f_{i,j}})&\cong\Sigma^{-1}\tau^{-1}(P_{\gamma_{i,j}, f_{i,j}})\cong \tau^{-1}(P_{\gamma_{i,j}, \Sigma^{-1}f_{i,j}})\cong P_{_s(\gamma_{i,j})_e,\;_s(\Sigma^{-1}f_{i,j})_e}\\&\cong P_{\gamma_{i,j+1},\;_s(\Sigma^{-1}f_{i,j})_e}\cong \Sigma^{k_{i,j}}P_{\gamma_{i,j+1}, f_{i,j+1}}
		\end{split}
	\end{equation} 
	for some $k_{i,j}\in\mathbb{Z}$, where $\gamma_{i,b_i+1}\coloneqq \gamma_{i,1}$ and $f_{i,b_i+1}\coloneqq f_{i,1}$ by Proposition \ref{Auslander--Reiten-triangles}. We deduce that $\mathbf{E}_i$ is an exceptional $b_i$-cycle.
	
	It follows from Lemmas \ref{mouth-of-characteristic-component}(1) and \ref{except-cycles-as-arcs-first-lemma}, that the cycle $\mathbf{E}_i$ lies in a single series of characteristic components. By iteratively calculating $\tau^k(P_{\gamma_{i,j}, f_{i,j}})$ for $k>0$, we see that $\tau^{b_i}(P_{\gamma_{i,j}, f_{i,j}})\cong \Sigma^{k_i}P_{\gamma_{i,j}, f_{i,j}}$ for some $k_i\in\mathbb{Z}$ and that $b_i$ is the smallest positive power of $\tau$ that maps the object $P_{\gamma_{i,j}, f_{i,j}}$ to its shift, as two objects $P_{\gamma,f}, P_{\xi,g}$ belong to the same $\Sigma$-orbit if and only if $\gamma\in\{\xi,\xi^{-1}\}$. By the fact that $\Sigma$ is of infinite order in $\daut(\Lambda)$, applying Lemma \ref{tau-periodic-objects} allows us to deduce that $k_i=-b_i+c_i$ and that the pair $(b_i,c_i)$ must be minimal. Therefore, the series of characteristic components in which $\mathbf{E}_i$ lies is as required.
	
	Suppose that $b_i=1$. We have $|\mathfrak{B}(P_{\gamma_{i,1}, f_{i,1}}, P_{\gamma_{i,1}, f_{i,1}})|=2$ and $\mathbf{S}(P_{\gamma_{i,1}, f_{i,1}})\cong \Sigma\tau(P_{\gamma_{i,1}, f_{i,1}})\cong \Sigma^{-b_i+c_i-1}P_{\gamma_{i,1}, f_{i,1}}\cong \Sigma^{c_i}P_{\gamma_{i,1}, f_{i,1}}$ holds by Lemma \ref{tau-periodic-objects}. Moreover,
	\begin{equation*}
		\begin{split}
			\Hom_{\derived}(P_{\gamma_{i,1}, f_{i,1}}, P_{\gamma_{i,1}, f_{i,1}})&\cong D(\Hom_{\derived}(P_{\gamma_{i,1}, f_{i,1}}, \mathbf{S}(P_{\gamma_{i,1}, f_{i,1}})))\\&\cong D(\Hom_{\derived}(P_{\gamma_{i,1}, f_{i,1}}, \Sigma^{c_i}P_{\gamma_{i,1}, f_{i,1}}))\\&\cong
			\Hom_{\derived}(P_{\gamma_{i,1}, f_{i,1}}, \Sigma^{c_i}P_{\gamma_{i,1}, f_{i,1}}),
		\end{split}
	\end{equation*}
	which implies $\Hom_{\derived}^\bullet(P_{\gamma_{i,1}, f_{i,1}}, P_{\gamma_{i,1}, f_{i,1}})\cong\mathbb{K}\oplus\Sigma^{-c_i}\mathbb{K}$. This proves that $\mathbf{E}_i$ is an exceptional 1-cycle. Bu using the same argument as in the case $b_i>1$, we conclude that it lies in a series of characteristic components as required.
	
	(2) We already established in the proof of (1) that all the objects of $\mathbf{E}_i$ for given $i\in\{1,\ldots, p\}$ belong to the same series of characteristic components. Lemma \ref{except-cycles-as-arcs-first-lemma}, which we used earlier, also guarantees that the objects of $\mathbf{E}_i$ are located at the mouths of characteristic components.
	
	Moreover, for $i\neq k$ we necessarily have $\mathbf{E}_i\not\approx\mathbf{E}_k$. Namely, by the definition of the relation $\approx$, if $\mathbf{E}_i\approx\mathbf{E}_k$, then the underlying arcs of the objects of $\mathbf{E}_i$ and $\mathbf{E}_k$ are the same, up to reordering, and with their gradings possibly shifted. This means that we have $p$ pairwise non-equivalent up to $\approx$ exceptional cycles in $\derived$, that consist of the string complexes and lie in different series of the characteristic components each. By Proposition \ref{ag-invariant}, Proposition \ref{except-cycles-classification} and Remark (1) after it, no other exceptional cycles at the mouths of the characteristic components, up to $\approx$, can exist in $\derived$. If $\Lambda$ is not piecewise hereditary of type $\mathbb{A}_3$, then $\mathbf{E}_1,\ldots,\mathbf{E}_p$ are all the pairwise non-equivalent cycles in $\derived$, which consist of the string complexes.
\end{proof}
From now on, whenever we mention an exceptional cycle $\mathbf{E}_i$ for $i\in\{1,\ldots, p\}$, we mean the exceptional cycle as defined in Corollary \ref{except-cycles-as-arcs}.

\begin{figure}[h]
	\begin{center}
		\hspace{3cm}\includesvg[width=220pt]{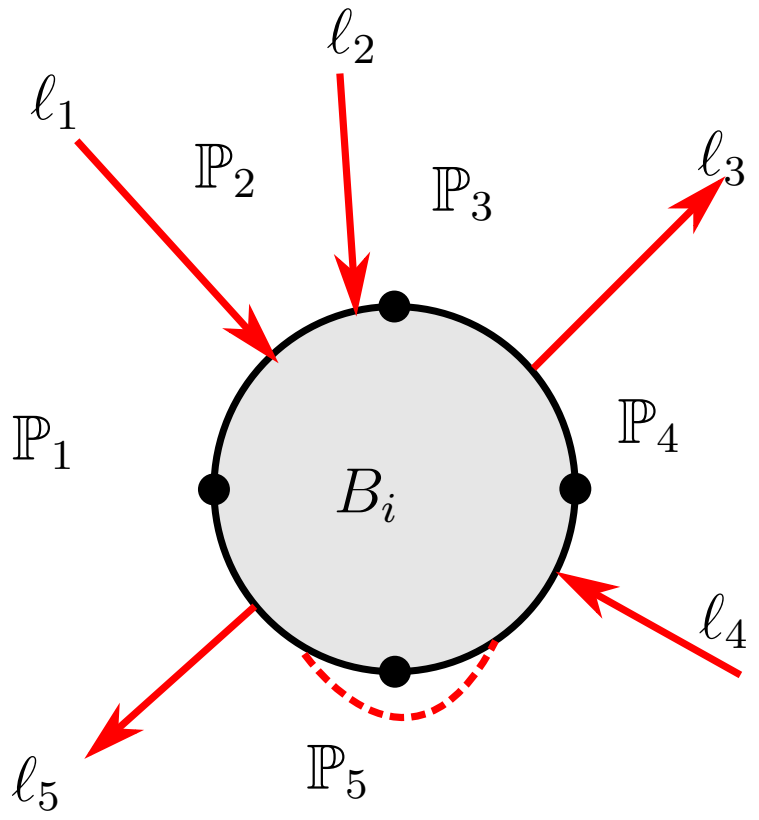}
	\end{center}
	\caption{The corona $\langle\ell_1^{-1},\ell_2^{-1},\ell_3^1,\ell_4^{-1},\ell_5^1\rangle$ of a boundary $B_i$ with $(b_i,c_i)=(4,3)$ and the associated non-flattable polygons $\mathbb{P}_1,\ldots,\mathbb{P}_5$. Here, no intersection with the dashed laminate, homotopic to a proper boundary segment of $B_i$, appears in the corona.}
	\label{corona-example}
\end{figure}

Let $i\in\{1,\ldots, p\}$. Consider the simple closed curve $C_i$, which encircles a boundary component $B_i$ along its orientation. We refer to $L_{C_i}$ as to the \emph{corona} of $B_i$. By Lemma \ref{non-homotopic-laminates-and-curves}(2), $L_{C_i}$ is necessarily non-empty. Two consecutive elements of $L_{C_i}$ represent laminates, which are edges of a polygon in $S$, which we call \emph{non-flattable}. An example of a corona and non-flattable polygons are presented on Figure \ref{corona-example}.

\begin{lemma}\label{corona-lemma-adjacent-laminates-are-different}
	 If $L_{C_i}$ contains two intersections with $\ell$, then $C_i$ crosses $\ell$ once with a positive orientation and once with a negative orientation and there are no contiguous subsequences $(\ell^{\varepsilon}, \ell^{\varepsilon'})$ in any representative of $L_{C_i}$ with $\ell\in\Delta^*$ and $\varepsilon,\varepsilon'\in\{\pm 1\}$.
\end{lemma}
\begin{proof}
	The first statement is trivial and it follows from the fixed direction of $C_i$ and the laminate in question. For the second part, by definition there are no subsequences $(\ell^\varepsilon, \ell^{-\varepsilon})$ in $L_{C_i}$.
\end{proof}
\begin{lemma}[{\cite[Lemma 2.3]{chang-schroll}}]\label{winding-number-lemma}
	Let $i\in\{1,\ldots,p\}$ and assume that $L_{C_i^{-1}}=\langle\ell_1^{\varepsilon_1},\ldots, \ell_n^{\varepsilon_n}\rangle$. Suppose that $(\gamma,f)$ is a graded arc such that $L\coloneqq (\ell_s^{\varepsilon_s},\ldots,\ell_n^{\varepsilon_n},\ell_1^{\varepsilon_1},\ldots, \ell_s^{\varepsilon_s})\subseteq L_\gamma$ for some $s\in\{1,\ldots, n\}$. Denote by $\ell^\varepsilon$ and $\ell'^{\varepsilon'}$ the first and the last occurrence of $\ell_{s}^{\varepsilon_{s}}$ in the subsequence $L$, respectively. Then $f(\ell'^{\varepsilon'})=f(\ell^{\varepsilon})+b_i-c_i$.\qed
\end{lemma}
The number $b_i-c_i$ is called the \emph{winding number} of the boundary component $B_i$ and we denote it by $\omega_i$.

\subsubsection{Action of the twist functors}
We can now calculate the action of the twist functors on the objects $X\in\ind\derived$. In our calculations, we will need the following fact that follows from the proof of \cite[Theorem 5.1]{opper}:
\begin{lemma}\label{cones-on-the-boundary}
	Let $P_{\gamma,f}\in\ind\derived$. Denote by $\gamma^e$ ($\gamma^s$) the arc homotopic to a proper boundary segment between $t(\gamma)$ (respectively, the previous point to $s(\gamma)$ with respect to the orientation of the boundary) and the next marked point after $t(\gamma)$  along the orientation of the boundary (respectively, $s(\gamma)$). There exist unique gradings $f^e$ and $f^s$ on $\gamma^e$ and $\gamma^s$, respectively, such that the objects $P_{\gamma^e,f^e}$ and $P_{\gamma^s,f^s}$ fit into the following exact triangles:
	\begin{center}
		\begin{tikzcd}[row sep=tiny]
			P_{\gamma^e,f^e}\arrow[r,"\phi_e"]&P_{\gamma,f}\arrow[r,"\psi_e"]&P_{\gamma_e,f_e}\arrow[r]&\Sigma P_{\gamma^e,f^e},\\
			P_{\gamma^s,f^s}\arrow[r,"\phi_s"]&P_{\gamma,f}\arrow[r, "\psi_s"]&P_{_s\gamma,_sf}\arrow[r]&\Sigma P_{\gamma^s,f^s},
		\end{tikzcd}
	\end{center}
	where $\phi_e$, $\phi_s$ are boundary standard basis elements. If $\gamma^e=\gamma$, $f^e=f$ (respectively, $\gamma^s=\gamma$, $f^s=f$), which means $\phi_e=\id$ (resp., $\phi_s=\id$), then $P_{\gamma_e,f_e}=0$ (resp., $P_{_s\gamma,\,_sf}=0$). Otherwise, $\psi_e$ (resp., $\psi_s$) is a boundary standard basis element and an irreducible morphism. \qed
\end{lemma}
\begin{remark}
Following the proof of \cite[Theorem 5.1]{opper} $\phi_s, \phi_e, \psi_s, \psi_e$ are induced by the graded intersections, which locally are of the  form:
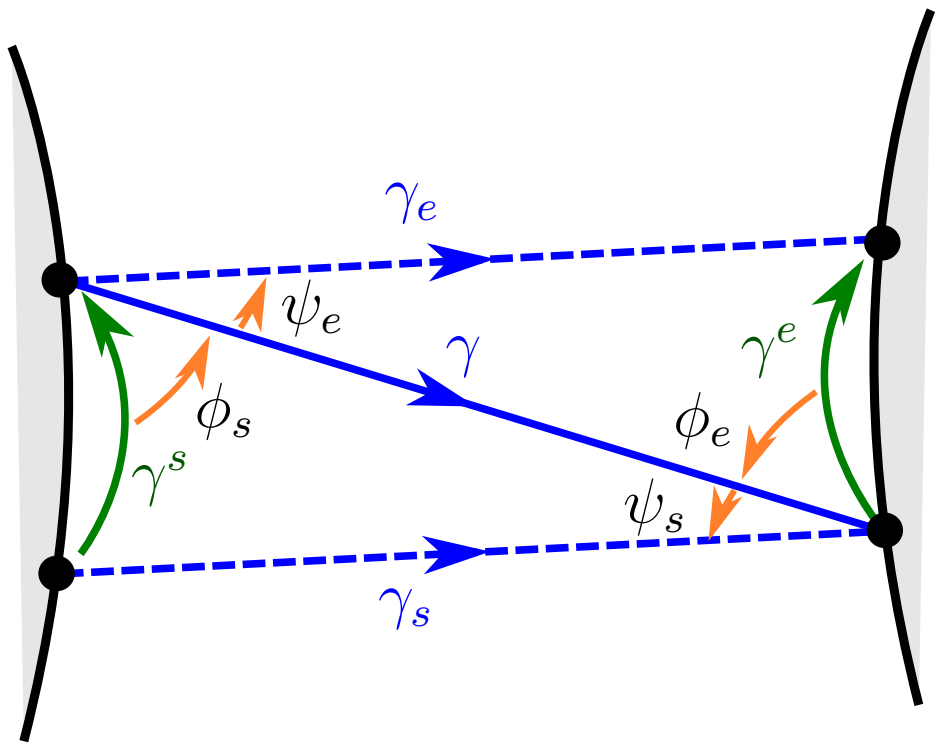
\begin{figure}[h]
	\begin{center}
		\includesvg[width=220pt]{boundary-shifts-endpoints}
	\end{center}
\end{figure} 
\end{remark}
We now state the following key fact:
\begin{lemma}\label{twist-functor-action}
	Let $P_{\gamma, f}\in\ind\derived$. Then:
	\begin{enumerate}[noitemsep, label=(\arabic*)]
		\item if $t(\gamma),s(\gamma)\notin B_i$, then $T_{\mathbf{E}_i}(P_{\gamma,f})\cong P_{\gamma,f}$,
		\item if the only endpoint of $\gamma$ on $B_i$ is its end $t(\gamma)$, then $T_{\mathbf{E}_i}(P_{\gamma, f})\cong P_{\gamma_e, f_e}$,
		\item if the only endpoint of $\gamma$ on $B_i$ is its start $s(\gamma)$, then $T_{\mathbf{E}_i}(P_{\gamma, f})\cong P_{_s\gamma,\,_sf}$,
		\item if both of the endpoints of $\gamma$ are on $B_i$, then $T_{\mathbf{E}_i}(P_{\gamma,f})\cong P_{_s\gamma_e,\,_sf_e}$.
	\end{enumerate}
	Assume $B\in\ind\derived$ is a band complex. Then:
	\begin{enumerate}[noitemsep, label=(\arabic*), start=5]
		\item $T_{\mathbf{E}_i}(B)\cong B$.
	\end{enumerate}
\end{lemma}
\begin{proof}
	
	(1) This follows from Corollary \ref{except-cycles-as-arcs}.
	
	(2) The endpoint $t(\gamma)$ induces precisely one graded intersection between objects of $\mathbf{E}_i$ and $P_{\gamma,f}$. It is easy to see that the associated standard basis element is $\phi_e\colon P_{\gamma^e,f^e}\rightarrow P_{\gamma,f}$ as in Lemma \ref{cones-on-the-boundary} and therefore $F_{\mathbf{E}_i}(P_{\gamma,f})\cong P_{\gamma^e, f^e}$. We have an exact triangle
	\[
	F_{\mathbf{E}_i}(P_{\gamma,f})\xrightarrow{\ev} P_{\gamma, f}\xrightarrow{}T_{\mathbf{E}_i}(P_{\gamma, f})\rightarrow \Sigma F_{\mathbf{E}_i}(P_{\gamma,f}),
	\]
	where the evaluation morphism $\ev$ can be picked to be an element of the standard basis, i.e.\ $\ev=\phi_e$, which means that $T_{\mathbf{E}_i}(P_{\gamma,f})\cong P_{\gamma_e,f_e}$.
	
	(3) This case is treated dually to (2).
	
	(4) In this situation, the endpoints of $\gamma$ induce a total of two graded intersections from the shifts of the objects of the exceptional cycle $\mathbf{E}_i$. These two graded intersections correspond to the standard basis elements $\phi_e\colon P_{\gamma^e,f^e}\rightarrow P_{\gamma,f}$ and $\phi_s\colon P_{\gamma^s, f^s}\rightarrow P_{\gamma,f}$ as in Lemma \ref{cones-on-the-boundary}. For brevity, put $X\coloneqq P_{\gamma^e,f^e}$, $Y\coloneqq P_{\gamma^s, f^s}$. Therefore, $F_{\mathbf{E}_i}(P_{\gamma,f})=X\oplus Y$, and we can pick the evaluation morphism $\ev\colon F_{\mathbf{E}_i}(P_{\gamma,f})\rightarrow P_{\gamma,f}$ to be $\ev=[\phi_e\; \phi_s]$. We have an exact triangle:
	\[
	X\oplus Y\xrightarrow{\begin{bsmallmatrix}
			\phi_e & \phi_s
	\end{bsmallmatrix}} P_{\gamma, f}\rightarrow T_{\mathbf{E}_i}(P_{\gamma,f})\rightarrow \Sigma(X\oplus Y).
	\]
	By Lemma \ref{cones-on-the-boundary} we also have the following exact triangles:
	\begin{equation}
		\begin{tikzcd}
			X\arrow[r,"\phi_e"]&P_{\gamma,f}\arrow[r,"\psi_e"]&P_{\gamma_e,f_e}\arrow[r]&\Sigma X,
		\end{tikzcd}
	\end{equation}
	\begin{equation}
		\begin{tikzcd}
			Y\arrow[r,"\phi_s"]&P_{\gamma,f}\arrow[r, "\psi_s"]&P_{_s\gamma,\,_sf}\arrow[r]&\Sigma Y,
		\end{tikzcd}
	\end{equation}
	with $\psi_e$, $\psi_s$ being boundary standard basis elements (and irreducible morphisms) or zero. We obtain the following diagram:
	\begin{equation}
		\begin{tikzcd}[ampersand replacement=\&]
			\& Y\arrow[r, equal]\arrow[d,"{\begin{bsmallmatrix}
					-\phi_s\\ \id
			\end{bsmallmatrix}}"] \& Y\arrow[d,dashed,"\phi"]\\
			X\oplus Y\arrow[r,"{\begin{bsmallmatrix}
					\phi_e & 0 \\ 0 & \id
			\end{bsmallmatrix}}"]\arrow[d,equal]\& P_{\gamma,f}\oplus Y\arrow[r,"{\begin{bsmallmatrix}
					\psi_e & 0
			\end{bsmallmatrix}}"]\arrow[d,"{\begin{bsmallmatrix}
					\id & \phi_s
			\end{bsmallmatrix}}"]\& P_{\gamma_e, f_e}\arrow[d,dashed,"\psi"]\arrow[r]\&\Sigma(X\oplus Y)\arrow[d,equal]\\
			X\oplus Y\arrow[r,"{\begin{bsmallmatrix}
					\phi_e & \phi_s
			\end{bsmallmatrix}}"]\& P_{\gamma, f}\arrow[d,"0"]\arrow[r]\& T_{\mathbf{E}_i}(P_{\gamma,f})\arrow[r]\arrow[d,dashed,"\eta"]\& \Sigma(X\oplus Y)\\
			\& \Sigma Y\arrow[r,equal]\&\Sigma Y
		\end{tikzcd}
	\end{equation}
	where both rows and left column are the exact triangles. By the octahedral axiom there exist morphisms $\phi, \psi$ and $\eta$, which complete the right column to an exact triangle.
	
	Suppose first that $\phi=0$. This means that $T_{\mathbf{E}_i}(P_{\gamma,f})\cong \Sigma Y\oplus P_{\gamma_e,f_e}$, but since $Y\neq 0$ and $T_{\mathbf{E}_i}$ is an autoequivalence, we have $P_{\gamma_e,f_e}=0$ and hence $P_{\gamma,f}\cong X$, i.e.\ $P_{\gamma,f}$ is, up to shift, an element of $\mathbf{E}_i$. By Lemma \ref{twist-functors-are-tau} we have $T_{\mathbf{E}_i}(P_{\gamma,f})\cong\tau^{-1}(P_{\gamma,f})$ and the claim follows from the formula for the Auslander--Reiten triangles in Proposition \ref{Auslander--Reiten-triangles}.
	
	Suppose that $\phi\neq 0$. By Lemma \ref{cones-on-the-boundary}, the object $Y$ fits into an exact triangle of the form $Y\xrightarrow{\mu} P_{\gamma_e,f'}\rightarrow P_{_s\gamma_e,\,_sf'}\rightarrow\Sigma Y$, where $\mu$ is a standard basis element, and $f'$ is some grading. There can however be another element $\mu'\in\mathfrak{B}(Y,P_{\gamma_e,f'})$ (this might happen only when $s(\gamma_e)=t(\gamma_e)$), whose cone is isomorphic to $P_{(\gamma_e)_e, f'_e}$.
	\begin{figure}[h]
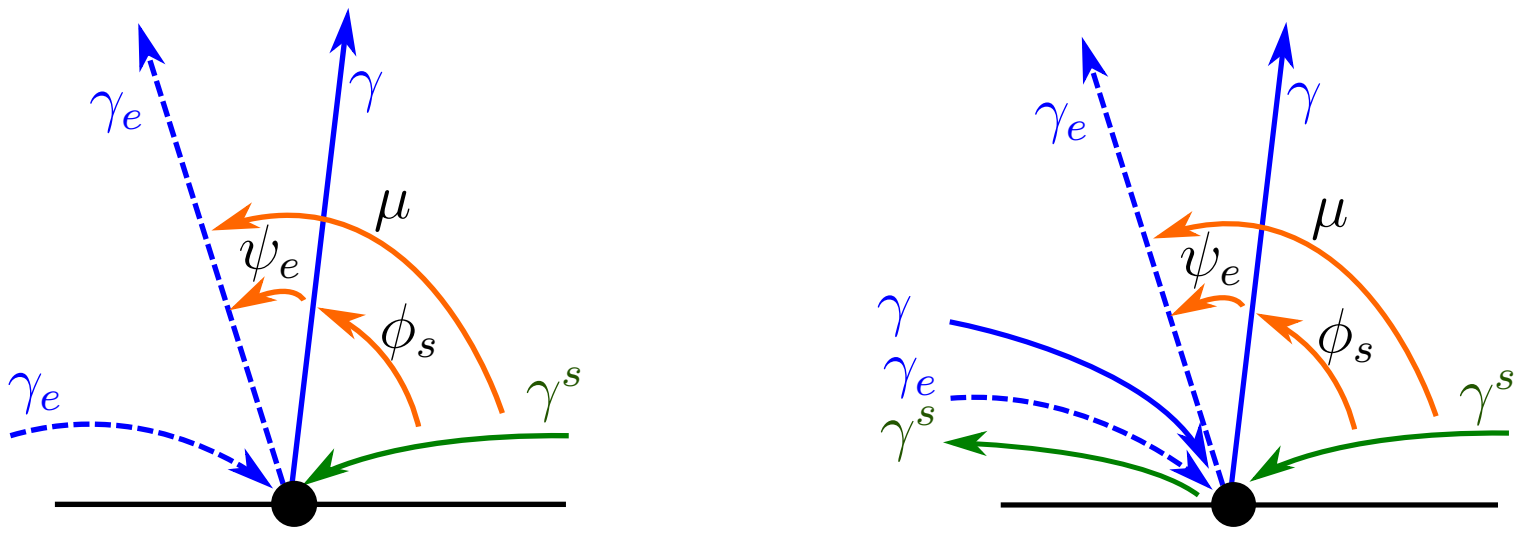

		\begin{center}
			\hspace{3cm}\includesvg[width=160pt]{boundary-intersection-many-morphisms}
			\includesvg[width=170pt]{boundary-intersection-many-morphisms-1-point}
		\end{center}
		\caption{The geometric interpretation of the morphisms $\phi_s, \psi_e, \mu$ if $\mu'$ exists. The left picture covers the situation when $b_i\geq 2$, and the right one when $b_i=1$.}
		\label{local-config-of-intersections}
	\end{figure}
	
	We infer that by Lemma \ref{composition-of-morphisms} the morphism $\phi=-\psi_e\circ\phi_s$ is a scalar multiple of a standard basis element. The cone $T_{\mathbf{E}_i}(P_{\gamma,f})$ of $\phi$ is an indecomposable object and thus, by Proposition \ref{cone-of-boundary-intersection}(1), $\phi$ is necessarily a non-zero scalar multiple of a boundary standard basis element, that is, either $\mu$ or $\mu'$ (if such $\mu'$ exists). We will show that we necessarily have $\phi=\lambda\cdot\mu$ for some $\lambda\in\mathbb{K}^*$. This is obvious if $|\mathfrak{B}(Y, P_{\gamma_e,f'})|=1$. If that is not the case and $\mu'$ exists, then the local configuration of morphisms $\phi_s,\psi_e$ and $\mu$ induced by the respective graded intersections looks as in Figure \ref{local-config-of-intersections}, following the Remark after Lemma \ref{cones-on-the-boundary}.
	
	There exist lifts $\widetilde{\gamma^s}, \widetilde{\gamma}, \widetilde{\gamma_e}$ in the covering space $\widetilde{S}$, of the arcs $\gamma^s, \gamma, \gamma_e$, respectively, which form a ``fork" in the sense of \cite[Theorem I.7.1]{opper-thesis} with $s(\widetilde{\gamma^s})=s(\widetilde{\gamma})=s(\widetilde{\gamma_e})$. Note that $s(\widetilde{\gamma_e})\neq t(\widetilde{\gamma_e})$ and $s(\widetilde{\gamma})\neq t(\widetilde{\gamma})$, even in the case $\gamma_e$ and $\gamma$ are loops. The fundamental group of $\widetilde{S}$ is trivial by \cite[Theorems 5.2, 5.3]{forster}, thus if $\widetilde{\gamma}$ or $\widetilde{\gamma_e}$ were loops, they would be contractible to a point and so would $\gamma$ and $\gamma_e$. Our assumption that $\phi\neq 0$ implies $\psi_e\neq 0$ and since $\psi_e$ is irreducible, $P_{\gamma_e,f_e}\neq 0$, or equivalently, $\gamma_e$ cannot be contractible to a point. Therefore, \cite[Theorem I.7.1]{opper-thesis} implies that $\phi=\lambda\cdot\mu$ for some $\lambda\in\mathbb{K}^*$ and consequently $f'=f_e$. 
	
	We have the following diagram, which by (TR3) can be completed to be commutative:
	\begin{center}
		\begin{tikzcd}
			Y\arrow[r,"\lambda\cdot\mu"]\arrow[d,equal]&P_{\gamma_e,f_e}\arrow[r,"\psi"]\arrow[d,"\cdot\lambda^{-1}"]&T_{\mathbf{E}_i}(P_{\gamma,f})\arrow[r,"\eta"]\arrow[d,dashed,"\cong"]&\Sigma Y\arrow[d,equal]\\
			Y\arrow[r,"\mu"]&P_{\gamma_e,f_e}\arrow[r]&P_{_s\gamma_e, _sf_e}\arrow[r]&\Sigma Y
		\end{tikzcd},
	\end{center}
	and the claim follows.
	
	(5) Let $B$ be a band complex in $\derived$. The band complexes are represented in $(S_\Lambda, \mathcal{M}_\Lambda, \Delta^*)$ by a special class of graded closed curves in $S_\Lambda$ \cite[Definition 2.1]{opper}, i.e.\ closed curves gradings defined in an analogous way as in the case of arcs. It is stated in \cite[Theorem 3.3]{opper} that the graded intersections between a graded arc $(\gamma,f)$ and a graded closed curve $(\xi, g)$ corresponding to $B$, if $B$ is 1-dimensional band complex (for the precise definition of this notion we refer to \cite[Section 5]{arnesen-laking-pauksztello}), are in the bijection with the basis elements of $\Hom^\bullet_{\derived}(P_{\gamma,f},B)$ and therefore, if $B$ is a band complex, we have $F_{\mathbf{E}_i}(B)=0$, which implies $T_{\mathbf{E}_i}(B)=B$. The statement for higher-dimensional band complexes follows from \cite[Theorem 5.10(2)]{arnesen-laking-pauksztello}
\end{proof}
\begin{remark}
	The above lemma allows us to state a link between the action of the twist functors $T_{\mathbf{E}_1},\ldots,T_{\mathbf{E}_p}$ and the Serre functor $\mathbf{S}$ on $\derived$. It is easy to see that $(T_{\mathbf{E}_1}\circ\ldots\circ T_{\mathbf{E}_p})(P_{\gamma,f})\cong P_{_s\gamma_e,\,_sf_e}$ for any $P_{\gamma,f}\in\derived$, but the latter is just $\tau^{-1}(P_{\gamma,f})$ by Proposition \ref{Auslander--Reiten-triangles}. For a band complex $B\in\ind\derived$ we know that $\tau^{-1}(B)\cong B$ (see, for example \cite[Main Theorem]{bobinski-2011}) and $(T_{\mathbf{E}_1}\circ\ldots\circ T_{\mathbf{E}_p})(B)\cong B$. Therefore, $\Sigma\circ T_{\mathbf{E}_1}^{-1}\circ\ldots\circ T_{\mathbf{E}_p}^{-1}\equiv\Sigma\circ\tau\equiv\mathbf{S}$ by \cite[Theorem 6.4.6]{krause}.
\end{remark}

For $n\geq 0$ and a graded arc $(\gamma, f)$ in $S_\Lambda$, with $\gamma$ not homotopic to a boundary segment, denote by $\gamma[0,n]\coloneqq (\ldots(\gamma_e)_e\ldots)_e$ and $f[0,n]\coloneqq (\ldots(f_e)_e\ldots)_e$, i.e.\ the $n$-th rotation of the end of $\gamma$ and its respective grading, as stated in Proposition \ref{Auslander--Reiten-triangles}. If $n<0$, we also define $\gamma[0,n]$ to be the arc, such that $(\gamma[0,n])[0,-n]=\gamma$ and $f[0,n]$ to be the grading such that $(f[0,n])[0,-n]=f$. Dually, for $n\geq 0$, we put $\gamma[n,0]\coloneqq\,_s(\ldots_s(_s\gamma)\ldots)$ and $f[n,0]\coloneqq\,_s(\ldots_s(_sf)\ldots)$. If $n<0$, we also define $\gamma[n,0]$ to be the arc, such that $(\gamma[n,0])[-n,0]=\gamma$ and $f[n,0]$ to be the grading such that $(f[n,0])[-n,0]=f$. We also define $\gamma[0,0]\coloneqq \gamma$ and $f[0,0]\coloneqq f$. Following the properties of the gradings stated in Proposition \ref{Auslander--Reiten-triangles} we can put $\gamma[m,n]\coloneqq (\gamma[0,n])[m,0]=(\gamma[m,0])[0,n]$ and $f[m,n]\coloneqq (f[0,n])[m,0]=(f[m,0])[0,n]$ for $n,m\in\mathbb{Z}$. If $\gamma$ is homotopic to a boundary segment we put $P_{\gamma[n,n], f[n,n]}\coloneqq\tau^{-n}(P_{\gamma,f})$ for $n\in\mathbb{Z}$.

The following fact is an immediate consequence of Lemma \ref{twist-functor-action} and Proposition \ref{Auslander--Reiten-triangles}:
\begin{lemma}\label{twist-functor-multiple-action}
	Let $P_{\gamma,f}\in\ind\derived$, such that $s(\gamma)\in B_i, t(\gamma)\in B_j$. Then $T_{\mathbf{E}_1}^{s_1}\circ\ldots\circ T_{\mathbf{E}_p}^{s_p}(P_{\gamma,f})\cong P_{\gamma[s_i,s_j],\,f[s_i,s_j]}$ for any $s_1,\ldots,s_p\in\mathbb{Z}$.\qed
\end{lemma}

\section{Main results}\label{section-3}
Throughout this section $\Lambda$ is a gentle algebra of finite global dimension  and $(S_\Lambda,\mathcal{M}_\Lambda,\Delta^*)$ is the associated marked surface with lamination.
\subsection{Dynkin type}\label{section-dynkin-types}
We treat the situation when $\Lambda$ is piecewise hereditary of Dynkin type separately.
\begin{proof}[Proof of Theorem \ref{cycle-0-theorem}]
	(1) Let $\Lambda$ be piecewise hereditary of Dynkin type $\mathbb{A}_n$ with $n\neq 3$. By Corollary \ref{twist-functors-on-dynkin-type} there exists precisely one twist functor on the category $\derived$, up to isomorphism, denoted $T_{\mathbf{E}_1}$, following the notation in that Corollary (and in convention established after Corollary \ref{except-cycles-as-arcs}). We also have $T_{\mathbf{E}_1^{s_1}}\cong\tau^{-s_1}$ for all $s_1\in\mathbb{Z}$.
	
	Assume $n\geq 2$. By Example \ref{ag-invariant-examples}(1), the AG-invariant of the unique characteristic component of the Auslander--Reiten quiver of $\derived$ is of the form $(n+1,n-1)$. We have $T_{\mathbf{E}_1}^{s_1(n+1)}\cong\tau^{-s_1(n+1)}\cong\Sigma^{-s_1((n-1)-(n+1))}\cong\Sigma^{2s_1}$ by Corollary \ref{twist-functors-on-dynkin-type} and the description of the group $\daut(\Lambda)$ in \cite[Theorem 0.1, Corollary 0.3]{miyachi-yekutieli}. The claim follows from Lemma \ref{entropy-properties}(2), \ref{cat-poly-powers-inverse} and \ref{shift-properties}:
	\[
	(n+1)\cdot h_{T_{\mathbf{E}_1}^{s_1}}=h_{T_{\mathbf{E}_1}^{s_1(n+1)}}=h_{\Sigma^{2s_1}}(t)=2s_1t,
	\]
	\vspace{-0.5cm}
	\begin{equation*}
		\begin{split}
			\hat{h}_{T_{\mathbf{E}_1}^{s_1(n+1)}}=\hat{h}_{\Sigma^{2s_1}}(t)&=\lim_{m\to\infty}\frac{\log(\delta_{\Lambda, \Sigma^{2s_1m}(\Lambda)})-mh_{\Sigma^{2s_1}}(t)}{\log(m)}\\&=\lim_{m\to\infty}\frac{\log(\delta_{\Lambda, T_{\mathbf{E}_1}^{s_1(n+1)m}(\Lambda)})-mh_{T_{\mathbf{E}_1}^{s_1(n+1)}}(t)}{\log(m)}.
		\end{split}
	\end{equation*}
	We infer that $0=\hat{h}_{T_{\mathbf{E}_1}^{s_1(n+1)}}(t)=\hat{h}_{T_{\mathbf{E}_1}^{s_1}}(t)$ and that $h_{T_{\mathbf{E}_1}^{s_1}}(t)=\frac{2s_1}{n+1}t$.
	
	For $n=1$ recall that $T_{\mathbf{E}_1}^{s_1}\cong\tau^{-s_1}\cong\Sigma^s$ by Corollary \ref{twist-functors-on-dynkin-type}. We proceed similarly as above.
	
	(2) The proof is analogous to (1). Here, we use the relation $\tau^{4}\cong\Sigma^{-2}$, which follows from the description of the group $\daut(\Lambda)$ and the fact that $T_{\mathbf{E}_1}\cong\tau^{-1}$ and $T_{\mathbf{E}_1'}\cong\Sigma\tau$ as stated in Corollary \ref{twist-functors-on-dynkin-type} commute.
\end{proof}

Throughout the rest of the paper, we assume that $\Lambda$ is not piecewise hereditary of Dynkin type.

\subsection{Relations between twist functors}
In this subsection we study potential relations between the considered twist functors, up to relation $\equiv$ and the shift functor $\Sigma$. We will first recall some facts regarding the oriented surfaces.

As mentioned in Remark after Definition \ref{definition-marked-surface}, $S$ is determined up to homeomorphism, by its genus $g$ and the number $p$ of boundary components. The surface $S$ can be obtained from a regular $4g$-gon with $p$ disks cut out of it, where going clockwise we identify for $i\in\{0,\ldots, g-1\}$ the $4i+1$st edge with the reverse of the $4i+3$rd edge and $4i+2$nd edge with the reverse of the $4i+4$th edge \cite[\S 1.3.9]{stillwell}. Denote these edges by $\alpha_1,\beta_1,\alpha_1^{-1},\beta_1^{-1},\ldots,\alpha_p,\beta_p,\alpha_p^{-1},\beta_p^{-1}$, in their clockwise order.

We know that the fundamental group $\pi_1(S)$ is isomorphic to the free group of rank $2g+p-1$ \cite[Theorem 5]{kucuk}, and we have the following isomorphism:
\begin{equation}\label{fundamental-group-description}
\pi_1(S)\cong \pi_1(S,a)\cong \langle \alpha_1, \beta_1,\ldots, \alpha_g, \beta_g, x_1,\ldots, x_p\;|\; [\alpha_1,\beta_1]\cdots[\alpha_g,\beta_g]= x_1\cdots x_p\rangle,
\end{equation}
for any fixed point $a\in S$. Here, by abuse of notation, $\alpha_i$ and $\beta_i$ denote the loops in $a$, which go along the respective edge of $S$ for $i=1,\ldots, g$ (and respecting the orientation), and $x_i$ is the loop in $a$, which encircles the boundary component $B_i$ along its orientation.

Let $A\subseteq S$ be a finite set of points in $S$. Then by $\pi_1(S,A)$ we denote the category, whose objects are the points of $A$ and for $x,y\in A$, the morphism space $\Hom_{\pi_1(S,A)}(x,y)$ consists of the homotopy classes of curves $\gamma$ with $s(\gamma)=x$ and $t(\gamma)=y$. The category $\pi_1(S,A)$ is called the \emph{fundamental groupoid} of $S$ relative to $A$. In particular, if $A$ consists of just one point, then $\pi_1(S,A)$ is the fundamental group of $S$ relative to this distinguished point.

Consider now the marked surface with lamination $(S_\Lambda, \mathcal{M}_\Lambda, \Delta^*)$ associated with a gentle algebra $\Lambda$. Since the piecewise hereditary algebras of Dynkin type have been covered in Subsection \ref{section-dynkin-types}, we exclude the situation where $g=0, p=1$ by Lemma \ref{shape-of-surface-vs-cycles}(1). Let $\gamma$ be an arc such that $y_i\coloneqq s(\gamma)\in B_i$ and $y_j\coloneqq t(\gamma)\in B_j$ with $i\neq j$. Consider the functor $F\coloneqq T_{\mathbf{E}_i}^{b_in}\circ T_{\mathbf{E}_j}^{b_jm}$ for $n,m\in\mathbb{Z}$. Then by Lemma \ref{twist-functor-multiple-action}, we have $F(P_{\gamma,f})\cong P_{\gamma[b_in,b_jm], f[b_in,b_jm]}$ and $\gamma[b_in,b_jm]\colon y_i\rightarrow y_j$ is equal to $\hat{x}_j^m\cdot\gamma\cdot\hat{x}_i^{-n}$, where $\hat{x}_k\colon y_k\rightarrow y_k$ is the loop in $y_k$ encircling the boundary $B_k$ along its orientation for $k\in\{i,j\}$. 
\begin{figure}[h]
	\begin{center}
		\includesvg[width=250pt]{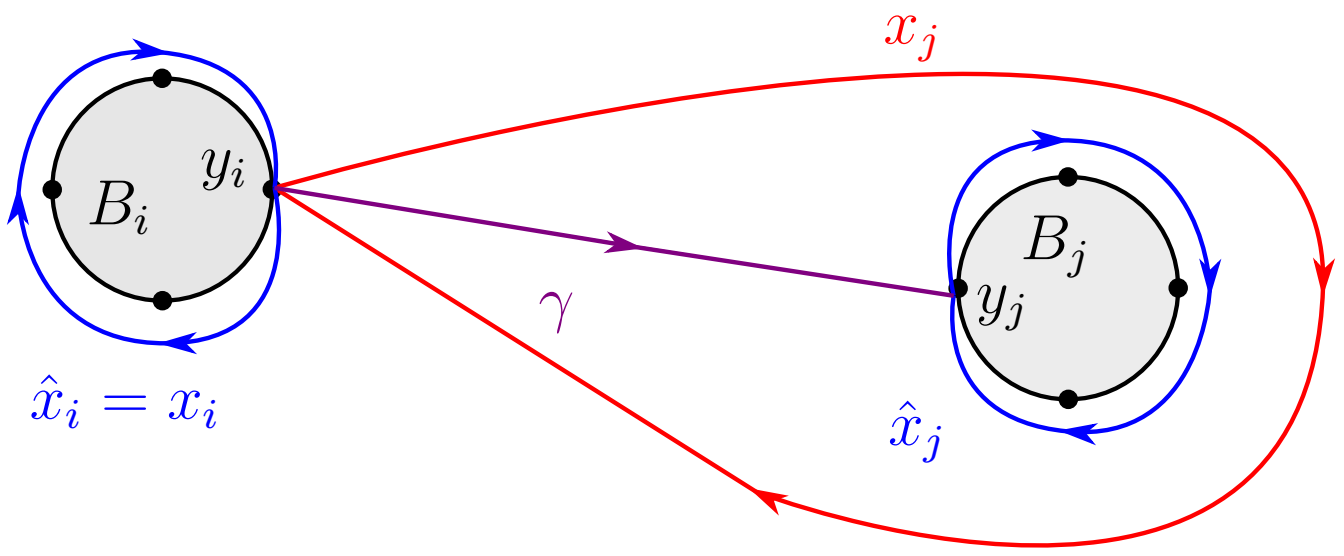}
	\end{center}
	\caption{The elements $x_i,x_j, \hat{x}_i, \hat{x}_j, \gamma\in\pi_1(S_\Lambda, \{y_i,y_j\})$.}
\end{figure} 
There exists a canonical inclusion functor $I\colon\pi_1(S_\Lambda,y_i)\rightarrow \pi_1(S_\Lambda, \{y_i,y_j\})$. Applying (\ref{fundamental-group-description}) in the case $a=y_i$, observe that $\gamma^{-1}\cdot \hat{x}_j^{m}\cdot\gamma= x_j^m$ for all $m\in\mathbb{Z}$. If we put $g=0, p=2$, then $x_j= x_i^{-1}$ by the relation in the group $\pi_1(S,y_i)$. It follows in this case that $\hat{x}_j^m\cdot\gamma= \gamma\cdot x_j^m= \gamma\cdot x_i^{-m}=\gamma\cdot \hat{x}_i^{-m}$ in $\pi_1(S_\Lambda,\{y_i,y_j\})$. Thus, $\hat{x}_j^m\cdot\gamma\cdot\hat{x}_i^{-n}= \gamma\cdot \hat{x}_i^{-n-m}$ and it equals $\gamma$ if and only if $m=-n$. 

Conversely, suppose that $\hat{x}_j^m\cdot\gamma\cdot\hat{x}_i^{-n}= \gamma$ for some $m,n\in\mathbb{Z}$. Then we have $\gamma= \hat{x}_j^m\cdot\gamma\cdot\hat{x}_i^{-n}= \gamma\cdot x_j^m\cdot x_i^{-n}$, or equivalently $x_j^m= x_i^{n}$. This happens either if $m=n=0$, or, due to  description of $\pi_1(S_\Lambda,y_i)$ in (\ref{fundamental-group-description}) if $g=0,p=2$ and $m=-n$.

The above considerations allow us to state the following conclusion using Lemma \ref{shape-of-surface-vs-cycles}(2):
\begin{proposition}\label{twists-retract-to-sigma}
	Let $P_{\gamma,f}$ be an object such that $s(\gamma)\in B_i$, $t(\gamma)\in B_j$ and $i\neq j$. Then $T_{\mathbf{E}_i}^{b_in}( T_{\mathbf{E}_j}^{b_jm}(P_{\gamma,f}))\cong \Sigma^sP_{\gamma,f}$ for some $n,m,s\in\mathbb{Z}$ if and only if either $\Lambda$ has one cycle and $m=-n$, or $m=n=s=0$.\qed
\end{proposition}
We can show that the one-cycle algebras are the only ones for which a non-trivial relation between the twist functors and the shift functor, up to $\equiv$, exists.
\begin{proposition}\label{twists-relation-with-sigma}
	\phantom{a}
	\begin{enumerate}[noitemsep, label=(\arabic*)]
		\item Let $\Lambda$ be an algebra with one cycle. Then $\Sigma^{\omega_1}\equiv T_{\mathbf{E}_1}^{b_1}\circ T_{\mathbf{E}_2}^{-b_2}$.
		\item Suppose that $\Lambda$ has more than one cycle. There are no $s_1,\ldots, s_p,s\in\mathbb{Z}$, except all of them being zero, such that $T_{\mathbf{E}_1}^{b_1s_1}\circ\ldots\circ T_{\mathbf{E}_p}^{b_ps_p}\equiv \Sigma^s$.
	\end{enumerate}
\end{proposition}
\begin{proof}
	(1) Assume that $P_{\gamma,f}\in\ind\derived$ is such that $s(\gamma)\in B_1$, $t(\gamma)\in B_2$ and let $P_{\gamma^s,f^s}$ be the object as described in Lemma \ref{cones-on-the-boundary}. We have $|\mathfrak{B}(P_{\gamma^s,f^s}, P_{\gamma,f})|=1$ and $\Hom_{\derived}(P_{\gamma^s,f^s}, P_{\gamma,f})\neq 0$. Since $T_{\mathbf{E}_1}^{b_1}\circ T_{\mathbf{E}_2}^{-b_2}$ is an autoequivalence, we have
	\begin{equation*}
		\begin{split}
			\Hom_{\derived}(P_{\gamma^s,f^s}, P_{\gamma,f})&\cong \Hom_{\derived}(T_{\mathbf{E}_1}^{b_1}(T_{\mathbf{E}_2}^{-b_2}(P_{\gamma^s,f^s})), T_{\mathbf{E}_1}^{b_1}(T_{\mathbf{E}_2}^{-b_2}(P_{\gamma,f})))\\&\cong
			\Hom_{\derived}(T_{\mathbf{E}_1}^{b_1}(P_{\gamma^s,f^s}), \Sigma^sP_{\gamma,f})\\&\cong 
			\Hom_{\derived}(\Sigma^{\omega_1}P_{\gamma^s,f^s}, \Sigma^sP_{\gamma,f})\\&\cong\Hom_{\derived}(P_{\gamma^s,f^s}, \Sigma^{s-\omega_1}P_{\gamma,f})
		\end{split}
	\end{equation*}
	for some $s\in\mathbb{Z}$. Here, the second isomorphism follows from the fact that $T_{\mathbf{E}_2}$ acts trivially on $P_{\gamma^s,f^s}$, which is guaranteed by Lemma \ref{twist-functor-action}(1) and the fact that $T_{\mathbf{E}_1}^{b_1}(T_{\mathbf{E}_2}^{-b_2}(P_{\gamma,f}))\cong\Sigma^s P_{\gamma,f}$ by Proposition \ref{twists-retract-to-sigma}. For the third one, by Corollary \ref{except-cycles-as-arcs}, $P_{\gamma^s,f^s}$ is, up to a shift an element of $\mathbf{E}_1$, thus by Lemmas \ref{twist-functors-are-tau} and \ref{tau-periodic-objects} we have $T_{\mathbf{E}_1}^{b_1}(P_{\gamma^s,f^s})\cong\tau^{-b_1}(P_{\gamma^s,f^s})\cong\Sigma^{\omega_1}P_{\gamma^s,f^s}$. It follows from the above chain of isomorphisms that $s=\omega_1$. Since $S_\Lambda$ is an annulus by Lemma \ref{shape-of-surface-vs-cycles}(2), any indecomposable string complex, which is not $\tau$-periodic, is isomorphic to some $P_{\gamma,f}$ given as above by Proposition \ref{curves-to-strings-bijection}.
	
	If $s(\gamma),t(\gamma)\in B_1$, then $\gamma$ is in the series of the characteristic components associated with the boundary $B_1$, since $S_\Lambda$ is an annulus by Lemma \ref{shape-of-surface-vs-cycles}(2). By Lemma \ref{twist-functor-action}(4), \ref{twist-functors-are-tau} and \ref{tau-periodic-objects} we have $T_{\mathbf{E}_1}^{b_1}(T_{\mathbf{E}_2}^{-b_2}(P_{\gamma,f}))\cong T_{\mathbf{E}_1}^{b_1}(P_{\gamma,f})\cong \tau^{-b_1}(P_{\gamma,f})\cong \Sigma^{\omega_1}P_{\gamma,f}$. We proceed similarly when $s(\gamma), t(\gamma)\in B_2$ and obtain $T_{\mathbf{E}_1}^{b_1}(T_{\mathbf{E}_2}^{-b_2}(P_{\gamma,f}))\cong \Sigma^{-\omega_2}P_{\gamma,f}$. From the form of the AG-invariant of $\Lambda$ (see Example \ref{ag-invariant-examples}(2)) we necessarily have $\omega_1=-\omega_2$.
	
	To finish the proof it remains to consider the band complexes in $\derived$, which exist only if $\Lambda$ satisfies the clock condition \cite[Theorem 4]{bekkert-merklen}, \cite[Theorem 2.1]{vossieck}. By Lemma \ref{twist-functor-action}(5) we have $T_{\mathbf{E}_k}(B)=B$ for $k\in\{1,2\}$. In this case we can also easily see that $\omega_1=\omega_2=0$ by Example \ref{ag-invariant-examples}(2), and the claim follows.
	
	(2) Put $F\coloneqq T_{\mathbf{E}_1}^{b_1s_1}\circ\ldots\circ T_{\mathbf{E}_p}^{b_ps_p}$. Assume that $F\equiv \Sigma^s$ for some $s\in\mathbb{Z}$, and that there exists $k\in\{1,\ldots,p\}$ such that $s_k\neq 0$. Let $P_{\gamma_k,f_k}\in\ind\derived$ be an object, whose underlying arc $\gamma_k$ is not homotopic to a boundary segment and has at least one endpoint on $B_k$; such an object exists by Lemma \ref{non-homotopic-laminates-and-curves}(1). If $\gamma_k$ has both its endpoints on $B_k$, then by Lemma \ref{twist-functor-action}(1,4) and our assumption we have $\Sigma^sP_{\gamma_k,f_k}\cong F(P_{\gamma_k,f_k})\cong T_{\mathbf{E}_k}^{b_ks_k}(P_{\gamma_k,f_k})\cong \tau^{-b_ks_k}(P_{\gamma_k,f_k})$, which means $P_{\gamma_k,f_k}$ would be $\tau$-periodic. This leads to $\gamma_k$ being homotopic to a boundary segment by Lemma \ref{tau-periodic-objects}, a contradiction. Suppose that $\gamma_k$ has only one endpoint on $B_k$ and another one on $B_i$ with $i\neq k$. By the assumption and Lemma \ref{twist-functor-action}(1), we have $\Sigma^sP_{\gamma_k,f_k}\cong F(P_{\gamma_k,f_k})\cong T_{\mathbf{E}_i}^{b_is_i}(T_{\mathbf{E}_k}^{b_ks_k}(P_{\gamma_k,f_k}))$, a contradiction with Proposition \ref{twists-retract-to-sigma}.
\end{proof}

We finish this subsection by a simple observation regarding the free homotopy between the curves $C_i$, as introduced in Subsection \ref{subsection-objects-and-morphisms-geometric}:
\begin{lemma}\label{ci-curves-homotopy}
	Suppose that $C_i=C_j^\varepsilon$ for $\varepsilon\in\{\pm 1\}$.
	\begin{enumerate}[noitemsep, label=(\arabic*)]
		\item If $\varepsilon=1$, then $i=j$.
		\item If $\varepsilon=-1$, then $i\neq j$ and $S_\Lambda$ is an annulus.
	\end{enumerate}
\end{lemma}
\begin{proof}
	Pick representatives $C_k'$ of the closed curves $C_k$ for $k\in\{i,j\}$. By the definition, $C_k'$ is a representative of the element of $\pi_1(S, s(C_k'))$, that encircles the boundary component $B_k$ along its orientation for $k\in\{i,j\}$. There exists a curve $\gamma\colon s(C_i')\rightarrow s(C_j')$, such that $\gamma^{-1}\cdot C_j'^\varepsilon\cdot \gamma$ is a representative of the element of $\pi_1(S, s(C_i'))$, which encircles the boundary component $B_j$ along the orientation of $B_j$ if $\varepsilon=1$, and backwards if $\varepsilon=-1$. By the description of the fundamental group given in (\ref{fundamental-group-description}), the first situation can occur only if $i=j$, and the second one if $i\neq j$ and $S_\Lambda$ is an annulus.
\end{proof}

\subsection{Graded Hom-spaces}\label{section-graded-hom-spaces}

The aim of this section is to describe bases of the graded Hom-spaces of the form $\Hom_{\derived}^\bullet(\Lambda,F(\Lambda))=\Hom_{\derived}^\bullet\left(\bigoplus_{\gamma\in\Delta}P_{\gamma,0}, \bigoplus_{\xi\in\Delta}F(P_{\xi,0})\right)$, where $F$ is some composition of the twist functors on $\derived$. This will allow to calculate both the entropy and the polynomial entropy using the formulas provided in Lemmas \ref{entropy-formula} and \ref{poly-entropy-formula}, as $\Lambda$, by our assumption, is of finite global dimension. Here, we are going to use $\Lambda$ as a split-generator of $\derived$. 

Let $\Lambda$ be a gentle algebra, not piecewise hereditary of Dynkin type and suppose that the AG-invariant of $\Lambda$ is of the form $[(b_1,c_1),\ldots,(b_p,c_p)]$. Put $G\coloneqq T_{\mathbf{E}_1}^{s_1}\circ\ldots\circ T_{\mathbf{E}_p}^{s_p}$ for $s_1,\ldots,s_p\in\mathbb{Z}$ and $F\coloneqq G^b$, where $b$ is the least common multiple of $b_1,\ldots,b_p$. Note that by Proposition \ref{twists-are-abelian} any composition of the twist functors induced by exceptional sequences consisting of the string complexes is, up to functorial isomorphism of the form $G$. If $\Lambda$ has one cycle (by Lemma \ref{shape-of-surface-vs-cycles}(2) this implies $p=2$), we furthermore assume that $s_2=0$ and $s_1$ is arbitrary, so that we can avoid taking the $\equiv$-relation from Proposition \ref{twists-relation-with-sigma}(1) into considerations in our calculations. For the one-cycle algebras, it will become clear in the proof of Theorem \ref{cycle-1-theorem} that it suffices to study the respective $\Hom^\bullet$-bases for a power of a single twist functor and the results will follow from the aforementioned relation from Proposition \ref{twists-relation-with-sigma}(1).

We keep the above notation throughout this section. We begin with some simple cases:
\begin{lemma}\label{homologies-easy-case}
	Let $P_{\gamma, 0}$ be an indecomposable projective module over $\Lambda$, such that $\gamma$ is homotopic to a boundary segment of $B_i$ and $n\in\mathbb{Z}$. Then:
	\begin{enumerate}[label=(\arabic*), noitemsep]
		\item $\Hom_{\derived}(\Lambda, \Sigma^a F^n(P_{\gamma, 0}))\neq 0$ if and only if $a=-\frac{b}{b_i}s_i\omega_in$.
		\item $\dim_\mathbb{K}\Hom_{\derived}^\bullet(P_{\xi,0}, F^n(P_{\gamma,0}))\leq 2$ for all $P_{\xi,0}\in\ind\proj\Lambda$.
	\end{enumerate} 
\end{lemma}
\begin{proof}
	(1) Observe, that there exists an arc $\gamma'$ between two consecutive marked points on $B_i$ (along its orientation), which is homotopic to a proper boundary segment between its endpoints such that $\gamma=\gamma'[0,k]$ for some $k\in\mathbb{Z}$. By Corollaries \ref{mouth-of-characteristic-component} and \ref{except-cycles-as-arcs}, $P_{\gamma,0}$ is in the same series of characteristic components as the exceptional cycle $\mathbf{E}_i$. Then, by Lemma \ref{tau-periodic-objects}, \ref{twist-functors-are-tau} and \ref{twist-functor-action}(1,4), for each $n\in\mathbb{Z}$ we have $F^n(P_{\gamma,0})\cong T_{\mathbf{E}_i}^{bs_in}(P_{\gamma,0})\cong \tau^{-bs_in}(P_{\gamma,0})\cong\Sigma^{\frac{b}{b_i}s_i\omega_in}P_{\gamma,0}$.
	
	(2) This follows from the facts that  $F^n(P_{\gamma,0})\cong\Sigma^{\frac{b}{b_i}s_i\omega_in}P_{\gamma,0}$ and that for the gentle algebras the $\Hom$-space between any two projective indecomposable modules has dimension at most 2.
\end{proof}
For the remaining projective modules, we are going to need some few technical observations. In Lemma \ref{twist-functor-multiple-action} we have given a formula for the image of $P_{\gamma,f}\in\ind\derived$ under the composition of the considered twist functors. Our aim is to describe the objects $P_{\gamma_n,f_n}\coloneqq F^n(P_{\gamma,0})$, where $\gamma\in\Delta$ and $\gamma$ is not homotopic to a boundary segment in terms of the sequences $L_{\gamma_n}$ and the gradings $f_n$ on them. We will need the following fact:
\begin{lemma}\label{cones-on-boundary-negative-sign}
	Let $P_{\gamma,f}\in\ind\derived$ and assume $\gamma$ is not homotopic to a boundary segment. Then there exist exact triangles of the form:
	\begin{center}
		\begin{tikzcd}[row sep=tiny]
			\Sigma^{-1} P_{\gamma,f}\arrow[r,"\phi_e"]&P_{(\gamma[0,-1])^e,(f[0,-1])^e}\arrow[r]&P_{\gamma[0,-1],f[0,-1]}\arrow[r]& P_{\gamma,f},\\
			\Sigma^{-1} P_{\gamma,f}\arrow[r,"\phi_s"]&P_{\gamma[-1,0])^s,(f[-1,0])^s}\arrow[r]&P_{\gamma[-1,0],\,f[-1,0]}\arrow[r]& P_{\gamma,f},,
		\end{tikzcd}
	\end{center}
	where $(\gamma[0,-1])^e, (f[0,-1])^e, (\gamma[-1,0])^s, (f[-1,0])^s$ are defined as in Lemma \ref{cones-on-the-boundary} and $\phi_e,\phi_s$ are boundary standard basis elements.
\end{lemma}
\begin{proof}
	We will show the existence of the first triangle, as the second one is constructed analogously. By Lemma \ref{cones-on-the-boundary} and (TR2) axiom there exists the following exact triangle:
	\begin{equation}\label{first-triangle}
		\begin{tikzcd}
			\Sigma^{-1}P_{\gamma,f}\arrow[r,"\phi"]&P_{(\gamma[0,-1])^e,(f[0,-1])^e}\arrow[r,"\psi"]&P_{\gamma[0,-1], f[0,-1]}\arrow[r]&P_{\gamma,f}.
		\end{tikzcd}
	\end{equation}
	Here, $\psi$ is a boundary standard basis element, while $\phi$ might not be. However, there exist a boundary standard basis element $\phi_e$ and gradings $g,f'$, which by Proposition \ref{cone-of-boundary-intersection}(2) fit into an exact triangle:
	\begin{equation}\label{second-triangle}
		\begin{tikzcd}
			\Sigma^{-1}P_{\gamma,f}\arrow[r,"\phi_e"]&P_{(\gamma[0,-1])^e,g}\arrow[r]&P_{\gamma[0,-1], f'}\arrow[r]&P_{\gamma,f}.
		\end{tikzcd}
	\end{equation}
	Observe that $|\mathfrak{B}(\Sigma^{-1}P_{\gamma,f}, P_{(\gamma[0,-1])^e,g})|\leq 2$ and there is only one boundary standard basis element ($\phi_e$, precisely), whose cone has its underlying arc of the form $\gamma[0,-1]$. Then $\phi$ has to contain a scalar multiply of $\phi_e$ as a linear summand and $g=(f[0,-1])^e$. Indeed, if $\phi$ didn't contain $\phi_e$ as a linear summand, then we would have $\cone(\phi)\cong P_{\gamma[-1,0],f''}\not\cong P_{\gamma[0,-1],f[0,-1]}$, since $\gamma[-1,0]\neq\gamma[0,-1]^\varepsilon$ for $\varepsilon\in\{\pm 1\}$, when $\gamma$ is not homotopic to a boundary segment.
	
	Using Proposition \ref{cone-of-boundary-intersection} and Lemma \ref{star-action-on-two-sequences} for the triangle (\ref{first-triangle}), we have $L_\gamma=L_{\gamma[0,-1]}\star L_{(\gamma[0,-1])^e}$, $f=f[0,-1]\star\Sigma g$, whereas by applying it to (\ref{second-triangle}) we get $L_{\gamma[0,-1]}=L_\gamma\star L_{((\gamma[0,-1])^e)^{-1}}$ with $f'=\Sigma\Sigma^{-1}f\star g^{-1}=f\star g^{-1}$. But the equalities $L_{\gamma[0,-1]}= L_\gamma\star L_{((\gamma[0,-1])^e)^{-1}}=(L_{\gamma[0,-1]}\star L_{(\gamma[0,-1])^e})\star L_{((\gamma[0,-1])^e)^{-1}}=L_{\gamma[0,-1]}\star( L_{(\gamma[0,-1])^e}\star L_{((\gamma[0,-1])^e)^{-1}})$ induce $f'=f\star g^{-1}=(f[0,-1]\star\Sigma g)\star g^{-1}=f[0,-1]$.
\end{proof}
\begin{lemma}\label{resulting-curve-as-string}
	Let $\gamma\in\Delta$ be an arc not homotopic to a boundary segment such that $s(\gamma)\in B_i$ and $t(\gamma)\in B_j$ and assume that $F$ and $b$ are as in the beginning of this subsection. Put $P_{\gamma_{n},f_{n}}\coloneqq F^n(P_{\gamma,0})$. There exists $\kappa\geq 0$ such that if $s_i,s_j\neq 0$ and $n\gg 0$, we have
	\begin{equation*}
		L_{\gamma_n}=L'\cdot (\ell_1^{\varepsilon_1},\ldots,\ell_q^{\varepsilon_q})^{-\frac{b}{b_i}s_in+\kappa\cdot\sgn(s_i)}\cdot L\cdot (\ell'^{\varepsilon'_{1}}_1,\ldots,\ell'^{\varepsilon'_{r}}_r)^{\frac{b}{b_j}s_jn-\kappa\cdot\sgn(s_j)}\cdot L'',
	\end{equation*} 
	and if $s_j\neq 0, s_i=0$ and $n\gg 0$, we have
	\begin{equation*}
		L_{\gamma_n}=L\cdot (\ell'^{\varepsilon'_{1}}_1,\ldots,\ell''^{\varepsilon'_{r}}_r)^{\frac{b}{b_j}s_jn-\kappa\cdot\sgn(s_j)}\cdot L'',
	\end{equation*}
	where:
	\begin{itemize}[noitemsep]
		\item $\langle\ell_1^{\varepsilon_1},\ldots,\ell_q^{\varepsilon_q}\rangle$ forms the corona of $B_i$ and $\langle\ell'^{\varepsilon_1'}_1,\ldots,\ell'^{\varepsilon_r'}_r\rangle$ forms the corona of $B_j$ such that $\ell_1$ ($\ell'_1$, respectively) is induced by the laminate endpoint, which is the closest to $s(\gamma)$ ($t(\gamma)$, respectively), with respect to the orientation of the boundary among all the other laminates occuring in the corona,
		\item neither the sequence $L$, nor the grading on it, depends on $n$,
		\item $L', L''$ are the sequences, which do not depend on $n$,
		\item $\kappa$ is independent on the choice of $\gamma$ and values of $s_i,s_j$ and $n$.
	\end{itemize}
\end{lemma}
\begin{figure}[h]
	\begin{center}
		\includesvg[width=450pt]{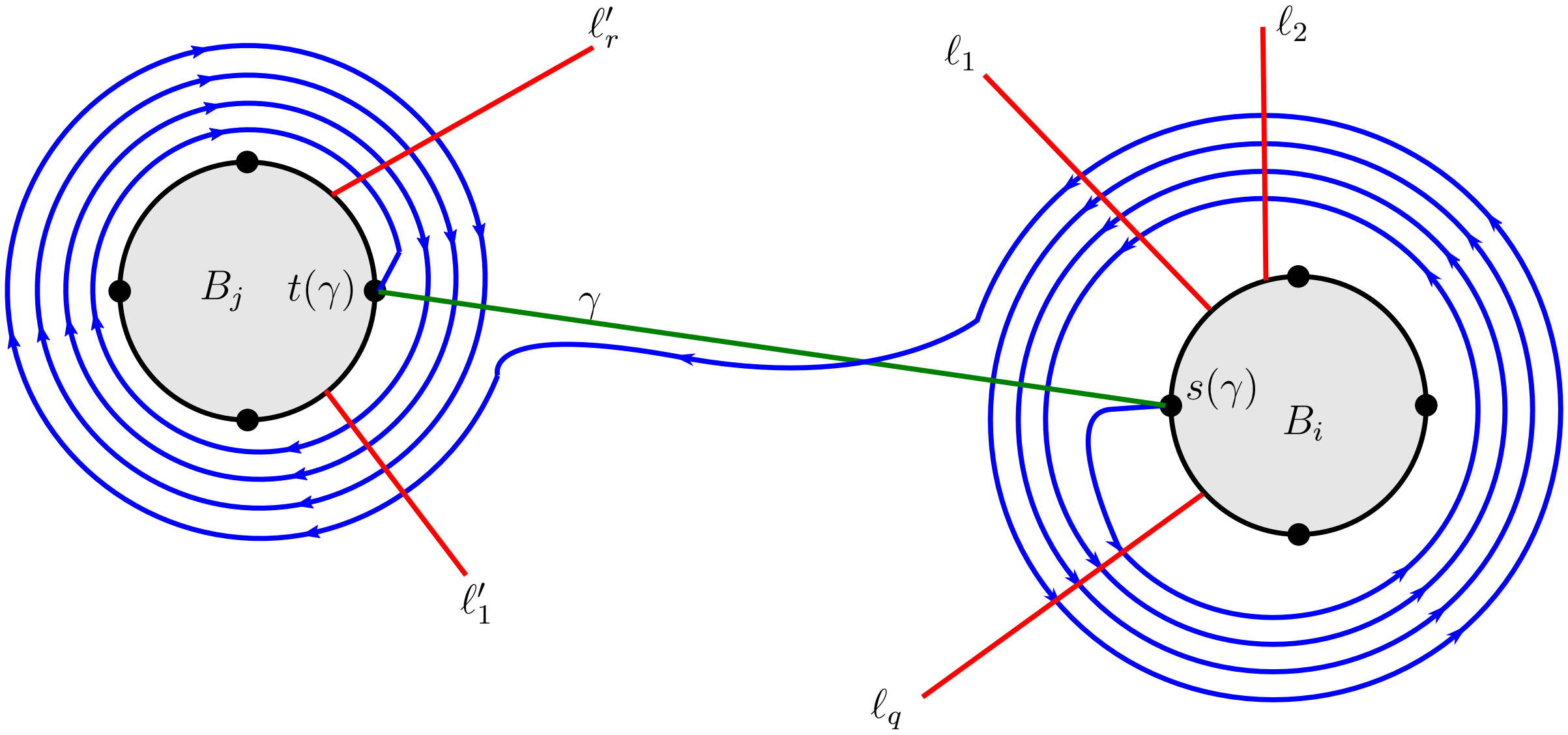}
	\end{center}
	\caption{An illustration of Lemma \ref{resulting-curve-as-string}. The arc $\gamma_{n}$ is represented by a blue curve. The green arc is $\gamma$ and the red curves denote the laminates. In this example $s_i,s_j>0$.}
\end{figure} 
\begin{proof}
	First, observe that $F^n(P_{\gamma,0})=T_{\mathbf{E}_i}^{bs_in}(T_{\mathbf{E}_j}^{bs_jn}(P_{\gamma,0}))$ if $i\neq j$ and $F^n(P_{\gamma,0})=T_{\mathbf{E}_i}^{bs_in}(P_{\gamma,0})$ if $i=j$ by Lemma \ref{twist-functor-action}. Several situations have to be considered in case of $i\neq j$, depending on the signs of $s_i$ and $s_j$ and two in the case $i=j$, depending on the sign on $s_i$. We give a proof only in the situation when $s_j>0$, as the proof of the remaining cases is analogous.
	
	\textbf{Step 1.} By Lemma \ref{twist-functor-multiple-action} we have $P_{\gamma_n,f_n}\coloneqq F^n(P_{\gamma,0})\cong P_{\gamma[bs_in,bs_jn],\,f[bs_in,bs_jn]}$; this follows from Proposition \ref{Auslander--Reiten-triangles} and by a simple induction. Assume that $L_\gamma=(\ell^\varepsilon)$ for some $\varepsilon\in\{\pm 1\}$ and let $f=0$ be the grading on $\gamma$. It follows from Lemmas \ref{cones-on-the-boundary}, \ref{star-action-on-two-sequences}, Proposition \ref{cone-of-boundary-intersection}(2) and the fact that $\star$ is associative, that we have:
	\begin{equation*}
		\begin{split}
			L_{\gamma[0,bs_jn]}&=(\ldots((L_\gamma\star L_{\gamma[0,0]^e})\star L_{\gamma[0,1]^e})\ldots)\star L_{\gamma[0,bs_jn-1]^e}\\
			&=L_\gamma\star(L_{\gamma[0,0]}\star L_{\gamma[0,1]^e}\star\cdots\star L_{\gamma[0,bs_jn-1]^e},\\
			f[0,bs_jn]&=(\ldots((f\star \Sigma f[0,0]^{e})\star\Sigma f[0,1]^{e})\ldots)\star \Sigma f[0,bs_jn-1]^e.
		\end{split}
	\end{equation*}
	Let $x_0\coloneqq t(\gamma)$ and denote by $x_{k}$ for $k=1,\ldots,b_j-1$ the next $b_j-1$ marked points on $B_j$, along the orientation of the boundary. It follows from Lemma \ref{cones-on-the-boundary} that $\gamma[0,m-1]^e$ is the arc homotopic to a proper boundary segment between $s(\gamma[0,m-1]^e)=x_{(m-1)\mod{b_j}}$ and $t(\gamma[0,m-1]^e)=x_{m\mod{b_j}}$, oriented along the orientation of $B_j$. By Lemma \ref{star-action-on-two-sequences} we deduce that for $k=0,\ldots,\frac{b}{b_j}s_jn-1$ we have
	\[
	L_{\gamma[0,kb_j]^e}\star\cdots\star L_{\gamma[0,kb_j+b_j-1]^e}=L_{\gamma[0,kb_j+b_j-1]^e\cdot\ldots\cdot\gamma[0,kb_j]^e}.
	\]
	The arc $\beta_j\coloneqq \gamma[0,kb_j+b_j-1]^e\cdot\ldots\cdot\gamma[0,kb_j]^e$ is homotopic to a proper boundary segment of $B_j$ that starts and ends in $x_{0}$ and is oriented clockwise around the orientation of $B_j$. It is easy to observe that $L_{\beta_j}=\mathfrak{l}\cdot(\ell'^{\varepsilon'_1}_1,\ldots, \ell'^{\varepsilon'_r}_r)\cdot\mathfrak{l}^{-1}$, where \[
	\mathfrak{l}=\begin{cases*}
		(\ell^{-\varepsilon}) & if $\ell$ is homotopic to a boundary segment of $B_j$,\\
		\varnothing & otherwise,
	\end{cases*}
	\]
	and $\varepsilon_1',\ldots,\varepsilon'_r\in\{\pm 1\}$. By Lemma \ref{corona-lemma-adjacent-laminates-are-different} we necessarily have $\ell'^{\varepsilon_1'}_1\neq\ell'^{-\varepsilon'_r}_r$, thus
	\[
	L_{\gamma[0,bs_jn]}=(\ell^\varepsilon)\star(\mathfrak{l}\cdot(\ell'^{\varepsilon'_1}_1,\ldots, \ell'^{\varepsilon'_r}_r)^{\frac{b}{b_s}s_sn}\cdot\mathfrak{l}^{-1}).
	\]
	 Observe, that when calculating $\star$, at most two elements of the sequence, located at its beginning, can be canceled out. It also follows from Proposition \ref{cone-of-boundary-intersection}(2) that the induced grading on the first element of $L_{\gamma[0,bs_jn]}$ equals either $0$, $1$ or $-1$ (it equals $0$ if and only if no cancellation in $L_{\gamma[0,bs_jn]}$ occurred). This follows from the shape of the iterative construction of $P_{\gamma[0,m], f[0,m]}$ as cone of the boundary standard basis elements $P_{\gamma[0,m-1]^e, f[0,m-1]^e}\rightarrow P_{\gamma[0,m-1], f[0,m]}$ for $m=1,\ldots,bs_jn$.
	
	If $s_i=0$, then we put $L\coloneqq(\ell^\varepsilon)\star (\mathfrak{l}\cdot(\ell'^{\varepsilon'_1}_1,\ldots, \ell'^{\varepsilon'_r}_r)^{2\cdot\sgn(s_j)}))$, $L''\coloneqq (\ell'^{\varepsilon'_1}_1,\ldots, \ell'^{\varepsilon'_r}_r)^{\sgn(s_j)}\cdot\mathfrak{l}^{-1}$, $\kappa\coloneqq 3$ and we finish the proof here.
	
	\textbf{Step 2}. Assume first that $s_i>0$. Similarly as in Step 1, we have
	\begin{equation*}
		\begin{split}
			L_{\gamma_n}&=L_{\gamma[bs_in-1,bs_jn]^s}\star(\ldots\star(L_{\gamma[1,bs_jn]^s}\star(L_{\gamma[0,bs_jn]^s}\star L_{\gamma[0,bs_jn]}))\ldots)\\
			&=(L_{\gamma[bs_in-1,bs_jn]^s}\star\ldots\star L_{\gamma[0,bs_jn]^s})\star L_{\gamma[0,bs_jn]},\\
			f_{n}&=\Sigma f[bs_in-1,bs_jn]^s\star(\ldots\star(\Sigma f[1,bs_jn]^s\star(\Sigma f[0,bs_jn]^s\star f[0,bs_jn]))\ldots)
		\end{split}
	\end{equation*}
	Let $y_0\coloneqq s(\gamma[0,bs_jn])=s(\gamma)$ and denote by $y_{m}$ for $m=1,\ldots,b_i-1$ the consecutive $b_i-1$ marked points on $B_i$, along the orientation. By Lemma \ref{cones-on-the-boundary} we deduce that $\gamma[m-1,bs_jn]^s$ for $m>0$ is the arc homotopic to a proper boundary segment of $B_i$ between $s(\gamma[m-1,bs_jn]^s)=y_{m\mod{b_i}}$ and $t(\gamma[m-1,bs_jn]^s)=y_{(m-1)\mod{b_i}}$. Analogously to Step 1, we deduce that for $k=0,\ldots,\frac{b}{b_i}s_in-1$ we have
	\[
	L_{\gamma[kb_i,bs_jn]^s}\star\cdots\star L_{\gamma[kb_i+b_i-1,bs_jn]^s}=L_{\gamma[kb_i+b_i-1,bs_jn]^s\cdot\ldots\cdot\gamma[kb_i,bs_jn]^s},
	\]
	and the arc $\beta_i\coloneqq \gamma[kb_i+b_i-1,bs_jn]^s\cdot\ldots\cdot\gamma[kb_i,bs_jn]^s$ is homotopic to a proper boundary segment on $B_i$ that starts and ends at $y_0$ and is oriented counter-clockwise around $B_i$. We have $L_{\beta_i}=\mathfrak{l}'\cdot(\ell_q^{-\varepsilon_q},\ldots,\ell_1^{-\varepsilon_1})\cdot\mathfrak{l}'^{-1}$, where $\varepsilon_1,\ldots,\varepsilon_q\in\{\pm 1\}$ and
	\[
	\mathfrak{l}'=\begin{cases*}
		(\ell^{\varepsilon}) & if $\ell$ is homotopic to a boundary segment of $B_i$,\\
		\varnothing & otherwise.
	\end{cases*}
	\]
	Observe that $\mathfrak{l}$ and $\mathfrak{l}'$ cannot be both non-empty, as otherwise $\gamma\colon y_0\rightarrow x_0$ would cross two laminates. It follows that $L_{\gamma[bs_in-1,bs_jn]^s}\star\ldots\star L_{\gamma[0,bs_jn]^s}=\mathfrak{l}'\cdot (\ell_q^{-\varepsilon_q},\ldots,\ell_1^{-\varepsilon_1})^{\frac{b}{b_i}s_in}\cdot\mathfrak{l}'^{-1}$. Therefore,
	\begin{equation}\label{gamma-as-concatenation}
	L_{\gamma_n}=(\mathfrak{l}'\cdot (\ell_q^{-\varepsilon_q},\ldots,\ell_1^{-\varepsilon_1})^{\frac{b}{b_i}s_in}\cdot\mathfrak{l}'^{-1})\star ((\ell^\varepsilon)\star (\mathfrak{l}\cdot(\ell'^{\varepsilon'_1}_1,\ldots, \ell'^{\varepsilon'_r}_r)^{\frac{b}{b_j}s_jn}\cdot\mathfrak{l}^{-1})).
	\end{equation}
	We have already established that the $\star$ action performed first (as in the formula above) cancels out at most one pair of adjacent elements. Denote by $k$ the number of pairs of laminates which are canceled out by both $\star$ actions. We claim that $k<\min(r+1,q+1)$. Suppose that is not the case and without loss of generality assume that $r\leq q$. Suppose that $\mathfrak{l}=\mathfrak{l}'=\varnothing$, here either $\ell^{\varepsilon}=\ell_1^{\varepsilon_1}$ or $\ell^{\varepsilon}=\ell'^{-\varepsilon_1'}_1$. In the first case, we have by assumption $\ell'^{\varepsilon'_m}_m=\ell_{(m+1)\mod{q}}^{\varepsilon_{(m+1)\mod{q}}}$ for $m=1,\ldots, r$ and $\ell'^{\varepsilon'_1}_1=\ell_{(r+2)\mod{q}}^{\varepsilon_{(r+2)\mod{q}}}$, hence $\ell_{(r+2)\mod{q}}^{\varepsilon_{(r+2)\mod{q}}}=\ell_2^{\varepsilon_2}$, thus $q=r$ by Lemma \ref{corona-lemma-adjacent-laminates-are-different} as the corona $L_{C_i}$ cannot contain two identical elements. Consequently, $L_{C_i}=L_{C_j}$ , so by Lemma \ref{curves-combinatorial-description}(2) we have $C_i=C_j$, therefore $i=j$ and $s_i=s_j$ by Lemma \ref{ci-curves-homotopy}(1)
	
	It is now easy to see that whenever all the remaining laminates, except of a single occurrence of $\ell'^{\varepsilon_r'}_r$ are canceled out, we have $L_{\gamma_n}=(\ell'^{\varepsilon_r'}_r)=(\ell_1^{\varepsilon_1})=(\ell^\varepsilon)$. Therefore, there exists $s\in\mathbb{Z}$, such that for $s_i\neq 0$ we have $\Sigma^sP_{\gamma,0}\cong F^n(P_{\gamma,0})\cong T_{\mathbf{E}_i}^{bs_in}(P_{\gamma,0})\cong \tau^{-bs_in}(P_{\gamma,0})$ by Lemma \ref{twist-functor-action}(1,4) and Proposition \ref{Auslander--Reiten-triangles}. This means that $P_{\gamma,0}$ is $\tau$-periodic, which is impossible by Lemma \ref{tau-periodic-objects} due to our assumption that $\gamma$ is not homotopic to a boundary segment.
	
	We proceed similarly if $\ell^\varepsilon=\ell'^{-\varepsilon_1'}$ or if $\mathfrak{l}$ or $\mathfrak{l}'$ are not empty. Note that we construct $P_{\gamma[m,bs_jn],f[m,bs_jn]}$ iteratively by calculating the consecutive cones of the standard basis elements $P_{\gamma[m-1,bs_jn]^s, f[m-1,bs_jn]^s}\rightarrow P_{\gamma[m-1,bs_jn], f[m-1,bs_jn]}$ for $m=1,\ldots,bs_in$ and the grading $f_n$ on the pair of the elements closest to the term $(\ell^\varepsilon)$ in the equation (\ref{gamma-as-concatenation}), which were not canceled out do not depend on $n$. Indeed, it is easy to see that the first $\min(r+1,q+1)$ elements, which precede or succeed $(\ell^\varepsilon)$ under the usual concatenation $\cdot$ instead of $\star$ are the same regardless of $n$ for $n\gg 0$.
	
	If $s_i<0$, we iteratively apply Lemma \ref{cones-on-boundary-negative-sign} to calculate $P_{\gamma_n,f_n}$ by a sequence of cones of the boundary standard basis elements $\Sigma^{-1}P_{\gamma[m-1,bs_jn], f[m-1,bs_jn]}\rightarrow P_{\gamma[m-1,bs_jn]^s, f[m-1,bs_jn]^s}$ and we obtain:
	\begin{equation*}
		\begin{split}
			L_{\gamma_n}&=L_{\gamma[bs_in+1,bs_jn]^s}\star(\ldots\star (L_{\gamma[-2,bs_jn]^s}\star(L_{\gamma[-1,bs_jn]^s}\star L_{\gamma[0,bs_jn]}))\ldots),\\
			f_n&=f[bs_in+1,bs_jn]^s\star\Sigma\Sigma^{-1}(\ldots\star ((f[-2,bs_jn]^s\star\Sigma\Sigma^{-1}((f[-1,bs_jn]^s\star \Sigma\Sigma^{-1}(f[0,bs_jn])))\ldots)\\
			&=(\,f[bs_in+1,bs_jn]^s\star(\ldots\star ((\,f[-2,bs_jn]^s\star((\,f[-1,bs_jn]^s\star f[0,bs_jn]))\ldots),
		\end{split}
	\end{equation*}
	where the last equality follows naturally from the action $\Sigma$ on the grading. By doing the analogous calculations as in the case of $s_i>0$, we obtain
	\begin{equation}
	L_{\gamma_n}=(\mathfrak{l}'\cdot (\ell_q^{\varepsilon_q},\ldots,\ell_1^{\varepsilon_1})^{\frac{b}{b_i}s_in}\cdot\mathfrak{l}^{-1})\star ((\ell^\varepsilon)\star (\mathfrak{l}\cdot(\ell'^{\varepsilon'_1}_1,\ldots, \ell'^{\varepsilon'_r}_r)^{\frac{b}{b_j}s_jn}\cdot\mathfrak{l}^{-1})),
	\end{equation}
	for which we similarly infer that the number canceled out pairs of laminates does not exceed $\min(r+1,q+1)$. Otherwise, we would get $L_{C_i}=L_{C_j^{-1}}$, thus $C_i=C_j^{-1}$ by Lemma \ref{curves-combinatorial-description}(2). By Lemma \ref{ci-curves-homotopy}(2) we deduce that $S$ is an annulus or equivalently, $\Lambda$ is a one-cycle algebra, which follows from Lemma \ref{shape-of-surface-vs-cycles}(2). However, our global assumption on $F$ excludes the situation when both coefficients $s_i,s_j$ are non-zero in this case, a contradiction.
	
	We also deduce that the grading on the first non-canceled out pair of the laminates does not depend on $n$. We can therefore put:
	\begin{itemize}[noitemsep]
		\item $L\coloneqq((\ell_1^{\varepsilon_1},\ldots,\ell_q^{\varepsilon_q})^{-2\cdot\sgn(s_i)}\cdot\mathfrak{l}')\star ((\ell^\varepsilon)\star (\mathfrak{l}\cdot(\ell'^{\varepsilon'_1}_1,\ldots, \ell'^{\varepsilon'_r}_r)^{2\cdot\sgn(s_j)}))$,
		\item $L'\coloneqq \mathfrak{l}'\cdot(\ell_1^{\varepsilon_1},\ldots,\ell_q^{\varepsilon_q})^{-\sgn(s_i)}$,
		\item $L''\coloneqq (\ell'^{\varepsilon'_1}_1,\ldots, \ell'^{\varepsilon'_r}_r)^{\sgn(s_j)}\cdot\mathfrak{l}^{-1}$,
		\item $\kappa\coloneqq 3$.
	\end{itemize}
	Observe that our definitions guarantee that no pairs of elements of the sequences are canceled out by the operation $\star$ outside the subsequence $L$.
\end{proof}
From now on, we assume that whenever the number $\kappa$ appears, it is as in Lemma \ref{resulting-curve-as-string}. Moreover, in the decomposition given in Lemma \ref{resulting-curve-as-string}, we refer to the subsequences $(\ell_1^{\varepsilon_1},\ldots,\ell_q^{\varepsilon_q})^\varepsilon$ and $(\ell'^{\varepsilon_1'},\ldots,\ell'^{\varepsilon_r'}_r)^{\varepsilon'}$ of $L_{\gamma_n}$ as to \emph{laps} of the arc $\gamma_n$ around the boundary $B_i$ and $B_j$, respectively. If $\varepsilon=1$ ($\varepsilon'=1$) then we say that the lap is oriented \emph{along} the boundary, and if $\varepsilon=-1$ ($\varepsilon'=-1$), then the lap is oriented \emph{backwards} to the boundary $B_i$ ($B_j$, respectively).

\begin{lemma}\label{grading-on-next-intersections}
	Let $(\gamma_{n},f_{n})$ be the graded arc constructed as in Lemma \ref{resulting-curve-as-string}, with all the notation kept from that Lemma. Suppose that $(\ell_k^{\varepsilon_k})^{(a)}$ with $k\in\{1,\ldots, q$\} (respectively $(\ell'^{\varepsilon'_k}_k)^{(a)}$ for $k\in\{1,\ldots, r\}$, $a\in\{1,\ldots, |\frac{b}{b_i}s_in|-\kappa\}$) is the occurrence of the intersection $\ell_k^{\varepsilon_k}$ (respectively, $\ell'^{\varepsilon'_k}_k$) in the $a$-th lap of $L_{\gamma_{n}}$ around the boundary $B_i$ preceding the subsequence $L$ (respectively, around the boundary $B_j$ succeeding $L$). Then
	\begin{equation*}
		\begin{split}
			f_{n}((\ell^{\varepsilon_k}_k)^{(a)})&=f_{n}((\ell^{\varepsilon_k}_k)^{(1)}) -(a-1)\sgn(s_i)\omega_i, \text{ for } a=2,\ldots, \left|\frac{b}{b_i}s_in\right|-\kappa,\\
			f_{n}((\ell'^{\varepsilon'_k}_k)^{(a)})&=f_{n}((\ell'^{\varepsilon'_k}_k)^{(1)}) -(a-1)\sgn(s_j)\omega_j, \text { for } a=2,\ldots,\left|\frac{b}{b_j}s_jn\right|-\kappa.
		\end{split}
	\end{equation*}
	Moreover, $f_{n}((\ell^{\varepsilon_k}_k)^{(1)})$ and $f_{n}((\ell'^{\varepsilon'_k}_k)^{(1)})$ do not depend on $n$.
\end{lemma}
\begin{proof}
	The claim follows from the construction of $\gamma_{n}$ in Lemma \ref{resulting-curve-as-string}. Four situations, depending on the signs of $s_i$ and $s_j$ have to be considered. We only sketch the proof for $s_i,s_j>0$. Consider $(\ell'^{\varepsilon'_k}_k)^{(a)}$ for $k\in\{1,\ldots, r\}$, $a\in\{1,\ldots, |\frac{b}{b_j}s_jn|-\kappa-1\}$. The occurrence of $(\ell'^{\varepsilon'_k}_k)^{(a+1)}$ happens in the $(a+1)$-th lap, while traversing $\gamma_{n}$ along the orientation of $B_j$, that is crossing all the laminates that form the corona of $B_j$, hence $f_{n}((\ell'^{\varepsilon'_k}_k)^{(a+1)})=f_{n}((\ell'^{\varepsilon'_k}_k)^{(a)})-\omega_j$ by Lemma \ref{winding-number-lemma}.
	
	Now, by following the formula in Lemma \ref{resulting-curve-as-string}, consider $(\ell^{\varepsilon_k}_k)^{(a)}$ for $k\in\{1,\ldots, q\}, a\in\{2,\ldots, |\frac{b}{b_i}s_in|-\kappa\}$. Then $(\ell^{\varepsilon_k}_k)^{(a-1)}$ occurs in the $(a-1)$-th lap of $\gamma_n$ by traversing along the boundary $B_i$. We similarly infer that $f_{n}((\ell^{\varepsilon_k}_k)^{(a-1)})=f_{n}((\ell^{\varepsilon_k}_k)^{(a)})-\omega_i$ and the claim follows.
	
	The fact that $f_{n}((\ell^{\varepsilon_k}_k)^{(1)})$ and $f_{n}((\ell'^{\varepsilon'_k}_k)^{(1)})$ do not depend on $n$ follows directly from Lemma \ref{resulting-curve-as-string} as $(\ell^{\varepsilon_k}_k)^{(1)}$ and $(\ell'^{\varepsilon_k'}_k)^{(1)}$ are the elements of the first lap preceding or succeeding, respectively, the subsequence $L$, grading on which is independent on $n$.
\end{proof}

We can now describe bases of the spaces $\Hom_{\derived}^\bullet(\Lambda, F^n(P_{\gamma,0}))$, where $\gamma\in\Delta$ is not homotopic to a boundary segment.

\begin{lemma}\label{possible-morphisms-lemma}
	Let $G$, $b$ and $F$ be as defined at the beginning of this subsection. Let $P_{\gamma,0}$ be a projective module, whose arc $\gamma\in\Delta$ is not homotopic to a boundary segment and $s(\gamma)\in B_i$, $t(\gamma)\in B_j$. Let $P_{\gamma_n,f_n}\coloneqq F^n(P_{\gamma,0})$ for $n\gg 0$. Let $P_{\xi,0}$ be a projective module.

	Suppose first that $\xi\in\Delta$ is homotopic to a boundary segment of $B_k$ with $k\in\{i,j\}$.
	\begin{enumerate}[noitemsep, label=(\arabic*)]
		\item If  $i\neq j$, then $\mathfrak{B}(P_{\xi,0}, P_{\gamma_n,f_n})$ has at most one element. If such element exists, then its degree equals $-\frac{b}{b_k}s_k\omega_kn+v$ with $v$ independent on $n$.
		\item If $i=j$, then $\mathfrak{B}(P_{\xi,0}, P_{\gamma_n,f_n})$ has $d\leq 2$ elements, and the degrees of these elements are of the form $-\frac{b}{b_k}s_k\omega_kn+v_l$ with $v_l$ independent on $n$ for $l=1,\ldots,d$.
	\end{enumerate}
	Suppose now that $\xi\in\Delta$ is not homotopic to a boundary segment and has at least one endpoint on $B_i\cup B_j$.
		\begin{enumerate}[noitemsep, label=(\arabic*)]
			\setcounter{enumi}{2}
			\item Suppose that $i\neq j$, $\xi$ has $d\in\{1,2\}$ endpoints on $B_k$ for a fixed $k\in\{i,j\}$ and no endpoints on $B_w$ with $w\in\{i,j\}\setminus\{k\}$, then
			\begin{equation*}
				\begin{split}
					\mathfrak{B}(P_{\xi,0}, P_{\gamma_n,f_n}) &= \coprod_{l=1}^d\left\{\phi_{l,a}\;|\; a\in\{1,\ldots, k_l\}\right\}\amalg \{\psi_{1,m}\;|\;m\in M_1\}\amalg\mathfrak{B}'(P_{\xi,0}, P_{\gamma_n,f_n}),
				\end{split}
			\end{equation*}
			with $k_l\in\{|\frac{b}{b_k}s_kn|-\kappa-1,|\frac{b}{b_k}s_kn|-\kappa\}$ and with $\deg(\phi_{l,a})=-\sgn(s_k)\omega_ka+v_l$ for $a=1,\ldots,k_l$ and $v_l$ independent on $n$, for $l=1,\ldots,d$. Furthermore, $|M_1|<\infty$, $|M_1|$ does not depend on $n$ and $\deg(\psi_{1,m})=-\frac{b}{b_k}s_k\omega_kn+v'_m$ with $v'_m$ independent on $n$ for all $m\in M_1$. Finally, $\mathfrak{B}'(P_{\xi,0}, P_{\gamma_n,f_n})$ is a (possibly empty) finite set, independent on $n$.
			\item Suppose that $i\neq j$ and $\xi$ has one endpoint on $B_i$ and one endpoint on $B_j$. Then
			\begin{equation*}
				\begin{split}
					\mathfrak{B}(P_{\xi,0}, P_{\gamma_n,f_n}) &= \coprod_{l=1}^{2}\left(\left\{\phi_{l,a}\;|\; a\in \{1,\ldots, k_l\}\right\}\amalg \{\psi_{l,m}\;|\; m\in M_l\}\right)\amalg \mathfrak{B}'(P_{\xi,0}, P_{\gamma_n,f_n}).
				\end{split}
			\end{equation*}
			Here, $k_1\in\{|\frac{b}{b_i}s_in|-\kappa-1,|\frac{b}{b_i}s_in|-\kappa\}$ and $k_2\in\{|\frac{b}{b_j}s_jn|-\kappa-1,|\frac{b}{b_j}s_jn|-\kappa\}$. We have $\deg(\phi_{1,a})=-\sgn(s_i)\omega_ia+v_1$ for $a=1,\ldots, k_1$, $\deg(\phi_{2,a})=-\sgn(s_j)\omega_ja+v_2$ for $a=1,\ldots, k_2$, where $v_1,v_2$ are independent on $n$. Moreover, $|M_1|,|M_2|<\infty$, $|M_1|, |M_2|$ do not depend on $n$ and $\deg(\psi_{1,m})=-\frac{b}{b_i}s_i\omega_in+v'_m$ with $v'_m$ independent on $n$ for all $m\in M_1$ and $\deg(\psi_{2,m})=-\frac{b}{b_j}s_j\omega_jn+v_m$ for all $m\in M_2$. Finally, $\mathfrak{B}'(P_{\xi,0}, P_{\gamma_n,f_n})$ is as in (3).
			\item Suppose that $i=j$ and $\xi$ has $d\in\{1,2\}$ endpoints on $B_i$. Then
			\begin{equation*}
				\begin{split}
					\mathfrak{B}(P_{\xi,0}, P_{\gamma_n,f_n}) &= \coprod_{l=1}^{2d}\left\{\phi_{l,a}\;|\; a\in {1,\dots, k_l}\right\}\amalg\{\psi_{1,m}\;|\;m\in M_1\}\amalg \mathfrak{B}'(P_{\xi,0}, P_{\gamma_n,f_n}).
				\end{split}
			\end{equation*}
			Here, $k_l\in\{|\frac{b}{b_i}s_in|-\kappa-1,|\frac{b}{b_i}s_in|-\kappa\}$ for $l=1,\ldots,2d$. We have $\deg(\phi_{l,a})=-\sgn(s_i)\omega_ia+v_l$ for $a=1,\ldots, k_l$, and $v_l$ independent on $n$ for $l=1,\ldots, 2d$. Furthermore, $|M_1|<\infty$, $|M_1|$ does not depend on $n$ and $\deg(\psi_{1,m})=-\frac{b}{b_i}s_i\omega_in+v'_m$ with $v'_m$ independent on $n$ for all $m\in M_1$. Finally, $ \mathfrak{B}'(P_{\xi,0}, P_{\gamma_n,f_n})$ is as in (3).
		\end{enumerate}
		The remaining case is as follows:
		\begin{enumerate}[noitemsep, label=(\arabic*), start=6]
			\item If $\xi$ has no endpoints on $B_i$ and $B_j$, then $\mathfrak{B}(P_{\xi,0}, P_{\gamma_n,f_n})=\emptyset$.
		\end{enumerate}
\end{lemma}
\begin{proof}
	Recall first that from Lemma \ref{twist-functor-action}(1) we have	
	\[
	F(P_{\gamma,0})=\begin{cases*}
		T_{\mathbf{E}_i}^{bs_i}(T_{\mathbf{E}_j}^{bs_j}(P_{\gamma,0})) & if $i\neq j$,\\
		T_{\mathbf{E}_i}^{bs_i}(P_{\gamma,0}) & if $i=j$.
	\end{cases*}
	\]
	By Lemma \ref{resulting-curve-as-string}, we have $$L_{\gamma_n}=\begin{cases*}
		L'\cdot L_s\cdot L\cdot L_e\cdot L'' & if $i=j$ or $i\neq j$ and $s_i,s_j\neq 0$,\\
		L\cdot L_e\cdot L'' & if $i\neq j$ and $s_i=0, s_i\neq 0$,\\
		L'\cdot L_s\cdot L & if $i\neq j$ and $s_i\neq 0, s_j=0$,
	\end{cases*}$$ where $L_s\coloneqq (\ell_1^{\varepsilon_1},\ldots,\ell_q^{\varepsilon_q})^{-\frac{b}{b_i}s_in+\kappa\cdot\sgn(s_i)}$, $L_e\coloneqq(\ell'^{\varepsilon_1'}_1,\ldots,\ell'^{\varepsilon'_r}_r)^{\frac{b}{b_j}s_jn-\kappa\cdot\sgn(s_j)}$, and the elements of this sequence as well as $L,L',L''$ are defined as in Lemma \ref{resulting-curve-as-string}.

	(1) In this case $\xi$ intersects $\gamma_n$ at most once. Assume that $k=i$. The graded intersection between $(\xi,0)$ and $(\gamma_n,f_n)$, if it  exists, is determined by the first element in $L_{\gamma_n}$, denoted  $\ell^\varepsilon$, and the unique laminate in $L_{\xi}$. Let $\ell'^{\varepsilon'}$ be the first element of $L_s$. By Lemma \ref{grading-on-next-intersections} we have $f_n(\ell'^{\varepsilon'})=-\frac{b}{b_i}s_i\omega_in+(\kappa+1)\omega_i\sgn(s_i)+v$ for some $v$ independent on $n$. Put $v'\coloneqq (\kappa+1)\omega_i\sgn(s_i)+v$. By the fact that the length of $L'$ does not depend on $n$, we infer that $f_n(\ell^\varepsilon)=f_n(\ell'^{\varepsilon'})+v''=-\frac{b}{b_i}s_i\omega_in+v'+v''$ for some $v''$ independent on $n$. By the definition of the graded intersection we obtain a graded basis element $P_{\xi,0}\rightarrow\Sigma^{|\mathbf{a}|}P_{\gamma_n,f_n}$ with $|\mathbf{a}|=f_n(\ell^\varepsilon)-0=-\frac{b}{b_k}s_k\omega_in+v'+v''$. The proof for $k=j$ is dual.
	
	(2) In this case we obtain at most two graded intersections, described in the same way as in (1).
	
	The proofs of the cases (3)-(5) are similar and we will show only (3). 
	
	(3) Assume without loss of generality that $k=i$. In this case we have
	\begin{equation}
		\begin{split}
			\Hom_{\derived}^\bullet(P_{\xi,0}, F^n(P_{\gamma,f})) &\cong\Hom_{\derived}^\bullet(P_{\xi,0}, T_{\mathbf{E}_i}^{bs_in}(T_{\mathbf{E}_j}^{bs_jn}(P_{\gamma,0})))\\&\cong\Hom_{\derived}^\bullet(T_{\mathbf{E}_j}^{-bs_jn}(P_{\xi,0}), T_{\mathbf{E}_i}^{bs_in}(P_{\gamma,0}))\\&\cong\Hom_{\derived}^\bullet(P_{\xi,0}, T_{\mathbf{E}_i}^{bs_in}(P_{\gamma,0}))
		\end{split}
	\end{equation}
	by Lemma \ref{twist-functor-action}. Therefore, it suffices to consider the case $s_j=0$.
	
	Let $L_\xi=(\ell^\varepsilon)$. By assumption, $\xi$ intersects the curve $C_i^{-\sgn(s_i)}$ wrapping $B_i$ around exactly $d$ times. Denote by $\mathbb{P}_1,\ldots,\mathbb{P}_q$ the consecutive non-flattable polygons around $B_i$.
	By $E_{m}$ we denote the edge of $\mathbb{P}_{m}$, which contains its unique marked point. If $m=q$, then $m+1\coloneqq 1$, and if $m=1$ then $m-1\coloneqq q$. Denote by $\xi'$ a homotopy representative of the arc $\xi$ and let $\eta'$ be a homotopy representative of an arc or a closed curve $\eta$. Recall, that all the considered curves are in minimal position. Each of the intersections $\mathbf{c}_l$ of $\xi$ and $C^{-\sgn(s_i)}$ for $l=1,\ldots, d$ is constructed in one of the four ways, which we outline below. Moreover, we show, that the existence of $\mathbf{c}_l$ automatically guarantees existence of graded intersections, constructed the same way as $\mathbf{c}_l$, between $(\xi,0)$ and graded arc $(\eta,h)$ if $\eta'$ (and hence $\eta$) crosses a sufficient sequence of laminates in $\Delta^*$ in the same order as $C^{-\sgn(s_i)}$. 
	\begin{enumerate}[noitemsep, label=(\alph*)]
		\item $\ell$ is not intersected by $C_i$ and $\ell_{m_l}$, $E_{m_l}$, $\ell_{m_l+1}$, $\ell$ appear in the counter-clockwise order on the boundary of $\mathbb{P}_{m_l}$ for some $m_l\in\{1,\ldots,q\}$. Let $\eta'$ be a curve with $L\coloneqq(\ell_{m_l}^{\varepsilon_{m_l}},\ell_{m_l+1}^{\varepsilon_{m_l+1}})^{\pm 1}\subseteq L_{\eta'}$ and $\eta''\subseteq\mathbb{P}_{m_l}$ a subcurve of $\eta'$, which corresponds to the subsequence $L$. Then $|\eta''\cap\xi'|=1$. If $\eta'$ is a representative of a graded arc $(\eta, h)$, then this intersection gives rise to the graded intersection $\mathbf{b}_l$ between $(\xi,0)$ and $(\eta,h)$ in degree $|\mathbf{b}_l|= h(\ell_{m_l}^{\pm\varepsilon_{m_l}})-0=h(\ell_{m_l}^{\pm\varepsilon_{m_l}})$.
		\item $\ell$ is not intersected by $C_i$ and $E_{m_l}$, $\ell_{m_l}$, $\ell$, $\ell_{m_l+1}$, for some $m$ as above, appear in the counter-clockwise order on the boundary of $\mathbb{P}_{m_l}$. This is a dual situation to (a) and if we take $(\eta,h)$ as above, the induced graded intersection $\mathbf{b}_l$ has degree $|\mathbf{b}_l|= h(\ell_{m_l+1}^{\pm\varepsilon_{m_l+1}})$.
		\item $\ell=\ell_{m_l}$ (with $m_l$ and $l$ as above) is intersected by $C_i$. This means that one of the endpoints of $\xi$ is on $E_{m_l-1}$ and another on $E_{m_\ell}$. Assume that $\ell_{m_l-1}, E_{m_l-1}, \ell_{m_l}$ appear in the counter-clockwise order on the boundary of $\mathbb{P}_{m_l-1}$ and $\ell_{m_l+1}, E_{m_l}, \ell_{m_l}$ in that order on the boundary of $\mathbb{P}_{m_l}$. Consider a curve $\eta'$ with $L\coloneqq(\ell_{m_l-1}^{\varepsilon_{m_l-1}},\ell_{\ell_m}^{\varepsilon_{\ell_m}}, \ell_{m_l+1}^{\varepsilon_{m_l+1}})^{\pm 1}\subseteq L_{\eta'}$ and its subcurve $\eta''\subseteq \mathbb{P}_{m_l-1}\cup\mathbb{P}_{m_l}$, which corresponds to the subsequence $L$. Then $|\eta''\cap\xi'|=1$. The exact location of the intersection depends on the homotopy representative of $\xi'$, if it occurs in $\mathbb{P}_{m_l-1}$, then the degree of the induced graded intersection $\mathbf{b}_l$ between $(\xi,0)$ and $(\eta, h)$ equals $|\mathbf{b}_l|=h(\ell_{m_l-1}^{\pm\varepsilon_{m_l-1}})$, while if it occurs in $\mathbb{P}_{m_l}$, then it equals $|\mathbf{b}_l|=h(\ell_{m_l+1}^{\pm\varepsilon_{m_l+1}})$. However, following the formula (\ref{grading-formula}), we easily verify that these two values coincide.
		
		\item $\ell=\ell_{m_l}$ is as in (c). Assume that $\ell_{m_l}, E_{m_l-1}, \ell_{m_l-1}$ appear in the counter-clockwise order on the boundary of $\mathbb{P}_{m_l-1}$ and $\ell_{m_l}, E_{m_l}, \ell_{m_l+1}$ in that order on the boundary of $\mathbb{P}_{m_l}$. If we take $(\eta,h)$ as above, the induced graded intersection $\mathbf{b}_l$ has degree $|\mathbf{b}_l|=h(\ell_{m_l+1}^{\pm\varepsilon_{m_l+1}})=h(\ell_{m_l-1}^{\pm\varepsilon_{m_l-1}})$.
	\end{enumerate}
	The situations (a)-(c) are depicted on Figure \ref{cases-of-morphisms-around-boundary}. The situation (d) is dual to (c).
	\begin{figure}[h]
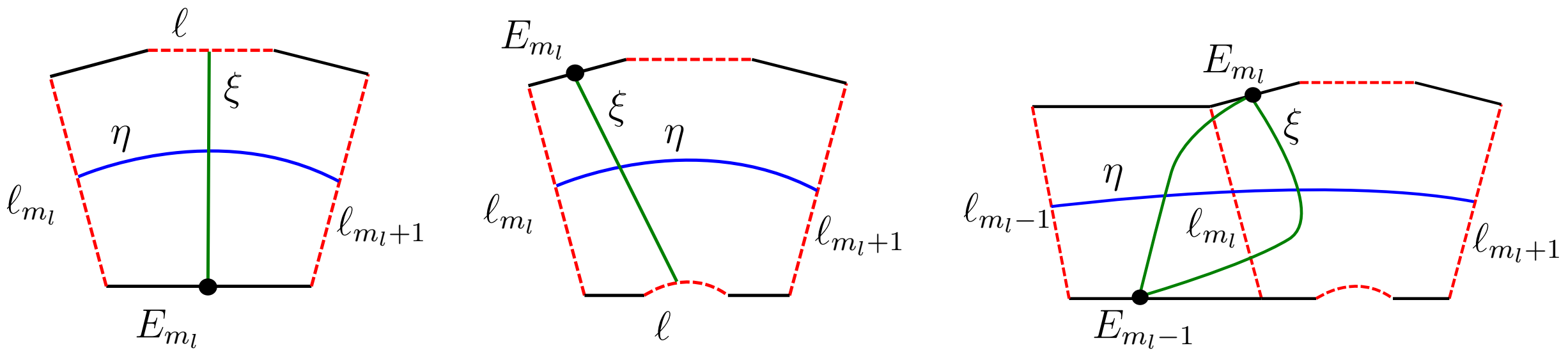

		\centering
		\adjustbox{trim=0mm -2mm 5mm -2mm, clip}{%
			\includesvg[width=0.35\textwidth]{morphisms-case-1}%
		}%
		\hspace{-0.02\textwidth}%
		\includesvg[width=0.35\textwidth]{morphisms-case-2}%
		\hspace{-0.05\textwidth}%
		\adjustbox{trim=0mm -3mm 10mm -3mm, clip}{\includesvg[width=0.45\textwidth]{morphisms-case-3}}
		\caption{The situations (a)-(c), depicted from left to right, visualizing the possible intersections between $\xi$ and curve encircling a part of $B_i$. On the third diagram, two representatives of $\xi$ are shown, which intersect $\eta$ in two different polygons.}
		\label{cases-of-morphisms-around-boundary}
	\end{figure}

	Consider a representative $\gamma'_n$ of $\gamma_n$. Then there exist $0<t_1<t_2<1$ such that the laminates intersected by $\gamma'_n([t_1,t_2])$  are the ones that appear in $L_s$, and we assume that $\gamma'_n(t_1)$, $\gamma'_n(t_2)$ are on (representatives of) the laminates. In other words, $\gamma'_n([t_1,t_2])$ crosses the polygons $\mathbb{P}_1,\ldots,\mathbb{P}_q$ via the same laminates and in the same order as any representative of the curve $C_i^{-\sgn(s_i)}$ exactly $|\frac{b}{b_i}s_in|-\kappa$ times, with except of the last polygon, which is crossed $|\frac{b}{b_i}s_in|-\kappa-1$ times.
	
	Consequently, we have graded intersections $\mathbf{b}_{l,a}$ for  $a\in\{1,\ldots, k_l\}$, where $k_l\in\{|\frac{b}{b_i}s_in|-\kappa-1,|\frac{b}{b_i}s_in|-\kappa\}$ and the gradings of the consecutive intersections are of the form $|\mathbf{b}_{l,a}|=f_n((\ell_{m_l+\nu_l}^{-\sgn(s_i)\cdot\varepsilon_{m_l+\nu_l}})^{(a)})$ for some $m_l\in\{1,\ldots, q\}$ $\nu_l\in\{-1,0,1\}$. Here, $(\ell_{m_l+\nu_l}^{-\sgn(s_i)\cdot\varepsilon_{m_l+\nu_l}})^{(a)}$ denotes the $a$-th occurrence of $\ell_{m_l+\nu_l}^{-\sgn(s_i)\cdot\varepsilon_{m_l+\nu_l}}$ in $L_{\gamma'_n}$, as described in Lemma \ref{grading-on-next-intersections}.
	
	By applying Lemma \ref{grading-on-next-intersections} we have $|\mathbf{b}_{l,a}|=v_l-(a-1)\sgn(s_i)\omega_i$ for some $v_l$ independent on $n$. These intersections induce the morphisms $\phi_{l,a}$ as defined in the statement of the lemma. There can be no more intersections lying on $\gamma'_n([t_1,t_2])$, as this would lead to $\xi$ intersecting $C^{-\sgn(s_i)}_i$ more than $d$ times.
	
	Let us consider the remaining intersections. The number $|\xi'\cap\gamma'_n([0,t_1)\cup(t_2,1])|$ is finite and does not depend on $n$. Indeed, it follows from Lemma \ref{resulting-curve-as-string} that $\gamma'_n([0,t_1)\cup(t_2,1])$ crosses the same laminates and polygons in the same order regardless of $n$. Every intersection in $|\xi'\cap\gamma'_n((t_2,1])|$, except possibly the one at the boundary, gives rise to a graded intersection and therefore a standard basis element in degree determined by grading on an element of $L$ or the last laminate of $L_s$, all of them independent on $n$. We put $\mathfrak{B}'(P_{\xi, 0}, P_{\gamma_n,f_n})$ to contain the basis elements corresponding to these maps.

 	Similarly, any intersection in $|\xi'\cap\gamma'_n([0,t_1)|$, except possibly the one at the boundary, gives rise to a standard basis element in degree determined by some element of $L'$ or the first element of $L_s$. By the similar argument as used in (1), for any $\ell'\in L'$ we have $f_n(\ell'^{\varepsilon'})=-\frac{b}{b_i}s_i\omega_in+v_{\ell'^{\varepsilon'}}$ for some $v_{\ell'^{\varepsilon'}}$ independent on $n$. Therefore, there exist basis elements $\psi_{1,m}\in\mathfrak{B}(P_{\xi,0}, P_{\gamma_n,f_n})$, indexed by $m\in M_1$ with $|M_1|<\infty$ in degrees as required and this concludes the proof.
	
	For (5) observe that the $d$ graded intersections between $(\xi,0)$ and $(C_i,h)$ induce $2d$ sets of graded intersections between $(\xi,0)$ and $(\gamma_n,f_n)$ as $\gamma_n$ has two sequences of laps around $B_i$: ones oriented along the boundary and others oriented backwards.
	
	(6) Let $\xi$ be an arc with no endpoints on $B_i$ and $B_j$. Assume first that $i\neq j$. By Lemma \ref{twist-functor-action}(1) we have $P_{\xi,0}\cong T_{\mathbf{E}_i}^{bs_in}(T_{\mathbf{E}_j}^{bs_jn}(P_{\xi,0}))$ and the following isomorphisms
	\begin{equation*}
		\begin{split}
			\Hom_{\derived}^\bullet(P_{\xi,0}, F^n(P_{\gamma,f})) &\cong\Hom_{\derived}^\bullet(T_{\mathbf{E}_i}^{bs_in}(T_{\mathbf{E}_j}^{bs_jn}(P_{\xi,0})), T_{\mathbf{E}_i}^{bs_in}(T_{\mathbf{E}_j}^{bs_jn}(P_{\gamma,0})))\\&\cong\Hom_{\derived}^\bullet(P_{\xi,0}, P_{\gamma,0}).
		\end{split}
	\end{equation*}
	Since $\xi,\gamma\in\Delta$, they can only intersect at the boundary, but this is impossible due to our assumptions on the location of their endpoints, which means the last graded Hom-space in the above chain of isomorphisms is trivial. The case $i=j$ is treated in the same way.
\end{proof}
As a consequence, we obtain the following result:
\begin{corollary}\label{cohomology-number}
	Let $P_{\eta,0}$ be a projective module such that $s(\eta)\in B_i$ and $t(\eta)\in B_j$ and $\eta$ is not homotopic to a boundary segment. Then for $n\gg0$ we have:
	\begin{equation*}
		\begin{split}
			\max\left(a\in\mathbb{Z}\;|\; \Hom_{\derived}(\Lambda, \Sigma^aF^n(P_{\eta,h}))\neq 0\right)&=\max\left(-\frac{b}{b_i}s_i\omega_in+u, -\frac{b}{b_j}s_j\omega_jn+v, w\right),\\
			\min\left(a\in\mathbb{Z}\;|\; \Hom_{\derived}(\Lambda, \Sigma^aF^n(P_{\eta,h}))\neq 0\right)&=\min\left(-\frac{b}{b_i}s_i\omega_in+u', -\frac{b}{b_j}s_j\omega_jn+v', w'\right),
		\end{split}
	\end{equation*}
	where $u, u', v, v', w, w'$ are independent on $n$.
\end{corollary}
\begin{proof}
	This follows immediately from Lemma \ref{possible-morphisms-lemma} and the fact that $P_{\eta,0}$ satisfies conditions (4) or (5) of Lemma \ref{possible-morphisms-lemma}.
\end{proof}
By combining the results from Lemmas \ref{non-homotopic-laminates-and-curves}, \ref{homologies-easy-case}, \ref{possible-morphisms-lemma} and Corollary  \ref{cohomology-number} we have:
\begin{proposition}\label{homologies-minmax}
	\phantom{a}\begin{enumerate}[noitemsep, label=(\arabic*)]
		\item For $n\gg 0$ we have:
		\begin{equation*}
			\hspace{-1cm}
			\begin{split}
				\max\left(a\in\mathbb{Z}\;|\; \Hom_{\derived}(\Lambda, \Sigma^aF^n(\Lambda))\neq 0\right)&=\max\left(-\frac{b}{b_1}s_1\omega_1n+v_1,\ldots, -\frac{b}{b_p}s_p\omega_pn+v_p, v'\right),\\
				\min\left(a\in\mathbb{Z}\;|\; \Hom_{\derived}(\Lambda, \Sigma^aF^n(\Lambda))\neq 0\right)&=\min\left(-\frac{b}{b_1}s_1\omega_1n+v_1',\ldots, -\frac{b}{b_p}s_p\omega_pn+v_p', v''\right),
			\end{split}
		\end{equation*}
		for $v_1,v_1',\ldots, v_p,v_p', v', v''\in\mathbb{Z}$ independent on $n$.
		\item The number of non-zero summands of $\epsilon_{\Lambda,F^n(\Lambda)}(t)$ grows linearly with respect to $n$.\qed
	\end{enumerate}
\end{proposition}

\subsection{Entropy}
The following general result will be useful in our considerations:
\begin{lemma}[{\cite[Lemma 3.1]{ciborski}}]\label{limit-lemma}
	Let $(A_n)_{n>0}$ be a sequence of non-empty finite multisubsets of real numbers of cardinality growing at most polynomially with respect to $n$. Then
	\[
	\lim_{n\to\infty}\frac{1}{n}\log\left(\sum_{a\in A_n} \exp(a)\right)=\lim_{n\to\infty}\frac{1}{n}\max_{a\in A_n}(a).\eqno\qed
	\]
\end{lemma}

We can now proof the results regarding the entropy of the compositions of the considered twist functors.

\begin{proof}[Proof of Theorem \ref{cycle-1-theorem}(1)] (cf. \cite[Proposition 3.8]{ciborski})
	Suppose that $\Lambda$ has one cycle. Recall from Example \ref{ag-invariant-examples}(2) that the AG-invariant consists of two pairs and the corresponding twist functors are subject to the relation $\Sigma^{\omega_1}\equiv T_{\mathbf{E}_1}^{b_1}\circ T_{\mathbf{E}_2}^{-b_2}$ by Proposition \ref{twists-relation-with-sigma}. Therefore,
	\begin{equation}\label{proof-of-entropy-relations-twists-sigma}
		\begin{split}
			\Sigma^{\omega_1s_2}&\equiv T_{\mathbf{E}_1}^{s_2b_1}\circ T_{\mathbf{E}_2}^{-s_2b_2},\\
			\Sigma^{-\omega_1s_2}\circ T_{\mathbf{E}_1}^{s_2b_1}&\equiv T_{\mathbf{E}_2}^{b_2s_2}.
		\end{split}
	\end{equation}
	Consequently, $G^{b_2}\equiv T_{\mathbf{E}_1}^{s_1b_2}\circ T_{\mathbf{E}_2}^{s_2b_2}\equiv\Sigma^{-\omega_1s_2}\circ T_{\mathbf{E}_1}^{s_1b_2+s_2b_1}$. By Proposition \ref{homologies-minmax}, Lemma \ref{limit-lemma} and Lemma \ref{shift-properties}(1), for all $t\in\mathbb{R}$ we have
	\begin{equation*}
		\begin{split}
			h_{G^{b_2}}(t)&=h_{\Sigma^{-\omega_1s_2}}(t)+h_{T_{\mathbf{E}_1}^{s_1b_2+s_2b_1}}(t)=-\omega_1s_2t+\lim_{n\to\infty}\frac{1}{n}\max\left(\left(\frac{\omega_1(s_1b_2+s_2b_1)n}{b_1}+v_1\right)t,-v't\right)
		\end{split}
	\end{equation*}
	for some $v_1,v'$ independent on $n$. Thus
	\begin{equation*}
		\begin{split}
			h_{G^{b_2}}(t)&=-\omega_1s_2t+\max\left(\frac{\omega_1(s_1b_2+s_2b_1)}{b_1}t, 0\right)=\max\left(\frac{\omega_1s_1b_2}{b_1}t, -\omega_1s_2t\right)\\&=b_2\cdot\max\left(\frac{\omega_1s_1}{b_1}t, -\frac{\omega_1s_2}{b_2}t\right).
		\end{split}
	\end{equation*}
	From the form of the AG-invariant of $\Lambda$ (see Example \ref{ag-invariant-examples}(2)), we have $\omega_1=-\omega_2$ and since $b_2>0$, Lemma \ref{entropy-properties}(2) implies $h_{G^{b_2}}(t)=b_2\cdot h_G(t)$ and this finishes the proof.
\end{proof}

\begin{proof}[Proof of Theorem \ref{cycle-2-and-more-theorem}(1)]
	Denote by $b$ the least common multiple of $b_1,\ldots,b_p$. By Proposition \ref{homologies-minmax} and Lemma \ref{limit-lemma}, we infer that for $t\in\mathbb{R}$, regardless of the sign of $t$ we have:
	\begin{equation*}
		\begin{split}
			h_{G^b}(t)&=\lim_{n\to\infty}\frac{1}{n}\cdot\max\left( \left(\frac{b}{b_1}s_1\omega_1n+v_1\right)t,\ldots, \left(\frac{b}{b_p}s_p\omega_pn+v_p\right)t, -v't\right)\\
			&=\max\left( \frac{b}{b_1}s_1\omega_1t,\ldots, \frac{b}{b_p}s_p\omega_pt, 0\right)=b\cdot \max\left(\frac{\omega_1s_1}{b_1}t,\ldots, \frac{\omega_ps_p}{b_p}t, 0\right),
		\end{split}
	\end{equation*}
	where $v_1,\ldots, v_p,v'$ are independent on $n$. Since $b>0$, then by Lemma \ref{entropy-properties}(2) we have $h_{G^b}(t)=b\cdot h_G(t)$ and the claim follows.
\end{proof}
\subsection{Polynomial entropy}
Let $\Lambda$ be a gentle algebra, not piecewise hereditary of Dynkin type, and whose AG-invariant is given by $[(b_1,c_1),\ldots, (b_p,c_p)]$. Let $G\coloneqq T_{\mathbf{E}_1}^{s_1}\circ\ldots\circ T_{\mathbf{E}_p}^{s_p}$ for some $s_1,\ldots, s_p\in\mathbb{Z}$, not all being zero. Moreover, if $\Lambda$ has one cycle (by Example \ref{ag-invariant-examples} this implies $p=2$), assume that $s_2=0$. Denote by $b$ the least common multiple of $b_1,\ldots, b_p$ and put $F\coloneqq G^b$. We fix this notation throughout this subsection. 

We start with the following easy observation:
\begin{lemma}\label{bounding-of-poly-entropy}
	Let $G^b$ be as above. Denote 
	\[
	f(n,t)\coloneqq\frac{\log(\epsilon_{\Lambda, G^{bn}(\Lambda)}(t))-nh_{G^b}(t)}{\log(n)}
	\]
	for $n\gg 0,t\in\mathbb{R}$. Then $0\leq\liminf_{n\to\infty}f(n,t)\leq\limsup_{n\to\infty}f(n,t)\leq 1$ for all $t\in\mathbb{R}$. 
\end{lemma}
\begin{proof}
	By Proposition \ref{homologies-minmax} we have: 
	\[\epsilon_{\Lambda, G^{bn}(\Lambda)}(t)=\sum_{a\in A_n}\exp(-at),\]
	where $A_n$ is a non-empty multiset in $\mathbb{R}$, whose cardinality grows linearly with respect to $n$. This means that there exist $k\in\mathbb{R}$ such that $|A_n|\leq kn$ for $n\gg 0$. Put $a_n(t)\coloneqq \max(-at\;|\; a\in A_n)$. We have the following inequalities for $n\gg 0$:
	\begin{equation}\label{inequalities-lower-upper-bound}
		\begin{split}
			\frac{\log(\exp(a_n(t)))-nh_{G^b}(t)}{\log(n)}&\leq \frac{\log(\epsilon_{\Lambda, G^{bn}(\Lambda)}(t))-nh_{G^b}(t)}{\log(n)}=f(n,t)\\&\leq \frac{\log(\exp(a_n(t))\cdot |A_n|)-nh_{G^b}(t)}{\log(n)}\\&=
			\frac{\log(\exp(a_n(t)))-nh_{G^b}(t)}{\log(n)}+\frac{\log(|A_n|)}{\log(n)}\\&\leq\frac{\log(\exp(a_n(t)))-nh_{G^b}(t)}{\log(n)}+\frac{\log(kn)}{\log(n)}.
		\end{split}
	\end{equation}
	Observe first that
	\[
	\lim_{n\to\infty}\frac{\log(\exp(a_n(t)))-nh_{G^b}(t)}{\log(n)}=0,
	\] 
	since using Proposition \ref{homologies-minmax} and Lemma \ref{limit-lemma}, either $a_n(t)=(\frac{b}{b_i}s_i\omega_in+v_i)t$ and $h_G(t)=\frac{b}{b_i}s_i\omega_it$, or $a_n(t)=vt$ and $h_G(t)=0$. Both the required properties of $f(n,t)$ follow from the properties of $\limsup_{n\to\infty}$ and $\liminf_{n\to\infty}$ applied to the inequalities (\ref{inequalities-lower-upper-bound}).
\end{proof}

\begin{lemma}\label{number-of-morphisms-bound}
	Let $F\coloneqq G^b$ be as above. If $\Lambda$ has one cycle we additionally assume that the functor $G=T_{\mathbf{E}_1}^{s_1}T_{\mathbf{E}_2}^{s_2}$ satisfies $s_2=0$.
	\begin{enumerate}[noitemsep, label=(\arabic*)]
		\item If $\omega_i=0$ implies $s_i=0$ for all $i=1,\ldots, p$, then there exist a number $c>0$ such that for $n\gg0$ we have $\dim_{\mathbb{K}}\Hom_{\derived}(\Lambda, \Sigma^aF^n(\Lambda))\leq c$ for all $a\in\mathbb{Z}$.
		\item If $s_i\neq 0$, $\omega_i=0$ for some $i\in\{1,\ldots, p\}$, then there exist a finite number of indices $a_1,\ldots,a_m\in\mathbb{Z}$, independent on $n$, such that for $n\gg0$ we have $$\dim_{\mathbb{K}}\Hom_{\derived}(\Lambda,\Sigma^{a_j} F^n(\Lambda))=\lambda_{a_j} n+\mu_{a_j}$$ for $\lambda_{a_j}\in\mathbb{Z}_{>0}$, $\mu_{a_j}\in\mathbb{Z}$, independent on $n$ for $j=1,\ldots,m$. There also exist a number $c>0$ such that $\dim_{\mathbb{K}}\Hom_{\derived}(\Lambda, \Sigma^aF^n(\Lambda))\leq c$ for all indices $a$ not of the form $a_j$.
	\end{enumerate}
\end{lemma}
\begin{proof}
	We will calculate the dimensions of the spaces $\Hom_{\derived}^\bullet(P_{\xi,0}, F^n(P_{\gamma, 0}))$ with regard to the position of arcs $\xi, \gamma\in\Delta$ in the surface. For the associated oriented surface with lamination $(S_\Lambda, \mathcal{M}_\Lambda, \Delta^*)$ we have a disjoint decomposition of $\Delta=\Delta_1\cup\Delta_2$, such that $\Delta_1$ and $\Delta_2$ consist of arcs, respectively, homotopic and non-homotopic to boundary segments of $S_\Lambda$. Put $k_l\coloneqq |\Delta_l|$ for $l=1,2$.
	
	(1) Let $P_{\gamma,0}\in\proj\Lambda$. Assume first that $\gamma\in\Delta_1$. By Lemma \ref{homologies-easy-case}(2), for each $a\in\mathbb{Z}$ there exist at most two standard basis elements in $\mathfrak{B}(P_{\xi,0}, F^n(P_{\gamma, 0}))$ in degree $a$. Thus for all $a\in\mathbb{Z}$ we have $\dim_\mathbb{K} \Hom_{\derived}(\Lambda, \Sigma^aP_{\gamma_n,f_n})\leq 2(k_1+k_2)$.
	
	Suppose now that $\gamma\in\Delta_2$. Assume first that $\xi\in\Delta_1$. By Lemma \ref{possible-morphisms-lemma}(1,2) we have $\dim_{\mathbb{K}}\Hom_{\derived}^\bullet(P_{\xi,0}, P_{\gamma_n,f_n})\leq 2$, thus for all $a\in\mathbb{Z}$ we have the bound\\ $\dim_{\mathbb{K}}\Hom_{\derived}(\bigoplus_{\xi\in\Delta_1}P_{\xi,0}, \Sigma^aP_{\gamma_n,f_n})\leq 2k_1$.
	
	Suppose now $s(\gamma)\in B_i$, $t(\gamma)\in B_j$ and $\xi\in\Delta_2$. Assume first that $F^n(P_{\gamma,0})\neq P_{\gamma,0}$, such an object always exists by Lemma \ref{non-homotopic-laminates-and-curves}(1). Several cases have to be considered, based on whether $s_i$ and $s_j$ are zero or not. The proof is similar in each case, so we treat only the case $s_i,s_j\neq 0$. By Lemma \ref{possible-morphisms-lemma}(3-5) the standard basis $\mathfrak{B}(P_{\xi,0}, P_{\gamma_n,f_n})$ can be divided into a subset $\mathfrak{B}'$ whose cardinality is independent on $n$, and $d\in\{1,2,4\}$ subsets $\mathfrak{B}_l$ with $l=1,\ldots,d$, depending on $n$, such that each of the subsets $\mathfrak{B}_l$ consists of $|\frac{b}{b_k}s_kn|-\kappa-1$ or $|\frac{b}{b_k}s_kn|-\kappa$ elements. Again, the reasoning is identical for any of these cases, and we prove the desired claim if the latter holds for all $\mathfrak{B}_l$'s. The degrees of elements of these subsets form sets $D_l\coloneqq\{-\sgn(s_k)\omega_k+v_l,\ldots, -\frac{b}{b_k}s_k\omega_kn+v_l-\kappa\sgn(s_k)\omega_k\}$ with $k\in\{i,j\}$ and $l\in\{1,\ldots, 4\}$. Since $\omega_k\neq 0$ by our assumption, we have $q\omega_k+v_l\neq q'\omega_k+v_l$ for $q\neq q'$, thus $|D_l|=|\frac{b}{b_k}s_kn|-\kappa$. Moreover if $q_1\omega_k+v_l=q_2\omega_{k'}+v_{l'}$ with $k,k'\in\{i,j\}, l,l'\in\{1,\ldots, d\}, q_1,q_2\in\mathbb{Z}$, then for all $q'_1\neq q_1$ and $q'_2\neq q_2$ we have $q'_1\omega_k+v_l\neq q_2\omega_{k'}+v_{l'}$ and $q_1\omega_k+v_l\neq q_2'\omega_{k'}+v_{l'}$. The subset $\mathfrak{B}'$ has $\eta_{\xi,\gamma}\geq 0$ elements and this number is independent on $n$. Therefore for each $a\in\mathbb{Z}$ we have $\dim_{\mathbb{K}}\Hom_{\derived}(P_{\xi,0}, \Sigma^aP_{\gamma_n,f_n})\leq d+\eta_{\xi,\gamma}\leq 4+\eta_{\xi,\gamma}$. This means that $\dim_{\mathbb{K}}\Hom_{\derived}(\bigoplus_{\xi\in\Delta_2}P_{\xi,0}, \Sigma^aP_{\gamma_n,f_n})\leq (4+m_\gamma)k_2$, where $m_\gamma\coloneqq\max(\eta_{\xi,\gamma}\;|\; \xi\in\Delta_2)$ and $\dim_{\mathbb{K}}\Hom_{\derived}(\Lambda, \Sigma^aP_{\gamma_n,f_n})\leq 2k_1+(4+m_\gamma)k_2$. Observe that if $F^n(P_{\gamma,0})=P_{\gamma_n,f_n}=P_{\gamma,0}$ for all $n>0$, then for all $a\in\mathbb{Z}$ we have $\dim_{\mathbb{K}}\Hom_{\derived}(\Lambda,\Sigma^aP_{\gamma,0})\leq 2\leq 2k_1+(4+m_{\gamma})k_2$.
	
	We infer that for all $a\in\mathbb{Z}$ we have $\dim_{\mathbb{K}}\Hom_{\derived}(\Lambda,\Sigma^aF^n(\Lambda))\leq 2k_1(k_1+k_2)+k_2(2k_1+(4+m)k_2)$, where $m=\max(m_\gamma\;|\;\gamma\in\Delta_2)$.
	
	(2) This follows from the proof of (1) and the formulas for the degrees of the basis elements given in Lemma \ref{possible-morphisms-lemma}(3-5). If $\omega_i=0,s_i\neq 0$, then there exist a finite number of sets $D_l$ described in (1), with $k=i$, whose cardinality do not exceed 1, regardless of $n$. Thus, there exists a finite collection of indices $a_j$ such that $\dim_{\mathbb{K}}\Hom_{\derived}(\Lambda,\Sigma^{a_j}F^n(P_{\gamma,0}))=|\frac{b}{b_i}s_i|n+\mu_{a_j}$ for some $\mu_{a_j}$ independent on $n$.
\end{proof}

We might now prove the main theorem of this subsection:
\begin{proof}[Proof of Theorem \ref{cycle-2-and-more-theorem}(2)-(6)]
	
	For (2), the result follows trivially from the fact that $G=\id_{\derived}=\Sigma^0$ and Lemma \ref{shift-properties}.
	
	From now on assume that $G$ is not the identity. Suppose first that $\Lambda$ has more than one cycle. Denote by $b$ the least common multiple of $b_1,\ldots, b_p$ and put $F\coloneqq G^b$. Let
	\[
	f(n,t)\coloneqq\frac{\log(\epsilon_{\Lambda, F^n(\Lambda)}(t))-nh_F(t)}{\log(n)}
	\]
	for $n\gg 0$ and $t\in\mathbb{R}$. In the proof of all of the cases (3)-(6) for all $t\in\mathbb{R}$, we are going to find more rigid bounds of $\liminf_{n\to\infty}f(n,t)$ or $\limsup_{n\to\infty}f(n,t)$, so that by combining them with Lemma \ref{bounding-of-poly-entropy}, we show that $\liminf_{n\to\infty}f(n,t)=\limsup_{n\to\infty}f(n,t)\eqqcolon\hat{h}_F(t)$.
	
	By Proposition \ref{homologies-minmax} we have: 
	\begin{equation}\label{delta-sum-expression}
		\epsilon_{\Lambda, F^n(\Lambda)}(t)=\sum_{a\in A_n}\exp(-at),
	\end{equation}
	where $A_n$ is a multiset in $\mathbb{R}$, whose cardinality grows linearly with respect to $n$. For simplification, we can put $A'_n\coloneqq \{-a\;|\; a\in A_n\}$, $a_n(t)\coloneqq \min(at\;|\; a\in A_n')$ and $a_n'(t)\coloneqq \max(at\;|\; a\in A'_n)$. For a fixed $t\in\mathbb{R}$ we can also define $a_n\coloneqq a\in A_n'$ such that $a_n(t)=at$ and $a_n'\coloneqq a\in A_n'$ such that $a'_n(t)=a_n't$.
	
	Let $t=0$. Since there exists $i\in\{1,\ldots,p\}$ for which $s_i\neq 0$ and by Lemma \ref{non-homotopic-laminates-and-curves}(1) there exists a curve $\gamma\in\Delta$ which is not homotopic to boundary $B_i$, it follows from Lemma \ref{possible-morphisms-lemma}(3-5) that for $n\gg 0$ we have $|A'_n|\geq |\frac{b}{b_i}s_in|-\kappa-1\geq n-\kappa-1$. This means that
	\begin{equation}\label{lower-bound-at-zero}
		\begin{split}
			\frac{\log(n-\kappa-1)-nh_F(0)}{\log(n)}&\leq \frac{\log(|A'_n|)-nh_F(0)}{\log(n)}=\frac{\log(\sum_{a\in A'_n}\exp(at))-nh_F(t)}{\log(n)}\\&=f(n,t).
		\end{split}
	\end{equation}
	Here, $h_F(0)=0$ holds by Theorem \ref{cycle-2-and-more-theorem}(1). By applying $\liminf_{n\to\infty}$ to the inequalities (\ref{lower-bound-at-zero}) we infer that $1\leq \liminf_{n\to\infty}f(n,t)$. For the left-hand limit inferior term note that we have
	\[
	\lim_{n\to\infty}\frac{\log(n-\kappa-1)-nh_F(0)}{\log(n)}=1.
	\]
	Combining the obtained result with Lemma \ref{bounding-of-poly-entropy}, we infer that $$\liminf_{n\to\infty}f(n,t)=\limsup_{n\to\infty}f(n,t)=\hat{h}_F(0)=1.$$ From now on, we assume that $t\neq 0$ and $n\gg 0$.
	
	(3) In this case $h_F(t)=0$ by Theorem \ref{cycle-2-and-more-theorem}(1). By Lemma \ref{number-of-morphisms-bound}(2) there exist $\lambda>0$, $\mu\in\mathbb{Z}$ and $v'$ independent on $n$, such that the sum (\ref{delta-sum-expression}) contains an expression $(\lambda n+\mu)\cdot\exp(v't)$. Thus we have the lower bound:
	\[
	\frac{\log((\lambda n+\mu)\cdot\exp(v't))-0}{\log(n)}\leq \frac{\log(\epsilon_{\Lambda,F^n(\Lambda)}(t))-nh_F(t)}{\log(n)}
	\]
	Again, by applying $\liminf_{n\to\infty}$ to the above inequality and combining this result with Lemma \ref{bounding-of-poly-entropy} we deduce that $\liminf_{n\to\infty}f(n,t)=\limsup_{n\to\infty}f(n,t)=\hat{h}_F(t)=1$.
	
	(4) Suppose first that for all $s_i\neq 0$ we have $\omega_i\neq 0$. Let $t>0$. By Lemma \ref{number-of-morphisms-bound} there exists a number $c>0$ such that the following inequality holds:
	\begin{equation}
		\begin{split}
			\epsilon_{\Lambda,F^n(\Lambda)}(t)&=\sum_{a\in A'_n}\exp(at)\leq c\cdot\left(\sum_{i=a_n}^{-1}\exp(it)+\sum_{i=0}^{a_n'}\exp(it)\right)\\&=c\cdot\left(\sum_{i=1}^{-a_n}\exp(-it)+\sum_{i=0}^{a_n'}\exp(it)\right)\eqqcolon L.
		\end{split}
	\end{equation}
	Observe that we necessarily have $a_n\leq a'_n$. If $a_n\geq 0$, then the first sum is zero by definition and we also have $c\cdot\sum_{i=a_n}^{a'_n}\exp(it)\leq c\cdot\sum_{i=0}^{a'_n}\exp(it)$. The situation with $a_n'<0$ is treated similarly.
	
	By assumption that $t>0$ we have $1-\exp(t)<0$ and $\sum_{i=1}^{-a_n}\exp(-it)\leq \sum_{i=0}^{\infty}\exp(-it)=\frac{1}{1-\exp(t)^{-1}}=\frac{1}{\frac{\exp(t)-1}{\exp(t)}}=\frac{\exp(t)}{\exp(t)-1}$. Therefore, if $a_n'\geq0$, we have:
	\begin{equation}
		\begin{split}
			L&\leq c\cdot\left(\frac{\exp(t)}{\exp(t)-1}+\frac{1-\exp(t(a'_n+1))}{1-\exp(t)}\right)\\&=c\cdot\left(\frac{\exp(t)}{\exp(t)-1}+\frac{1}{1-\exp(t)}+\exp(a_n't)\frac{\exp(t)}{\exp(t)-1}\right)\\&<c\cdot\left(\frac{\exp(t)}{\exp(t)-1}+\exp(a_n't)\frac{\exp(t)}{\exp(t)-1}\right)=c'+c'\exp(a_n't)
		\end{split}
	\end{equation}
	where $c'\coloneqq \frac{c\exp(t)}{\exp(t)-1}$. We then have the inequalities:
	\begin{equation}\label{upper-bound-not-zero}
		\begin{split}
			\frac{\log(\epsilon_{\Lambda,F^n(\Lambda)}(t))-nh_F(t)}{\log(n)}&\leq \frac{\log(c'+c'\exp(a_n't))-nh_F(t)}{\log(n)}\\&\leq\frac{\log(c')}{\log(n)}+\frac{\log(2\exp(a_n't))-nh_F(t)}{\log(n)}\\&=\frac{\log(c')+\log(2)}{\log(n)}+\frac{a_n't-nh_F(t)}{\log(n)},
		\end{split}
	\end{equation}
	which follows from the fact that $1=\exp(0)\leq\exp(a_n't)$. Observe that $a_n't=nh_F(t)+vt$ for some $v$ independent on $n$, which follows from Lemma \ref{limit-lemma} and Proposition \ref{homologies-minmax}. By applying $\limsup_{n\to\infty}$ to inequalities (\ref{upper-bound-not-zero}) we get $\limsup_{n\to\infty}f(n,t)\leq 0$ for $t>0$, $a_n'\geq 0$ and by Lemma \ref{bounding-of-poly-entropy}, we have $\limsup_{n\to\infty}f(n,t)=\liminf_{n\to\infty}f(n,t)=\hat{h}_F(t)=0$ for $t>0$, $a_n'\geq 0$.
	
	Suppose that $a_n'<0$. Then $\sum_{i=0}^{a_n'}\exp(it)=0$ and $L\leq c'$. Moreover, in this case $h_F(t)=0$, as this is the situation, where $a'_n(t)=vt$ for some $v$ independent on $n$, by Proposition \ref{homologies-minmax}. Thus
	\[
	\frac{\log(\epsilon_{\Lambda,F^n(\Lambda)}(t))-nh_F(t)}{\log(n)} \leq\frac{\log(k)}{\log(n)}.
	\]
	Hence again by applying $\limsup_{n\to\infty}$ to the above inequality and using Lemma \ref{bounding-of-poly-entropy} we show that $\liminf_{n\to\infty}f(n,t)=\limsup_{n\to\infty}f(n,t)=\hat{h}_F(t)=0$.
	
	The calculations for $t<0$ are done symmetrically.
	
	Suppose now that there exist $i,j,k\in\{1,\ldots,p\}$ such that $s_i\neq 0$, $\omega_i=0$, $s_j\omega_j<0$, $s_k\omega_k>0$. Denote by $\Set(A_n')$ the underlying set of $A_n'$ and by $\mult_{A_n'}(a)$ the number of occurrences of $a$ in $A_n'$. By Lemma \ref{number-of-morphisms-bound}(2) there exists a non-empty set $D\subseteq\Set(A'_n)$, independent on $n$, defined by the following property: for each $d\in D$ we have $\mult_{A_n'}(d)=\lambda_dn+\mu_d$ for some $\lambda_d>0, \mu_d\in\mathbb{Z}$ independent on $n$ and there exists $c''>0$, also independent on $n$, such that for all $a\in \Set(A'_n)\setminus D$ we have $\mult_{A_n'}(a)<c''$. Denote by $A_n''$ the submultiset of $A_n'$ that consists of all elements of $A_n'$, which do not belong to $D$. The sum (\ref{delta-sum-expression}) can be bounded the following way:
	\begin{equation}\label{bounding-of-multiple-morphisms-many-of-them}
		\begin{split}
			\epsilon_{\Lambda, F^n(\Lambda)}(t)&=\sum_{d\in D}(\lambda_dn+\mu_d)\exp(dt)+\sum_{a\in A''_n}\exp(at)\\
			&\leq\sum_{d\in D}\exp((a_d+\ceil{t^{-1}\log(\lambda_d n+\mu_d)})t) + \sum_{a\in A''_n}\exp(at).
		\end{split}
	\end{equation}
	To achieve the inequalities above, we use the following bounds for all $d\in D$:
	\begin{equation}
		\begin{split}
			(\lambda_d n+\mu_d)\cdot\exp(dt)&=\exp(\log(\lambda_d n+\mu_d))\exp(dt)=\exp(dt+\log(\lambda_d n+\mu_d))\\&=\exp((d+t^{-1}\log(\lambda_d n+\mu_d))t)\\&\leq\exp((d+\ceil{t^{-1}\log(\lambda_d n+\mu_d)})t)\eqqcolon E_d.
		\end{split}
	\end{equation}
	Observe that for all $d\in D$ we then have $\exp(a_nt) <E_d< \exp(a_n't)$. Indeed, for $t>0$ we have $a'_n=\frac{b}{b_l}\omega_ls_ln+v_l$ with $\omega_ls_l>0$ and $a_n=\frac{b}{b_m}\omega_ms_mn+v_m$ with $\omega_ms_m<0$ for some $l,m\in\{1,\ldots, p\}$ and $v_l, v_m$ independent on $n$. This is guaranteed by our assumption on the autoequivalence $G$ and the winding numbers of respective boundaries.  Moreover, since $D$ is independent on $n$, for $n\gg 0$ we have $a'_n,a_n\notin D$. For $t<0$ a symmetrical bounding occurs. By the fact that $|D|<\infty$ and Lemma \ref{number-of-morphisms-bound}(2) there exists a number $c>0$ for which we have the following inequality:
	\begin{equation*}
		\epsilon_{\Lambda,F^n(\Lambda)}(t)\leq \sum_{d\in D} E_d+\sum_{a\in A''_n}\exp(at)\leq c\cdot\left(\sum_{i=1}^{-a_n}\exp(-it)+\sum_{i=0}^{a_n'}\exp(it)\right)
	\end{equation*}
	We find the respective bounds the same way as previously.
	
	(5) Let $t>0$. Observe that in this situation, by Lemma \ref{possible-morphisms-lemma} and Proposition \ref{homologies-minmax} we have $a'_n=\frac{b}{b_j}s_j\omega_jn+v_j$ with $s_j\omega_j>0$ for some $j\in\{1,\ldots,p\}$ and $a_n=v$ with some $v,v_j$ independent on $n$. By Lemma \ref{number-of-morphisms-bound}(2), there exists a finite subset $D\subseteq \Set(A_n')$, independent on $n$, defined identically as the set $D$ in (4), such that the sum (\ref{delta-sum-expression}) can be bounded as in (\ref{bounding-of-multiple-morphisms-many-of-them}). Similarly to (4), knowing that for $t>0$ we have $h_F(t)=\frac{b}{b_j}s_j\omega_jt$, we can show that $\liminf_{n\to\infty}f(n,t)=\limsup_{n\to\infty}f(n,t)=\hat{h}_F(t)=0$.
	
	If $t<0$ then $a_n'=v$ for some $v$ independent on $n$ and $\lim_{n\to\infty}\frac{a'_nt}{n}=\lim_{n\to\infty}\frac{vt}{n}=h_F(t)=0$, thus we have
	\begin{equation}
		\frac{\log((\lambda_d n+\mu_d)\cdot\exp(dt))}{\log(n)}\leq \frac{\log(\epsilon_{\Lambda,F^n(\Lambda)}(t))-nh_F(t)}{\log(n)},
	\end{equation}
	for some $d\in D$. By applying $\liminf_{n\to\infty}$ to the above inequality and combining the result with Lemma \ref{bounding-of-poly-entropy} we get $\liminf_{n\to\infty}f(n,t)=\limsup_{n\to\infty}f(n,t)=\hat{h}_F(t)=1$.
	
	(6) This follows immediately from (5) and Lemma \ref{poly-ent-properties}.
	
	We can now finalize our calculations. Since in all of the cases (3)-(6) we have shown that $\hat{h}_F(t)=\lim_{n\to\infty}f(n,t)$ for all $t\in\mathbb{R}$, we use Lemmas \ref{poly-entropy-formula}(2) and \ref{cat-poly-powers-inverse} and deduce that $\hat{h}_F(t)=\hat{h}_{G^b}(t)=\hat{h}_G(t)$ for all $t\in\mathbb{R}$.
\end{proof}

We can now consider the one-cycle gentle algebras. 
\begin{proof}[Proof of Theorem \ref{cycle-1-theorem}(2),(3)] (cf. \cite[Proposition 3.10]{ciborski})
	Observe that by the assumptions made in Section \ref{section-graded-hom-spaces} before Lemma \ref{possible-morphisms-lemma}, we can repeat the arguments from the proof of Theorem \ref{cycle-2-and-more-theorem}(3) and \ref{cycle-2-and-more-theorem}(4) for the functor $T_{\mathbf{E}_1}^{s}$ with $s\neq 0$, respectively in the case when $\Lambda$ satisfies and does not satisfy the clock condition. Recall that by Example \ref{ag-invariant-examples}(2), $\Lambda$ satisfies the clock condition exactly when $\omega_1=0$. We have \begin{equation}
		\begin{split}
			\hat{h}_{T_{\mathbf{E}_1}^{s}}(t)&=\lim_{n\to\infty}\frac{\log(\epsilon_{\Lambda, T_{\mathbf{E}_1}^{sn}(\Lambda)})-nh_{T_{\mathbf{E}_1}^{s}}(t)}{\log(n)}\\&=\begin{cases*}
				1 & if $s\neq 0$ and either $t=0, \omega_1\neq0$, or $\omega_1=0$,\\
				0 & otherwise.
			\end{cases*}
		\end{split}
	\end{equation}
	By the relations in (\ref{proof-of-entropy-relations-twists-sigma}) we have $G^{b_2}\equiv\Sigma^{-\omega_1s_2}\circ T_{\mathbf{E}_1}^{s_1b_2+s_2b_1}$, so by Lemma \ref{poly-entropy-formula}(2) and \cite[Lemma 2.23]{ciborski} we have
	\[
	\hat{h}_{G^{b_2}}(t)=\lim_{n\to\infty}\frac{\log(\epsilon_{\Lambda, G^{b_2n}(\Lambda)})-nh_{G^{b_2}}(t)}{\log(n)}.
	\]
	Finally, by Lemma \ref{shift-properties}(1) we know that $\hat{h}_{G^{b_2}}(t)=\hat{h}_{T_{\mathbf{E}_1}^{s_1b_2+s_2b_1}}(t)$ for all $t\in\mathbb{R}$ and by Lemmas \ref{poly-entropy-formula}(2) and \ref{cat-poly-powers-inverse} we have $\hat{h}_{G^{b_2}}(t)=\hat{h}_G(t)$ for all $t\in\mathbb{R}$ and the claim follows.
\end{proof}

\end{document}